\documentclass[11pt,reqno]{amsart}
\usepackage[T1]{fontenc}
\usepackage{lmodern}
\usepackage{amsmath,amssymb,amsthm,mathtools}
\usepackage[letterpaper,margin=1.15in]{geometry}
\usepackage{microtype}
\usepackage{tikz}
\usepackage[hidelinks,bookmarksnumbered]{hyperref}
\hypersetup{pdfauthor={Yehyun Kwon}, pdftitle={Carleman inequalities for polyharmonic operators and higher-order differences of spherical harmonic projections}}
\allowdisplaybreaks[2]
\numberwithin{equation}{section}
\newtheorem{theorem}{Theorem}[section]
\newtheorem{proposition}[theorem]{Proposition}
\newtheorem{lemma}[theorem]{Lemma}
\newtheorem{corollary}[theorem]{Corollary}
\theoremstyle{definition}

\theoremstyle{remark}
\newtheorem{remark}[theorem]{Remark}
\newcommand{\R}{\mathbb R}
\newcommand{\Z}{\mathbb Z}
\newcommand{\Sph}{\mathbb S}
\newcommand{\dif}{\Delta_2}
\newcommand{\dist}{\operatorname{dist}}
\newcommand{\supp}{\operatorname{supp}}
\newcommand{\cP}{\mathcal P}
\newcommand{\cQ}{\mathcal Q}
\newcommand{\cR}{\mathcal R}
\newcommand{\cT}{\mathcal T}
\newcommand{\cL}{\mathcal L}
\newcommand{\ang}{\langle n\rangle}
\newcommand{\opnorm}[1]{\|#1\|_{p\to q}}
\newcommand{\dd}{\,d}
\newcommand{\Lap}{\Delta}
\newcommand{\stephead}[1]{\par\medskip\noindent\emph{#1.}\enspace}

\title[Carleman inequalities and spherical harmonic projections]{%
Carleman inequalities for polyharmonic operators\\
and higher-order differences\\
of spherical harmonic projections}
\author[Y. Kwon]{Yehyun Kwon}
\address{Department of Mathematics Education, Korea National University of Education, Cheongju 28173, Republic of Korea}
\email{yehyun.kwon@knue.ac.kr}
\subjclass[2020]{Primary 35A23;
Secondary 35B60, 35J30, 42B15, 42C10}
\keywords{Carleman inequalities, polyharmonic operators,
power weights, spherical harmonic projections,
higher-order finite differences,
Bochner--Riesz operators of negative order,
strong unique continuation}

\begin{document}
\begin{abstract}
For $d>2k$, we characterize the pairs $1<p,q<\infty$ for which the $L^p$--$L^q$ Carleman inequality for $\Delta^k$ with weight $|x|^{-\tau}$ holds uniformly in $\tau$ when $\tau-d/q$ is bounded away from the integers. The range coincides with that for exponential weights, including all admissible endpoints. In logarithmic polar coordinates, we group spherical harmonic projections that share a common radial factor. For $k>1$, we exploit cancellation both among the projections and among their coefficients. The $O(n^{-2k/d})$ bound for the $n$th group holds only on a strictly smaller interval of exponents, as its rescaled kernel converges to a nonzero multiple of the Bochner--Riesz kernel of order $-k$. To overcome this restriction, we exploit oscillation in the degree to obtain an $O(M^{1-2k/d})$ bound for the sum of any $M$ consecutive groups. Summation by parts and one-dimensional fractional integration then yield the Carleman inequality throughout the full range. We also determine the optimal powers of the degree for higher-order differences of spherical harmonic projections when $1\le p\le2\le q\le\infty$ and quantify the logarithmic losses at exceptional exponents. For $1<s<\infty$, a Lorentz space refinement of the Carleman inequality at interior exponents yields strong unique continuation for $W^{2k,s}_{\mathrm{loc}}$ solutions of $|\Delta^k u|\le |Vu|$ with locally small weak-$L^{d/(2k)}$ potentials.
\end{abstract}
\maketitle

\section{Introduction}\label{sec:intro}
Let $d$ and $k$ be positive integers with $d>2k$. We consider Carleman inequalities of the form
\begin{equation}\label{e:carleman_intro} \big\||x|^{-\tau}u\big\|_{L^q(\R^d)} \le C\big\||x|^{-\tau}\Lap^k u\big\|_{L^p(\R^d)}, \qquad u\in C_0^\infty(\R^d\setminus\{0\}). \end{equation}
Dilation of a fixed test function forces the relation
\begin{equation}\label{e:scaling} \frac1p-\frac1q=\frac{2k}{d}. \end{equation}
We determine all pairs $1<p,q<\infty$ satisfying \eqref{e:scaling} for which \eqref{e:carleman_intro} holds uniformly in $\tau$ under condition \eqref{e:taucondition} below.

Jerison and Kenig \cite[Theorem~2.1]{JK85} proved \eqref{e:carleman_intro} at the conjugate pair
\begin{equation}\label{e:dualpair} p_c\coloneqq\frac{2d}{d+2k},\qquad q_c\coloneqq\frac{2d}{d-2k}, \end{equation}
for $\tau>d/q_c$ with $\tau-d/q_c$ bounded away from the integers. \L aba \cite[Theorem~3.1]{Laba88} used this estimate to prove strong unique continuation for higher powers of the Laplacian. For $k=1$, Stein \cite{Stein85} obtained estimates at nearby exponents and used real interpolation to treat small weak-$L^{d/2}$ potentials.

A different proof of the Jerison--Kenig estimate for $k=1$ was given by Jerison \cite{Jerison86}. In logarithmic polar coordinates the spherical harmonic expansion reduces the problem to a family of ordinary differential equations. Jerison used Sogge's projection estimates \cite{Sogge86} to control the angular variables. Sogge \cite[pp.~982--983]{Sogge90} also discussed exponents off the line of duality.\footnote{The range printed there includes exponent pairs that violate \eqref{e:exp_range} for $k=1$. The necessity of \eqref{e:exp_range} in this case follows from the translation argument below and \cite[Theorem~1.1]{JKL22}.} Kwon and Lee \cite[Theorem~1.5]{KL18} used sharp projection estimates to obtain an explicit interval of such exponents. 

The optimal range of exponents for the corresponding Carleman inequalities with exponential weights was determined by Jeong, Kwon, and Lee \cite{JKL22,JKL24}. A translation argument due to Wolff \cite{Wolff93} shows that this range is necessary for \eqref{e:carleman_intro}. We prove that it is also sufficient.

In logarithmic polar coordinates, we expand the inverse of the conjugated operator on $\R\times\Sph^{d-1}$ in spherical harmonics. We collect terms with the same radial kernel and call the resulting angular operator $S_{k,n}$ a \emph{group} (see \eqref{e:Sn} and \eqref{e:inverse_grouped}). For $n\ge0$, this group involves the degrees $n,n+2,\ldots,n+2k-2$. When $k>1$, estimating the projections separately loses a factor of $n^{k-1}$ as $n\to\infty$ on the interval $\mathcal I_{k,d}$ defined in \eqref{e:range}. Cancellation among the projections and among their coefficients recovers this loss.

The $O(n^{-2k/d})$ bound for a single group holds on a strictly smaller interval of exponents than that for the Carleman inequality. To reach the full range, we exploit oscillation in the degree and estimate sums of groups associated with consecutive characteristic roots. We also obtain sharp estimates for the higher-order differences of spherical harmonic projections that arise within each group.

\subsection{Carleman inequalities with power weights}
We require uniformity in the weight parameter $\tau\in\R$ under the condition
\begin{equation}\label{e:taucondition} 
\dist(\tau-d/q,\Z)\ge\delta_\circ, \end{equation}
where $0<\delta_\circ\le1/2$.

\begin{theorem}\label{t:carleman}
Let $k\ge1$ and $d>2k$ be integers, $1<p,q<\infty$, and $0<\delta_\circ\le1/2$. Then the Carleman inequality \eqref{e:carleman_intro} holds uniformly under \eqref{e:taucondition} if and only if \eqref{e:scaling} and
\begin{equation}\label{e:exp_range} 
\frac{(d+2k)(d-2)}{2d(d-1)} \le\frac1p\le\frac{d+2k}{2(d-1)}, \quad\text{equivalently}\quad \left|\frac1p-\frac1{p_c}\right|\le\frac{d+2k}{2d(d-1)} 
\end{equation}
hold. The constant may depend on $d,k,p,q$ and $\delta_\circ$.
\end{theorem}

For $d=2k+1$ or $2k+2$, every pair $1<p,q<\infty$ satisfying \eqref{e:scaling} is admissible. For $d\ge2k+3$, both endpoints of \eqref{e:exp_range} are admissible. When $k=1$, this answers the question raised in \cite[p.~40]{KL18} for Lebesgue spaces. See \cite[p.~2260]{JLR24} for a related question in Lorentz spaces.

For necessity, fix $u\in C_0^\infty(\R^d)$ and $v\in\R^d\setminus\{0\}$. Set $\tau_j=j+d/q+1/2$ for $j\in\mathbb N$. Then $\tau_j$ satisfies \eqref{e:taucondition}, and for all sufficiently large $j$ the support of $u(\,\cdot+\tau_j v/|v|^2)$ avoids the origin. Apply \eqref{e:carleman_intro} to this translate and change variables back. After normalization at $x=0$, the weight 
\[ \left(1-{2v\cdot x}/{\tau_j} +{|v|^2|x|^2}/{\tau_j^2}\right)^{-\tau_j/2}  \]
converges to $e^{v\cdot x}$ uniformly on $\supp u$. This gives 
\begin{equation}\label{e:car-exp} \|e^{v\cdot x}u\|_{L^q(\R^d)} \le C\|e^{v\cdot x}\Lap^k u\|_{L^p(\R^d)}, \qquad u\in C_0^\infty(\R^d), \end{equation}
with the same constant, also for $v=0$ by continuity. The characterization of \eqref{e:car-exp} in \cite[Theorem~1.1]{JKL22} for $k=1$ and in \cite[Theorem~1.1]{JKL24} for $k\ge2$ now gives \eqref{e:exp_range}. See also \cite[Proposition~2.2]{KU16} for the translation argument at the conjugate pair. The proof of sufficiency is given in Section~\ref{sec:carleman}.

\begin{corollary}\label{c:lorentz}
Let $k\ge1$ and $d>2k$ be integers, and let $0<\delta_\circ\le1/2$. Suppose that $1<p,q<\infty$ satisfy
\begin{equation}\label{e:lorentz_range}
    \frac1p-\frac1q=\frac{2k}{d},\qquad
    \frac{(d+2k)(d-2)}{2d(d-1)}
    <\frac1p<
    \frac{d+2k}{2(d-1)}.
\end{equation}
For every $1\le b\le\infty$ and every $\tau$ satisfying \eqref{e:taucondition}, we have
\begin{equation}\label{e:lorentz}
    \big\||x|^{-\tau}u\big\|_{L^{q,b}(\R^d)}
    \le C\big\||x|^{-\tau}\Lap^k u\big\|_{L^{p,b}(\R^d)},
    \qquad u\in C_0^\infty(\R^d\setminus\{0\}).
\end{equation}
The constant depends only on $d,k,p,q,b$ and $\delta_\circ$.
\end{corollary}

\subsection{Individual groups and the full inverse}\label{sub:ranges}
To describe the range of exponents for the decay
estimate on a single group, we introduce the open segment
\begin{equation}\label{e:range} \mathcal I_{k,d} \coloneqq\left\{(x,y)\in(0,1)^2\colon x-y=\frac{2k}{d},\ x>\frac{d+2k-2}{2(d-1)},\ y<\frac{d-2k}{2(d-1)}\right\}. \end{equation}
On the scaling line \eqref{e:scaling}, the individual groups satisfy the decay estimate \eqref{e:groupbound} if and only if $(1/p,1/q)\in \mathcal I_{k,d}$ (see Corollary~\ref{c:group-optimal}). In particular, this estimate fails at both endpoints of $\mathcal I_{k,d}$, even though they lie strictly inside the range of Theorem~\ref{t:carleman}.

For comparison, Stein's interpolation argument \cite{Stein85}, applied at order $2k$, yields \eqref{e:carleman_intro} for large positive $\tau$ satisfying \eqref{e:taucondition} whenever \eqref{e:scaling} holds and
\begin{equation}\label{e:steinrange}
    \left|\frac1p-\frac1{p_c}\right|<\frac{k}{d(d-1)}
\end{equation}
(see \cite[(2.5)--(2.8)]{Seo15}). On the same scaling line, membership in $\mathcal I_{k,d}$ is equivalent to
\begin{equation}\label{e:ourhalf}
    \left|\frac1p-\frac1{p_c}\right| <\frac{d-2k}{2d(d-1)}.
\end{equation}
The intervals in \eqref{e:steinrange} and \eqref{e:ourhalf} coincide for $d=4k$. The first is wider for $2k<d<4k$ and the second for $d>4k$. Theorem~\ref{t:carleman} extends both intervals for $d\ge2k+2$. When $d=2k+1$, \eqref{e:steinrange} already includes every admissible pair.

\subsection{Higher-order differences of spherical harmonic projections}\label{sub:angular}

Let $\Pi_n^\nu$ denote the orthogonal projection in $L^2(\Sph^\nu)$ onto the spherical harmonics of degree $n$, where $\nu\ge2$. As we shall see in \eqref{e:Sn}, each group is a weighted sum of at most $k$ spherical harmonic projections, with successive degrees differing by two. To study the cancellation among these projections, we consider finite differences in the degree.

For $\lambda>0$, let $E_\lambda F(t)=F(t+\lambda)$ and $\Delta_\lambda=E_\lambda-I$. Since successive degrees in a group differ by two, we use
\[
  \dif^r\Pi_n^\nu
  =\sum_{j=0}^r(-1)^{r-j}\binom rj\Pi_{n+2j}^\nu,
  \qquad 0\le r\le k-1.
\]
The choice of step two has a further advantage. Since the degrees $n+2j$ all have the same parity, replacing one argument by its antipode multiplies each projection kernel in the difference by the same factor $(-1)^n$. Thus the gain from cancellation near the diagonal carries over to the antidiagonal (see \eqref{e:parity}).

Dai, Feng, and Tikhonov \cite[(2.2)]{DFT16} and Dai, Gorbachev, and Tikhonov \cite[Section~2]{DGT20} used differences of normalized Gegenbauer polynomials in inequalities for spherical harmonics and lacunary spherical polynomials. In our setting, the difference acts on the entire projection kernel, including its degree-dependent normalization factor. For $k=2$, the highest-order difference is the case $\lambda=2$ of the family $\Pi_{n+\lambda}^\nu-\Pi_n^\nu$ studied in \cite{KwonDiff}.

\begin{figure}[tbp]
\centering
\begin{tikzpicture}[x=11.4cm,y=11.4cm,font=\small]
\pgfmathsetmacro{\px}{(8+2*3-1)/(2*8)}
\pgfmathsetmacro{\py}{(7/9)*(1-\px)}
\coordinate (H)  at (.5,.5);
\coordinate (S)  at (.5,7/18);
\coordinate (Sp) at (11/18,.5);
\coordinate (A)  at (\px,0);
\coordinate (B)  at (\px,\py);
\coordinate (Ap) at (1,1-\px);
\coordinate (Bp) at (1-\py,1-\px);

\fill[black!5]  (H)--(S)--(B)--(Bp)--(Sp)--cycle;
\fill[black!10] (B)--(A)--(1,0)--(Ap)--(Bp)--cycle;
\draw[thin] (.5,0) rectangle (1,.5);
\draw[thin] (S)--(B) (Sp)--(Bp);
\draw[thick] (B)--(Bp);
\draw[very thick,densely dashed] (A)--(B) (Ap)--(Bp);
\foreach \v in {A,Ap,B,Bp,S,Sp,H} \fill (\v) circle (1.35pt);

\node[left]  at (S)  {$S$};
\node[above] at (Sp) {$S'$};
\node[below] at (A)  {$A$};
\node[right] at (Ap) {$A'$};
\node[below left,inner sep=3pt]  at (B)  {$B$};
\node[above right,inner sep=3pt] at (Bp) {$B'$};

\node at (.625,.143) {$\mathcal R_k^\nu$};
\node at (.857,.375) {$(\mathcal R_k^\nu)'$};
\node at (.658,.342) {$\mathcal Q_k^\nu$};
\node at (.907,.093) {$\mathcal P_k^\nu$};

\begin{scope}[font=\scriptsize]
\node[above left]  at (H)     {$(1/2,1/2)$};
\node[below left]  at (.5,0)  {$(1/2,0)$};
\node[below right] at (1,0)   {$(1,0)$};
\node[above right] at (1,.5)  {$(1,1/2)$};
\end{scope}
\end{tikzpicture}
\caption{The rectangle $1/2\le 1/p\le1$, $0\le1/q\le1/2$ for
$\nu=8$ and $k=3$. The dashed segments include their endpoints.
On the solid segment $(B,B')$ the first and fourth powers in
\eqref{e:alpha} agree. The regions are defined in
Section~\ref{sub:angular-growth}.}\label{fig:diagram}
\end{figure}
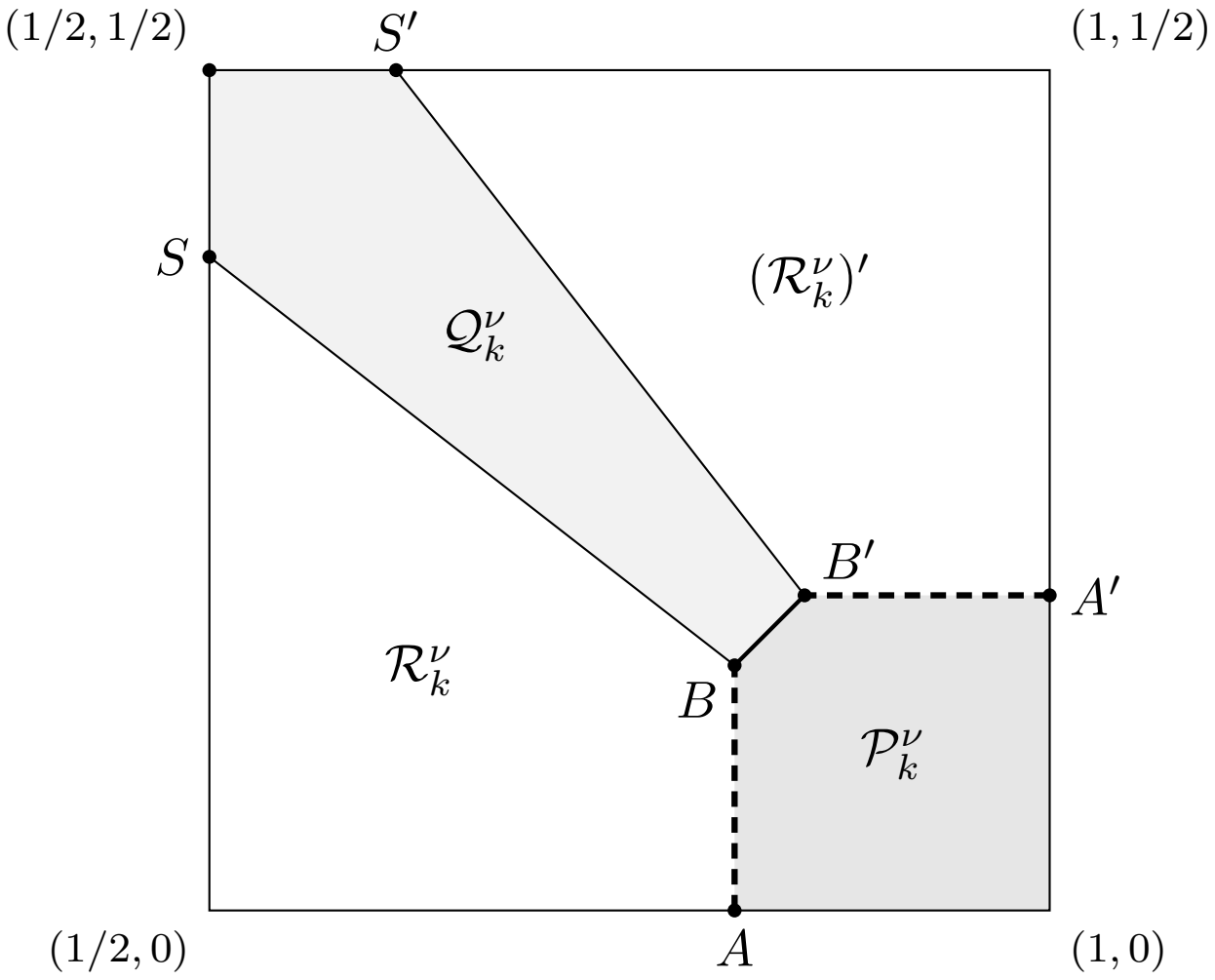

In the angular estimates we write $\ang=1+n$. Define
\begin{equation}\label{e:alpha} 
\alpha_k^\nu(p,q)=\max\left\{ \frac{\nu-1}{2}\left(\frac1p-\frac1q\right),\ \frac{\nu-1}{2}-\frac{\nu}{q},\ \frac{\nu}{p}-\frac{\nu+1}{2},\ \nu\left(\frac1p-\frac1q\right)-k\right\}. 
\end{equation}
For the lower bounds that give rise to the four terms in \eqref{e:alpha}, see Section~\ref{sub:angular-growth}. For $X=(x,y)\in [0,1]^2$, put $X'=(1-y,1-x)$. For $X,Y\in[0,1]^2$, we denote by $[X,Y]$ the closed line segment joining $X$ and $Y$, with analogous notation for open and half-open segments. Fix positive integers $k$ and $\nu$ with $\nu+1>2k$. We define the exponents $p_k,q_k$ and the points $A,B$ by
\begin{equation}\label{e:Bpoint} B=\left(\frac1{p_k},\frac1{q_k}\right) =\left(\frac{\nu+2k-1}{2\nu}, \frac{(\nu-1)(\nu-2k+1)}{2\nu(\nu+1)}\right), \qquad A=\left(\frac1{p_k},0\right). \end{equation}
Every $(1/p,1/q)\in[B,B']$ satisfies $1/p-1/q=2k/(\nu+1)$. When $\nu=d-1$, it follows from \eqref{e:range} and \eqref{e:Bpoint} that $\mathcal I_{k,d}=(B,B')$. The only exceptions to the strong-type estimate \eqref{e:rectangle} below lie on the two segments $[A,B]$ and $[A',B']$ (see Figure~\ref{fig:diagram}).

\begin{theorem}\label{t:angular}
Let $k$ and $\nu$ be positive integers with $\nu+1>2k$, and let $1\le p\le2\le q\le\infty$. The following bounds are uniform in the degree $n\ge0$.

\begin{enumerate}
\item[\textup{(i)}] If $(1/p,1/q)\notin[A,B]\cup[A',B']$, then
\begin{equation}\label{e:rectangle} \|\dif^{k-1}\Pi_n^\nu\|_{p\to q}\simeq\ang^{\alpha_k^\nu(p,q)}. \end{equation}

\item[\textup{(ii)}] On $[A,B)$ the upper bound in \eqref{e:rectangle} holds from $L^{p_k,1}$ to $L^q$, including $q=\infty$. On $[A',B')$ it holds from $L^p$ to $L^{p_k',\infty}$, including $p=1$. At $B$ and $B'$ we have the restricted weak-type bound
\begin{equation}\label{e:proj_rw} \|\dif^{k-1}\Pi_n^\nu f\|_{L^{q,\infty}(\Sph^\nu)} \lesssim \ang^{\nu(1/p-1/q)-k}\|f\|_{L^{p,1}(\Sph^\nu)}. \end{equation}

\item[\textup{(iii)}] For $n\ge2$ and $(1/p_k,1/q)\in[A,B]$,
\begin{equation}\label{e:angular-log} 
\|\dif^{k-1}\Pi_n^\nu\|_{p_k\to q} \gtrsim n^{(\nu-1)/2-\nu/q}(\log n)^{1/p_k'}. \end{equation}
The reverse inequality holds up to a constant on $[A,B)$. At $B$,
\[ \|\dif^{k-1}\Pi_n^\nu\|_{p_k\to q_k} \lesssim n^{(\nu-1)/2-\nu/q_k}(\log n)^{1/p_k'+1/q_k}. \]
The corresponding estimates on $[A',B']$ follow by duality.
\end{enumerate}
\end{theorem}

Parts \textup{(i)} and \textup{(ii)} recover the corresponding estimates in \cite{KL18} for $k=1$ and in \cite{KwonDiff} for $k=2$. Part \textup{(iii)} quantifies the failure of \eqref{e:rectangle} on the exceptional segments.

Theorem~\ref{t:angular} determines the optimal power of $n$ throughout the range $1\le p\le2\le q\le\infty$. The logarithmic losses are sharp on $[A,B)$ and $[A',B')$. At $B$ and $B'$, our upper and lower bounds differ by a factor of $(\log n)^{1/q_k}$. In particular, \eqref{e:rectangle} holds on $(B,B')$ and fails at both endpoints.

\subsection{Cancellation within a group}\label{sub:cancellations}
Theorem~\ref{t:angular} concerns the difference of order $k-1$. To estimate the individual groups arising in the proof of the Carleman inequality for $\Delta^k$, we need estimates for all orders of difference from $0$ to $k-1$ at the same pair of exponents $(p,q)$. We establish these estimates first in Section~\ref{sec:spectral} and subsequently use them in the proofs of both Theorem~\ref{t:carleman} and Theorem~\ref{t:angular}.

\begin{proposition}\label{p:projection}
Let $k$ and $\nu$ be positive integers such that $\nu+1>2k$, and let $B$ be as in \eqref{e:Bpoint}. For $0\le r\le k-1$ and $(1/p,1/q)\in(B,B')$, we have
\begin{equation}\label{e:proj_main} \opnorm{\dif^r\Pi_n^\nu}\lesssim \ang^{\nu(1/p-1/q)-(r+1)},\qquad n\ge0. \end{equation}
For $r\le k-2$ this estimate also holds at both endpoints $B$ and $B'$.
\end{proposition}

The exponent of $\ang$ in \eqref{e:proj_main} decreases by one each time we take a difference in the degree. To see where this gain comes from, recall that the kernel of $\Pi_n^\nu$ at two points $\omega,\eta\in\Sph^\nu$ depends only on their geodesic distance $\theta=\arccos(\omega\cdot\eta)$. Near the diagonal, where $\theta\lesssim n^{-1}$, taking $r$ differences reduces the kernel bound from $O(n^{\nu-1})$ to $O(n^{\nu-1-r})$. For $n^{-1}\lesssim\theta\ll1$, the kernel is oscillatory. Increasing the degree by two shifts the phases by $\pm2\theta$, so that taking a difference of the oscillatory factors introduces a factor $e^{\pm2i\theta}-1=O(\theta)$. A difference falling on the amplitude gains a factor $n^{-1}\lesssim\theta$ as well. Thus each difference yields a gain of $\theta$ in this region. By taking differences before localizing the kernel, we retain uniform control of the rescaled amplitudes.

We now explain how the cancellation among the projections combines with that among their coefficients to recover the $k-1$ powers of $\ang$ lost when the projections are estimated separately. In the inverse of the conjugated operator, the terms associated with the same characteristic root share a common radial factor. For $n\ge0$, the corresponding angular operator admits two representations,
\[ S_{k,n}=\sum_{j=0}^{k-1}\lambda_{k,n+2j,j}\Pi_{n+2j}^\nu =\sum_{r=0}^{k-1}c_{k,r}(n)\dif^r\Pi_n^\nu. \]
Explicit formulas for the coefficients in the two sums are given in \eqref{e:shiftlambda} and \eqref{e:ckexact}, respectively. For $(1/p,1/q)\in(B,B')$, we have
\[ |\lambda_{k,n+2j,j}|\simeq\ang^{-k},\qquad \|\Pi_{n+2j}^\nu\|_{p\to q} \simeq\ang^{2k-1-2k/(\nu+1)}. \]
The estimate for each individual projection is already sharp by the results of Kwon and Lee \cite[Theorems~1.1 and~1.2]{KL18}. Estimating the terms in the first sum separately therefore gives only $O(\ang^{k-1-2k/(\nu+1)})$. This is where the second representation becomes useful. The coefficient of the $r$th difference is itself a constant multiple of a difference of order $k-1-r$ of a rational function (see \eqref{e:ckdiff}). More precisely, Lemma~\ref{l:coeff} and Proposition~\ref{p:projection} give
\[ |c_{k,r}(n)| \simeq \ang^{-k}\ang^{-(k-1-r)}, \qquad \|\dif^r\Pi_n^\nu\|_{p\to q} \lesssim \ang^{2k-1-2k/(\nu+1)}\ang^{-r}. \]
Thus the two sources of cancellation complement each other. Taking $r$ differences of the projections recovers $r$ powers of $\ang$, while cancellation among the coefficients recovers the remaining $k-1-r$. Regardless of $r$, every term in the second expansion has norm $O(\ang^{-2k/(\nu+1)})$, and hence
\begin{equation}\label{e:groupbound} \|S_{k,n}\|_{p\to q}\lesssim\ang^{-2k/(\nu+1)}. \end{equation}
This is precisely the decay needed for fractional integration of order $2k/(\nu+1)=2k/d$ in the logarithmic radial variable.

\subsection{Summation over consecutive roots}
A natural question is whether further cancellation within a single group could extend the range of exponents for which \eqref{e:groupbound} holds. For $k=1$, the optimality of $(B,B')$ follows from the sharp estimates for individual projections in \cite[Theorems~1.1 and~1.2]{KL18}. For $k\ge2$, we establish the same optimality by a rescaling argument examining the kernel of $S_{k,n}$ at angular distances of order $n^{-1}$. In the Euclidean limit, the highest difference $\dif^{k-1}\Pi_n^\nu$ alone gives rise to a linear combination of Bochner--Riesz kernels on $\R^\nu$. When the lower differences are included with their respective coefficients in $S_{k,n}$, all terms except the one of order $-k$ cancel. Up to a nonzero constant, the resulting kernel is precisely the one that arises in the analysis of exponential weights in \cite[Lemma~2.2]{JKL24}. Consequently, the uniform bound \eqref{e:groupbound} would imply the $L^p\to L^q$ boundedness of the Bochner--Riesz operator of order $-k$ on $\R^\nu$. The necessary conditions for this boundedness then force $(1/p,1/q)\in(B,B')$. See Corollary~\ref{c:group-optimal}. To go beyond this interval, we therefore sum over consecutive characteristic roots before estimating the operator norm.

For every pair of exponents in the range of Theorem~\ref{t:carleman} with $d=\nu+1$, we prove
\begin{equation}\label{e:interval}
\left\|\sum_{n\in J} S_{k,n}\right\|_{p\to q} \lesssim |J|^{1-2k/(\nu+1)}
\end{equation}
for every finite interval $J$ of nonnegative integers, where $|J|$ is its cardinality. The constant is independent of the position of $J$. In particular, taking $J=\{n\}$ gives only a uniform bound $\|S_{k,n}\|_{p\to q}\lesssim1$, which is weaker than \eqref{e:groupbound}. On $(B,B')$, the interval estimate \eqref{e:interval} follows immediately from \eqref{e:groupbound} by the triangle inequality. The significance of \eqref{e:interval} is that it continues to hold even when the individual groups no longer have the decay required by \eqref{e:groupbound}.

To see the gain in \eqref{e:interval}, suppose that $\nu\ge2k+2$
and consider either endpoint of \eqref{e:exp_range}.
The maximum of the first three terms in \eqref{e:alpha} is $k$.
Thus, by Theorem~\ref{t:angular}\,\textup{(i)} and \eqref{e:ckbound},
we have, for $0\le r\le k-1$,
\[
    \|c_{k,r}(n)\dif^r\Pi_n^\nu\|_{p\to q}
    \simeq \ang^{\alpha_{r+1}^\nu(p,q)-(2k-1-r)}
    = \ang^{\max\{r+1-k,-2k/(\nu+1)\}}.
\]
Since $0<2k/(\nu+1)<1$, the term with $r=k-1$ in
\eqref{e:Newton} has norm comparable to one, while each
lower-order term has norm $O(\ang^{-2k/(\nu+1)})$.
It follows that $\|S_{k,n}\|_{p\to q}\simeq1$.
Thus the triangle inequality alone gives a bound of order
$|J|$, and \eqref{e:interval} yields a gain of
$|J|^{2k/(\nu+1)}$.

The proof of \eqref{e:interval}, given in Section~\ref{sub:interval}, begins with the case $1/p<1/p_k$. We localize to comparable degrees and exploit the oscillation in $n$. On an annulus $\theta\simeq\epsilon$, summation by parts allows us to replace the factor $|J|$ by $\min\{|J|,\epsilon^{-1}\}$. Splitting the sum over angular scales at $\epsilon=|J|^{-1}$ gives two geometric series, even at the corresponding endpoint of \eqref{e:exp_range} when it is admissible. Duality and interpolation then yield \eqref{e:interval} throughout the desired range. In Section~\ref{sub:radial}, a second summation by parts, now against the radial exponentials, reduces the proof of \eqref{e:carleman_intro} to fractional integration of order $2k/d$ on the real line.

\subsection{Potential perturbations and strong unique continuation}
Corollary~\ref{c:lorentz} yields the following weighted a priori estimate for the inhomogeneous equation $((-\Delta)^k+V)u=f$. Fix $1<p,q<\infty$ satisfying \eqref{e:lorentz_range} and $0<\delta_\circ\le1/2$. Fix exponents as in Corollary~\ref{c:lorentz} and $0<\delta_\circ\le1/2$. There exist constants $\varepsilon,C>0$, depending only on $d,k,p,q,\delta_\circ$, with the following property. If $B$ is a ball centered at the origin and $\|V\|_{L^{d/(2k),\infty}(B)}\le\varepsilon$, then
\begin{equation}\label{e:perturbed_carleman} \big\||x|^{-\tau}u\big\|_{L^{q,p}(B)} \le C\big\||x|^{-\tau}\big((-\Delta)^k+V\big)u\big\|_{L^p(B)} \end{equation}
for every $u\in C_0^\infty(B\setminus\{0\})$ and every $\tau$ satisfying \eqref{e:taucondition}.

Indeed, H\"older's inequality in Lorentz spaces \cite[Theorem~4.5]{Hunt66} gives
\[    \big\||x|^{-\tau}Vu\big\|_{L^p(B)} \lesssim
    \|V\|_{L^{d/(2k),\infty}(B)}\big\||x|^{-\tau}u\big\|_{L^{q,p}(B)}.\]
Taking $b=p$ in \eqref{e:lorentz} and absorbing the potential term yields \eqref{e:perturbed_carleman} for sufficiently small $\varepsilon$.

The corresponding qualitative consequence is the strong unique continuation property (SUCP). We say that $u$ vanishes to infinite order in $L^p$ at $x_0$ if
\begin{equation}\label{e:flat_intro} \|u\|_{L^p(B(x_0,\rho))}=O(\rho^M) \quad\text{as }\rho\downarrow0\quad\text{for every }M>0. \end{equation}
Here $B(c,r)$ denotes the open Euclidean ball of radius $r$ centered at $c$.
\begin{corollary}\label{c:sucp}
Let $k\ge1$ and $d>2k$ be integers, let $1<p<\infty$, and let $\Omega\subset\R^d$ be open and connected. There exists a constant $\varepsilon>0$, depending only on $d,k,p$, with the following property. Suppose that $V\in L^{d/(2k),\infty}_{\mathrm{loc}}(\Omega)$ satisfies
\begin{equation}\label{e:localweak}
    \limsup_{\rho\downarrow0}
    \|V\|_{L^{d/(2k),\infty}(B(x,\rho))}
    <\varepsilon
    \qquad\text{for every }x\in\Omega.
\end{equation}
If $u\in W^{2k,p}_{\mathrm{loc}}(\Omega)$ satisfies
\begin{equation}\label{e:diffineq}
    |\Lap^k u|\le |Vu|\qquad\text{a.e. in }\Omega
\end{equation}
and vanishes to infinite order in $L^p$ or in $L^2$ at some point $x_0\in\Omega$, then $u=0$ almost everywhere in $\Omega$. In particular, the conclusion holds for every $V\in L^{d/(2k)}_{\mathrm{loc}}(\Omega)$.
\end{corollary}

The last assertion follows from the absolute continuity of the integral, since the left-hand side of \eqref{e:localweak} is zero for $V\in L^{d/(2k)}_{\mathrm{loc}}(\Omega)$. Condition~\eqref{e:localweak} also holds for $V(x)=\lambda|x|^{-2k}$ when $|\lambda|$ is sufficiently small, although $V\notin L^{d/(2k)}$ near the origin for $\lambda\ne0$.

For $k=1$ and $p=p_c$, Jerison and Kenig \cite[Theorem~6.3]{JK85} proved strong unique continuation for $V\in L^{d/2}_{\mathrm{loc}}(\Omega)$. Stein \cite[Theorem~2]{Stein85} extended their result to $V\in L^{d/2,\infty}_{\mathrm{loc}}(\Omega)$ satisfying \eqref{e:localweak}. For $k\ge2$, \L aba \cite[Theorem~3.1]{Laba88} proved the corresponding result at $p=p_c$ for $V\in L^{d/(2k)}_{\mathrm{loc}}(\Omega)$. In this setting, the reduction from $1<p<p_c$ to $p=p_c$ also follows from Li's local integrability theorem \cite[Corollary~1.1]{Li04} and standard elliptic regularity.

For sufficiently large positive $\tau$ satisfying \eqref{e:taucondition}, Stein's interpolation argument \cite{Stein85}, applied at order $2k$ as in \cite[Section~2]{Seo15}, yields \eqref{e:lorentz} at $(p_c,q_c)$ with $b=p_c$. Seo uses this estimate to prove unique continuation from an open set under global integrability assumptions on $u$ and $(-\Delta)^k u$.

The range of exponents in \eqref{e:perturbed_carleman}
allows us to choose $p$ according to the integrability
of the weighted forcing term $|x|^{-\tau}f$.
The proof of Corollary~\ref{c:sucp}, however, requires
only the Lorentz estimate at the conjugate pair $(p_c,q_c)$.
For $1<p<p_c$, a local regularity argument under the
smallness condition \eqref{e:localweak} allows us to raise
the Sobolev exponent to $p_c$ while preserving infinite-order
vanishing. For $p>p_c$, the reduction to $p_c$ follows
directly from H\"older's inequality.

\subsection{Organization and notation}
Section~\ref{sec:spectral} constructs a left inverse for
the conjugated operator on the cylinder and proves the
angular upper bounds in Proposition~\ref{p:projection}.
Section~\ref{sec:carleman} combines these bounds with
estimates for the partial fraction coefficients and
exploits cancellation among consecutive groups to prove
Theorem~\ref{t:carleman} and Corollary~\ref{c:lorentz}.
Section~\ref{sec:sucp} proves Corollary~\ref{c:sucp}.
Finally, Section~\ref{sec:remarks} completes the proof
of Theorem~\ref{t:angular} and identifies the Euclidean
limits of the rescaled kernels.

We denote the dimension of the ambient Euclidean space in the Carleman inequalities by $d$ and the dimension of the sphere in the angular estimates by $\nu$. When applying the angular estimates to the Carleman inequalities, we take $\nu=d-1$. 

We write $A\lesssim B$ if $A\le CB$ uniformly in the relevant parameters, and $A\simeq B$ if the reverse inequality also holds. Spheres carry unnormalized surface measure unless otherwise specified. We denote the $L^p\to L^q$ operator norm by $\|\,\cdot\,\|_{p\to q}$ and use $L^{p,b}$ for Lorentz spaces.

\section{Preliminaries and spectral decomposition}\label{sec:spectral}

In this section we use logarithmic polar coordinates to reduce \eqref{e:carleman_intro} to an unweighted estimate on the cylinder $\R\times\Sph^\nu$ and construct a left inverse of the conjugated operator $|x|^{-\tau}\Lap^k|x|^\tau$. By grouping terms with the same radial kernel, we obtain the angular operators $S_{k,n}$ introduced in Section~\ref{sec:intro}.

\subsection{The conjugated operator on the cylinder}
The scaling relation \eqref{e:scaling} allows us to remove the weights from both norms in \eqref{e:carleman_intro} by a single conjugation. Write $x=e^{-t}\omega$, with $t\in\R$ and $\omega\in\Sph^\nu$, and put
\begin{equation}\label{e:wdef}
U(t,\omega)=u(e^{-t}\omega),\qquad 
\tilde\tau=\tau-d/q,\qquad 
w(t,\omega)=e^{\tilde\tau t}U(t,\omega). 
\end{equation}
Since $dx=e^{-dt}\,dt\,d\sigma(\omega)$, where $d\sigma$ denotes the standard surface measure on $\Sph^\nu$, we have
\begin{equation}\label{e:norm_left} \||x|^{-\tau}u\|_{L^q(\R^d)}=\|w\|_{L^q(\R\times\Sph^\nu)}. \end{equation}
We use the convention that $\Lap_{\Sph^\nu}$ is nonpositive. In logarithmic polar coordinates, the Laplacian takes the form
\[ \Lap u =e^{2t}L(\partial_t)U,\qquad L(z)\coloneqq z^2-(\nu-1)z+\Lap_{\Sph^\nu}. \]
The identity $L(\partial_t+a)e^{bt}=e^{bt}L(\partial_t+a+b)$ gives
\begin{equation}\label{e:power_polar} 
\Lap^k u=e^{2kt}\prod_{\ell=0}^{k-1}L(\partial_t+2\ell)U.
 \end{equation}
Using $d/p-d/q=2k$, we obtain from \eqref{e:power_polar}
\begin{equation}\label{e:norm_right} 
\||x|^{-\tau}\Lap^k u\|_{L^p(\R^d)}= \|\cL_{k,\tilde\tau}w\|_{L^p(\R\times\Sph^\nu)}, 
\end{equation}
where
\begin{equation}\label{e:conjugated} 
\cL_{k,\tilde\tau}\coloneqq \prod_{\ell=0}^{k-1}L(\partial_t-\tilde\tau+2\ell). 
\end{equation}
Consequently, to prove \eqref{e:carleman_intro}, it suffices to establish
\begin{equation}\label{e:cyl} 
\|w\|_{L^q(\R\times\Sph^\nu)}\lesssim \|\cL_{k,\tilde\tau}w\|_{L^p(\R\times\Sph^\nu)}, \qquad w\in C_0^\infty(\R\times\Sph^\nu), 
\end{equation}
uniformly when $\dist(\tilde\tau,\Z)\ge\delta_\circ$.

\subsection{Partial fractions}
To invert the operator in \eqref{e:conjugated} on each spherical harmonic subspace, we expand the reciprocal of its symbol in partial fractions. The eigenvalue of $\Lap_{\Sph^\nu}$ on the range of $\Pi_m^\nu$ is $-m(m+\nu-1)$. Thus, on this range the polynomial symbol of the differential operator \eqref{e:conjugated} is
\[P_{k,m}(z)\coloneqq\prod_{\ell=0}^{k-1}(z-a_{m,\ell})(z-b_{m,\ell}), \]
where
\begin{equation}\label{e:roots} 
a_{m,\ell}\coloneqq\tilde\tau-m-2\ell, \qquad b_{m,\ell}\coloneqq\tilde\tau+m+\nu-1-2\ell. 
\end{equation}
The roots within each family are distinct. Moreover, since $\nu+1>2k$,
\[ b_{m,\ell'}-a_{m,\ell}=2m+\nu-1+2(\ell-\ell')\ge 2m+\nu+1-2k>0 \]
for $0\le\ell,\ell'\le k-1$. Thus all the roots of $P_{k,m}$ are simple. By \eqref{e:roots} and \eqref{e:taucondition}, every root has absolute value at least $\delta_\circ$.

The two families of residues can be expressed using a single array. For $m\ge0$ and $0\le j\le k-1$, put
\begin{equation}\label{e:lambda} 
\lambda_{k,m,j}\coloneqq \frac{(-1)^j}{2^{k-1}j!(k-1-j)!} \prod_{i=0}^{k-1}\frac1{2m+\nu-1-2j+2i}. \end{equation}
At $b_{m,j}$ the product of the differences from the other $b$-roots is $2^{k-1}(-1)^j j!(k-1-j)!$, and the differences from the $a$-roots are the factors $2m+\nu-1-2j+2i$. Thus the residue at $b_{m,j}$ is $\lambda_{k,m,j}$. Reflection about $\tilde\tau+(\nu+1-2k)/2$ interchanges $b_{m,j}$ and $a_{m,k-1-j}$ and leaves the monic polynomial $P_{k,m}$ unchanged. Its derivative changes sign, so
\begin{equation}\label{e:pf} \frac1{P_{k,m}(z)}=\sum_{j=0}^{k-1}\lambda_{k,m,j} \left(\frac1{z-b_{m,j}}-\frac1{z-a_{m,k-1-j}}\right). \end{equation}
Every factor in the product denominator in \eqref{e:lambda} is at least $2m+\nu+1-2k$. Note that the coefficients $\lambda_{k,m,j}$ are independent of $\tilde\tau$. Since $2m+\nu-1-2j+2i\simeq_{\nu,k}1+m$ for all such $i,j$, we have
\begin{equation}\label{e:lambdabound}
|\lambda_{k,m,j}|\simeq_{\nu,k} \langle m\rangle^{-k}  
\end{equation}
uniformly in $m\ge0$ and $0\le j\le k-1$.

For $c\in\R\setminus\{0\}$, let $g_c$ be the fundamental solution of $\partial_t-c$ on $\R$ that decays at infinity. Explicitly,
\begin{equation}\label{e:gdef}
    g_c(t)=\begin{cases}
        \mathbf1_{(0,\infty)}(t)e^{ct},&c<0,\\
        -\mathbf1_{(-\infty,0)}(t)e^{ct},&c>0.
    \end{cases}
\end{equation}
In particular, $|g_c(t)|\le e^{-|c||t|}$, and $\widehat g_c(\xi)=(i\xi-c)^{-1}$ under the Fourier transform convention $\widehat f(\xi)=\int_\R e^{-it\xi}f(t)\dd t$.

Let $v=\cL_{k,\tilde\tau}w$. Taking the Fourier transform in $t$ and projecting onto spherical harmonics gives $\widehat{\Pi_m^\nu v}(\xi)=P_{k,m}(i\xi)\widehat{\Pi_m^\nu w}(\xi)$. From \eqref{e:pf} and Fourier inversion we obtain
\begin{equation}\label{e:inverse_ungrp}
w=\sum_{m=0}^\infty\sum_{j=0}^{k-1} \lambda_{k,m,j} \big(g_{b_{m,j}}-g_{a_{m,k-1-j}}\big)*_t \Pi_m^\nu v,
\end{equation}
where $*_t$ denotes convolution in $t$. For any smooth input $v$ with compact $t$-support, the series on the right-hand side converges absolutely and uniformly. Indeed, applying the bound $\|\Pi_m^\nu\|_{2\to\infty}\lesssim \langle m\rangle^{(\nu-1)/2}$ to $(1-\Lap_{\Sph^\nu})^N v$ yields
\[
\sup_t\|\Pi_m^\nu v(t,\cdot)\|_{L^\infty(\Sph^\nu)} \lesssim \langle m\rangle^{(\nu-1)/2-2N}\sup_t\|(1-\Lap_{\Sph^\nu})^N v(t,\cdot)\|_{L^2(\Sph^\nu)}
\]
for every nonnegative integer $N$. Since $\|g_c\|_1=|c|^{-1}\le\delta_\circ^{-1}$ for every characteristic root $c$ under \eqref{e:taucondition}, this rapid decay in $m$ together with \eqref{e:lambdabound} justifies the rearrangement of the series in \eqref{e:inverse_ungrp}. For $v=\cL_{k,\tilde\tau}w$, the sum and $w$ have the same spherical harmonic projections at every degree and hence agree by completeness.

\subsection{Grouping equal characteristic roots}\label{sub:group}

The key observation is that both roots in the $j$th term of \eqref{e:pf} depend on $m$ and $j$ only through the combination $n=m-2j$. Indeed, setting $m=n+2j$ gives
\[
b_{n+2j,j}=\tilde\tau+n+\nu-1,\qquad a_{n+2j,k-1-j}=\tilde\tau-n-2(k-1).
\]
The corresponding coefficient in \eqref{e:pf} takes the form
\begin{equation}\label{e:shiftlambda}
\lambda_{k,n+2j,j}=\frac{(-1)^j}{2^{k-1}j!(k-1-j)!}\prod_{i=0}^{k-1}\frac1{2n+\nu-1+2j+2i}.
\end{equation}
Since the radial kernel is independent of $j$ for each fixed $n$, we collect the corresponding spherical harmonic projections in the angular operator
\begin{equation}\label{e:Sn}
S_{k,n}\coloneqq\sum_{\substack{0\le j\le k-1\\n+2j\ge0}}\lambda_{k,n+2j,j}\Pi_{n+2j}^\nu,\qquad n\ge-2(k-1).
\end{equation}
The absolute convergence of the series in \eqref{e:inverse_ungrp} allows us to sum first in $j$ for each fixed $n$. By linearity of convolution, we obtain
\begin{equation}\label{e:inverse_grouped}
w=\sum_{n\ge-2(k-1)}\big(g_{\tilde\tau+n+\nu-1}-g_{\tilde\tau-n-2(k-1)}\big)*_t S_{k,n}v.
\end{equation}

For $n\ge0$, the sum defining $S_{k,n}$ contains all $k$ projections. For $-2(k-1)\le n<0$, only finitely many low degrees occur, and their contribution will be estimated separately.

\subsection{The zonal kernel and its finite differences}\label{sub:kernel}

We estimate the kernel of $\dif^r\Pi_n^\nu$ separately at angular distances below and above the scale $n^{-1}$. The parity of the kernel will give the corresponding estimates near the antipodal point. For an integer $\nu\ge2$, let $Z_n^\nu$ denote the zonal kernel of $\Pi_n^\nu$, so that
\[	\Pi_n^\nu f(\omega)=\int_{\Sph^\nu}Z_n^\nu(\omega\cdot\eta)f(\eta)\dd\sigma(\eta). \]
The addition formula for spherical harmonics expresses $Z_n^\nu$ as a constant multiple of the Gegenbauer polynomial $C_n^{((\nu-1)/2)}$. In terms of Jacobi polynomials, this gives
\begin{equation}\label{e:zonaljacobi}
Z_n^\nu(x)=\frac{\Gamma(\nu/2)(2n+\nu-1)\Gamma(n+\nu-1)}{|\Sph^\nu|\Gamma(\nu)\Gamma(n+\nu/2)}P_n^{(\mu,\mu)}(x),
\end{equation}
where $\mu=(\nu-2)/2$ (see \cite[Chapter~IV]{SW71} and \cite[(2.2)]{KwonDiff}). Define
\begin{equation}\label{e:D} 
D_{r,n}^\nu(\theta)=\dif^r Z_n^\nu(\cos\theta) =\sum_{j=0}^r(-1)^{r-j} \binom{r}{j}Z_{n+2j}^\nu(\cos\theta). 
\end{equation}
Since all the degrees $n+2j$ have the same parity, the symmetry $P_n^{(\mu,\mu)}(-x)=(-1)^nP_n^{(\mu,\mu)}(x)$ implies
\begin{equation}\label{e:parity}
D_{r,n}^\nu(\pi-\theta)=(-1)^nD_{r,n}^\nu(\theta).
\end{equation}
Thus, estimates for the kernel near the antidiagonal $\{(\omega,\eta):\omega=-\eta\}$ follow from those near the diagonal $\{(\omega,\eta):\omega=\eta\}$ by replacing $\eta$ by $-\eta$.

Put $N= n+(\nu-1)/2$. By the asymptotic expansion of Jacobi polynomials due to Frenzen and Wong \cite[Main Theorem]{FW85}, in the form stated in \cite[(2.4)]{KwonDiff}, for every positive integer $M$ and every $0<c<\pi$,
\begin{equation}\label{e:FW} 
Z_n^\nu(\cos\theta)=h_\nu(\theta)\sum_{\ell=0}^{M-1}A_\ell(\theta)w_\ell(n)J_{\mu+\ell}(N\theta) +E_{n,M}(\theta),\quad n\ge1,\quad 0\le\theta\le c, 
\end{equation}
where $J_\rho$ is the Bessel function of the first kind of order $\rho$. The functions $A_\ell$ are analytic on $[0,\pi)$, independent of $n$, with $A_0=1$. The remaining factors are
\begin{align}
    h_\nu(\theta)&=\frac{2^{\nu/2}\Gamma(\nu/2)}{|\Sph^\nu|\Gamma(\nu)}\theta^{-\mu}\left(\frac{\theta}{\sin\theta}\right)^{(\nu-1)/2},\label{e:h}\\
    w_\ell(n)&=N^{1-\mu-\ell}\frac{\Gamma(n+\nu-1)}{\Gamma(n+1)}.\label{e:cl}
\end{align}
Here and below, products involving $h_\nu$ and Bessel functions at $\theta=0$ are understood by continuity. The remainder in \eqref{e:FW} is given by
\[ E_{n,M}(\theta) =h_\nu(\theta)\theta^\mu \frac{N\Gamma(n+\nu-1)}{\Gamma(n+1)} O(N^{-M}), \]
where the $O$-term is uniform for $0\le\theta\le c$. Since $\theta^\mu h_\nu(\theta)$ extends to a smooth function on $[0,c]$ and
\[ \frac{N\Gamma(n+\nu-1)}{\Gamma(n+1)} \simeq n^{\nu-1}, \]
we obtain
\begin{equation}\label{e:FWerror} |E_{n,M}(\theta)| \lesssim_{M,c,\nu} n^{\nu-1-M}, \qquad n\ge1,\qquad 0\le\theta\le c. \end{equation}

We extend the definitions of $N$ and $w_\ell(n)$ to real $n\ge1$ using the same formulas. Since $\nu$ is an integer, the recurrence relation for the gamma function gives
\[	 \frac{\Gamma(n+\nu-1)}{\Gamma(n+1)} =\prod_{i=1}^{\nu-2}(n+i).	\]
Thus, the ratio on the left-hand side is a monic polynomial in $n$ of degree $\nu-2$. Applying the product rule to \eqref{e:cl} and using $N\simeq n$, we obtain
\begin{equation}\label{e:clder}
|\partial_n^j w_\ell(n)|\lesssim_{\nu,\ell,j}n^{\nu/2-\ell-j},\qquad n\ge1,
\end{equation}
for every nonnegative integer $j$.

For $h>0$ and $F\in C^r([t,t+rh])$, we recall the standard integral representation of forward differences
\begin{equation}\label{e:diff_integral} 
\Delta_h^r F(t)=\int_{[0,h]^r}F^{(r)}(t+s_1+\cdots+s_r)\dd s_1\cdots\dd s_r, 
\end{equation}
which follows by $r$ applications of the fundamental theorem of calculus. For $r=0$ this is understood as $F(t)$. In the proof below we apply \eqref{e:diff_integral} with $h=2$ only to the explicit main terms of \eqref{e:FW}.

\begin{lemma}\label{l:kernel}
Let $r\ge0$, $\nu\ge2$, and $n\ge1$ be integers, and let $0<c<\pi$. 
\begin{enumerate}
\item[\textup{(i)}] For every fixed $C_0>0$,
\begin{equation}\label{e:smallkernel}
 |D_{r,n}^\nu(\theta)|\lesssim_{r,\nu,C_0,c} n^{\nu-1-r}, \qquad 0\le\theta\le \min\{c,C_0/n\}. 
 \end{equation}
\item[\textup{(ii)}] Let $A>0$ and $c_0>0$ be fixed. On $c_0/n\le\theta\le c$, there is a representation
\begin{equation}\label{e:largekernel} 
D_{r,n}^\nu(\theta)=n^{(\nu-1)/2}\theta^{r-(\nu-1)/2} \sum_{\pm}e^{\pm iN\theta}a_{r,n}^\pm(\theta)+R_{r,n}(\theta), 
\end{equation}
where
\begin{equation}\label{e:amplitudesymbol} 
|\partial_n^j\partial_\theta^m a_{r,n}^\pm(\theta)|\lesssim_{j,m}n^{-j}\theta^{-m}, \qquad |R_{r,n}(\theta)|\lesssim_A n^{-A}. 
\end{equation}
The amplitudes $a_{r,n}^\pm(\theta)$ admit smooth extensions to real $n\ge1$ and $c_0/n\le\theta\le c$, for which the first estimate in \eqref{e:amplitudesymbol} holds for all nonnegative integers $j,m$. No estimates for derivatives of the remainder are asserted. The implicit constants may also depend on $\nu,r,c,c_0,A$, but not on $n$ or $\theta$.
\end{enumerate}
\end{lemma}

\begin{proof}
For (i), take $M=\max\{1,r\}$. For (ii), choose a positive integer $M\ge r$ such that $\nu-1-M\le-A$. By \eqref{e:D} and \eqref{e:FW} we have
\[	D_{r,n}^\nu(\theta)=\sum_{\ell=0}^{M-1}  h_\nu(\theta)A_\ell(\theta) \dif^r \bigl( w_\ell(n)J_{\mu+\ell}(N\theta) \bigr) + \dif^r E_{n,M}(\theta).	\]
By \eqref{e:FWerror},
\begin{equation}\label{e:errdiff} |\dif^r E_{n,M}(\theta)|\le\sum_{j=0}^r\binom rj|E_{n+2j,M}(\theta)| \lesssim n^{\nu-1-M}. \end{equation}
With these choices of $M$, the remainder is $O(n^{\nu-1-r})$ in (i) and $O(n^{-A})$ in (ii). It therefore remains to estimate the finite differences of the main terms of \eqref{e:FW}.

\stephead{Small angles} The Bessel function of the first kind has the power series expansion \cite[(10.2.2)]{DLMF}
\[	J_\rho(z)=\sum_{j=0}^\infty \frac{(-1)^j}{j!\Gamma(j+\rho+1)} \left(\frac z2\right)^{2j+\rho}.	\]
For $\rho\ge0$, the representation implies
\begin{equation}\label{e:besselsmall} 
|J_\rho^{(m)}(z)|\lesssim_{m,\rho,C}z^{\rho-m}, \qquad 0<z\le C, 
\end{equation}
for every nonnegative integer $m$ and every fixed $C>0$. We first estimate the $r$-th derivative of each main term of \eqref{e:FW} with respect to real $n\ge1$ under the assumption $0<\theta\le c$ and $n\theta\lesssim1$. Since $N\simeq n$, the argument $N\theta$ remains bounded. By the estimates \eqref{e:clder}, \eqref{e:besselsmall}, and $|h_\nu(\theta)A_\ell(\theta)|\lesssim_\ell\theta^{-\mu}$, we have
\begin{align*}
    \left|h_\nu(\theta)A_\ell(\theta)\partial_n^r \big(w_\ell(n)J_{\mu+\ell}(N\theta)\big)\right| &\lesssim \sum_{j=0}^r \left|h_\nu(\theta)A_\ell(\theta)\partial_n^j w_\ell(n) \theta^{r-j}J_{\mu+\ell}^{(r-j)}(N\theta)\right|\\
    &\lesssim \sum_{j=0}^r \theta^{-\mu}n^{\nu/2-\ell-j} \theta^{r-j}(n\theta)^{\mu+\ell-(r-j)} \\
    &\lesssim n^{\nu-1-r}\theta^\ell \lesssim n^{\nu-1-r}.
\end{align*}
Here the implicit constants may depend on $c$ and the fixed upper bound for $n\theta$. If $0<\theta\le\min\{c,C_0/n\}$, then for $S\coloneqq s_1+\cdots+s_r$ with $(s_1, \ldots, s_r)\in[0,2]^r$ we have
\[	n+S\simeq_r n,\quad (n+S)\theta\le(1+2r)C_0.	\]
Hence the preceding derivative estimate holds uniformly at $n+S$. Applying \eqref{e:diff_integral}, we obtain
\[	\left|h_\nu(\theta)A_\ell(\theta)\dif^r \big(w_\ell(n)J_{\mu+\ell}(N\theta)\big)\right| \lesssim n^{\nu-1-r}.	\]
Summing over $0\le\ell\le M-1$ and using \eqref{e:errdiff}, we obtain \eqref{e:smallkernel} for $\theta>0$. The estimate at $\theta=0$ follows by continuity.

\stephead{Oscillatory region} The representation of $J_\rho$ in terms of Hankel functions \cite[(10.4.4)]{DLMF} gives
\[ J_\rho(z)=e^{iz}b_\rho^+(z)+e^{-iz}b_\rho^-(z),\qquad b_\rho^+(z)=\tfrac12e^{-iz}H_\rho^{(1)}(z),\qquad b_\rho^-(z)=\tfrac12e^{iz}H_\rho^{(2)}(z). \]
The large-argument expansions \cite[(10.17.5)--(10.17.6)]{DLMF} give $b_\rho^\pm(z)=O(|z|^{-1/2})$ uniformly in the sector $|\arg z|\le\pi/4$. For $x>0$, the disk $|z-x|\le x/2$ lies in this sector and satisfies $|z|\simeq x$. Applying Cauchy's estimates for sufficiently large $x$ and using smoothness on compact subintervals of $(0,\infty)$, we obtain
\begin{equation}\label{e:besselsymbol}
|(b_\rho^\pm)^{(j)}(x)|\lesssim_{j,\rho,c_0}x^{-1/2-j},\qquad x\ge c_0.
\end{equation}
Thus the main terms of \eqref{e:FW} can be written as $\sum_\pm e^{\pm iN\theta}F^\pm(n,\theta)$, where
\[ F^\pm(n,\theta)=h_\nu(\theta)\sum_{\ell=0}^{M-1}A_\ell(\theta)w_\ell(n)b_{\mu+\ell}^\pm(N\theta). \]
For real $n\ge1$ and $c_0/n\le\theta\le c$ these amplitudes satisfy
\begin{equation}\label{e:mixedsymbol} |\partial_\theta^m\partial_n^j F^\pm(n,\theta)| \lesssim_{m,j} n^{(\nu-1)/2-j}\theta^{-(\nu-1)/2-m}. \end{equation}
Indeed, $\partial_n^j b_\rho^\pm(N\theta)=\theta^j(b_\rho^\pm)^{(j)}(N\theta)$. After $m$ derivatives in $\theta$, a term with $u$ derivatives on $\theta^j$ is bounded, by \eqref{e:besselsymbol}, by a constant times
\[ \theta^{j-u}N^{m-u}(N\theta)^{-1/2-j-m+u} \lesssim n^{-1/2-j}\theta^{-1/2-m}. \]
By \eqref{e:h} and the analyticity of $A_\ell$, we also have $|\partial_\theta^m(h_\nu A_\ell)|\lesssim\theta^{-\mu-m}$. Using $\mu+1/2=(\nu-1)/2$, we combine these bounds with \eqref{e:clder} and the product rule to obtain \eqref{e:mixedsymbol}.

Apply \eqref{e:diff_integral} to $e^{\pm iN\theta}F^\pm(n,\theta)$. Each derivative falling on the phase contributes $\pm i\theta$, and each derivative on $F^\pm$ gains $n^{-1}\lesssim\theta$. After extracting $e^{\pm iN\theta}n^{(\nu-1)/2}\theta^{r-(\nu-1)/2}$ and writing $S=s_1+\cdots+s_r$, we obtain
\[ a_{r,n}^\pm(\theta)=n^{-(\nu-1)/2}\sum_{j=0}^r\binom rj(\pm i)^{r-j}\theta^{(\nu-1)/2-j} \int_{[0,2]^r}e^{\pm iS\theta}(\partial_n^jF^\pm)(n+S,\theta)\dd\mathbf s. \]
The displayed formula defines a smooth extension of $a_{r,n}^\pm(\theta)$ to real $n\ge1$ with $c_0/n\le\theta\le c$. Put $\gamma=(\nu-1)/2$. Since $n+S\simeq_r n$ and $(n+S)\theta\ge c_0$, the estimate \eqref{e:mixedsymbol} and the product rule give
\[
\left|\partial_n^u\partial_\theta^m\left[n^{-\gamma}\theta^{\gamma-j}e^{\pm iS\theta}(\partial_n^jF^\pm)(n+S,\theta)\right]\right|\lesssim_{u,m}n^{-u}\theta^{-m}(n\theta)^{-j}
\]
uniformly for $\mathbf s\in[0,2]^r$ and all nonnegative integers $u,m$. Indeed, each derivative in $n$ gains a factor $n^{-1}$, while each derivative in $\theta$ costs at most a factor $\theta^{-1}$. The latter also holds for the factor $e^{\pm iS\theta}$ since both $S$ and $\theta$ are bounded. As $n\theta\ge c_0$, integration over $[0,2]^r$ and summation over $0\le j\le r$ yield the amplitude estimates in \eqref{e:amplitudesymbol}. Together with $R_{r,n}=\dif^r E_{n,M}=O(n^{-A})$ from \eqref{e:errdiff}, this proves \eqref{e:largekernel} and completes the proof.
\end{proof}

\subsection{A uniform estimate for localized oscillatory integrals}\label{sub:osc}

To sum the oscillatory terms in \eqref{e:largekernel} over dyadic annuli, we need an estimate uniform in the angular scale $\epsilon$. Write $\theta(\omega,\eta)\coloneqq\arccos(\omega\cdot\eta)$ for $\omega,\eta\in\Sph^\nu$. We use the rescaled estimate of \cite[Lemma~2.5 and (2.16)]{KwonDiff} in the classical range of Stein \cite{Stein86}.

\begin{lemma}\label{l:osc}
Let $\nu\ge2$ and suppose that $1\le p\le q\le\infty$ satisfy
\begin{equation}\label{e:CSrange}
\frac1q\le\frac{\nu-1}{\nu+1}\left(1-\frac1p\right), \qquad q\ge\frac{2(\nu+1)}{\nu-1}.
\end{equation}
For $\beta\in C_0^\infty(\R)$ supported in $[1/2,2]$, define
\[
\cT_{N,\epsilon}f(\omega)=\int_{\Sph^\nu}e^{\pm iN\theta(\omega,\eta)}\beta\big(\theta(\omega,\eta)/\epsilon\big)f(\eta)\dd\sigma(\eta).
\]
There exists $\epsilon_0>0$, depending only on $\nu$, such that for $0<\epsilon\le\epsilon_0$ and $N\epsilon\ge1$ we have
\begin{equation}\label{e:osc}
\|\cT_{N,\epsilon}f\|_{L^q(\Sph^\nu)}\le C\epsilon^{\nu(1+1/q-1/p)}(N\epsilon)^{-\nu/q}\|\beta\|_{C^{M_0}}\|f\|_{L^p(\Sph^\nu)},
\end{equation}
where the integer $M_0\ge0$ and the constant $C$ depend only on $\nu,p,q$.
\end{lemma}

\begin{proof}
To include the fixed-scale estimate \eqref{e:fixedosc} below, we prove \eqref{e:osc} for $0<\epsilon\le1$, $N\epsilon\ge1$, and $\supp\beta\subset K$, where $K$ is any compact subinterval of $(0,\pi)$. In this more general form, $M_0$ and $C$ may also depend on $K$. We use polar coordinates for $\eta$ so that the rank and curvature conditions reduce to the same calculation at every scale.

\stephead{Rescaling} Write $B(o,r)=\{\omega\in\Sph^\nu:\theta(o,\omega)<r\}$ and fix a closed interval $I=[a,b]\subset(0,\pi)$ containing $K$ in its interior. For $\omega\in B(o,c\epsilon)$ with $c>0$ sufficiently small, the triangle inequality gives $\theta(o,\eta)/\epsilon\in I$ whenever $\theta(\omega,\eta)/\epsilon\in K$. After a rotation, we may assume that $o=e_{\nu+1}$. We use rescaled graph coordinates for $\omega$ and rescaled spherical polar coordinates for $\eta$, writing
\[\omega=\omega_\epsilon(x)=\big(\epsilon x,\sqrt{1-\epsilon^2|x|^2}\big), \qquad
\eta=\eta_\epsilon(s,\xi)=\big(\sin(\epsilon s)\xi,\cos(\epsilon s)\big),\]
where $x\in\R^\nu$, $|x|\le c$, $s\in I$, and $\xi\in\Sph^{\nu-1}$. In these coordinates,
\[
\dd\sigma(\omega)=\epsilon^\nu\frac{\dd x}{\sqrt{1-\epsilon^2|x|^2}},\qquad
\dd\sigma(\eta)=\epsilon^\nu\left(\frac{\sin(\epsilon s)}{\epsilon}\right)^{\nu-1}\dd s\dd\sigma_{\nu-1}(\xi).
\]
Since $\sin(\epsilon s)/\epsilon\simeq 1$ for $s\in I$, both densities are comparable to $\epsilon^\nu$.

The rescaled phase is
\[
\Phi_\epsilon(x,s,\xi)\coloneqq\epsilon^{-1}\theta\big(\omega_\epsilon(x),\eta_\epsilon(s,\xi)\big).
\]
To see that $\Phi_\epsilon$ extends smoothly to $\epsilon=0$, put $V_\epsilon=(\omega_\epsilon(x)-\eta_\epsilon(s,\xi))/\epsilon$. This quotient extends smoothly to $V_0=(x-s\xi,0)$. Since $|\omega-\eta|=2\sin(\theta(\omega,\eta)/2)$, we have
\[
\Phi_\epsilon=|V_\epsilon|\frac{\arcsin(\epsilon|V_\epsilon|/2)}{\epsilon|V_\epsilon|/2}.
\]
At $x=0$ we have $|V_\epsilon|=2\sin(\epsilon s/2)/\epsilon\simeq1$ and $\epsilon|V_\epsilon|/2\le\sin(b/2)<1$. By continuity and compactness, for $|x|\le c$ with $c>0$ sufficiently small, $|V_\epsilon|$ is bounded away from zero and $\epsilon|V_\epsilon|/2$ is bounded away from one, uniformly in $\epsilon,s,\xi$. Since $(\arcsin u)/u$ extends smoothly across $u=0$, the preceding formula gives a smooth extension of $\Phi_\epsilon$ to $\epsilon=0$ with $\Phi_0(x,s,\xi)=|x-s\xi|$. In particular, all derivatives of $\Phi_\epsilon$ with respect to $x,s,\xi$ are bounded uniformly in $0\le\epsilon\le1$.

\stephead{The Carleson--Sj\"olin conditions} For fixed $s\in I$ and $0<\epsilon\le1$, differentiating in $x$ at the origin gives
\[
\nabla_x\Phi_\epsilon(0,s,\xi)=-\frac{\sin(\epsilon s)}{\sqrt{1-\cos^2(\epsilon s)}}\,\xi=-\xi.
\]
This identity extends to $\epsilon=0$ by continuity. By a finite partition of unity on $\Sph^{\nu-1}$, we may localize $\xi$ to a small neighborhood of a point $\xi_0\in\Sph^{\nu-1}$. Since
\[
\Phi_\epsilon(Rx,s,R\xi)=\Phi_\epsilon(x,s,\xi)
\quad\text{for every } R\in SO(\nu),
\]
we may assume that $\xi_0=e_\nu$ by rotating $x$ and $\xi$ simultaneously. We can therefore write $\xi=\xi(y)=(y,\sqrt{1-|y|^2})$ for $y\in\R^{\nu-1}$ near the origin. Set $\phi(x,y)=\Phi_\epsilon(x,s,\xi(y))$. Since $\nabla_x\phi(0,y)=-\xi(y)$, we obtain
\[
\nabla_{xy}^2\phi(0,0)=\begin{pmatrix}-I_{\nu-1}\\ 0\end{pmatrix},\qquad
\nabla_y^2\partial_{x_\nu}\phi(0,0)=I_{\nu-1}.
\]
The first matrix has rank $\nu-1$. For a unit vector $v$ orthogonal to its columns, the curvature condition requires that $\nabla_y^2(v\cdot\nabla_x\phi)$ be nonsingular, with $v$ held fixed when differentiating (see \cite[(2.5)--(2.6)]{KwonDiff}). At the origin we can take $v=e_\nu$, so this Hessian is exactly the second matrix. Since the upper $(\nu-1)\times(\nu-1)$ block of $\nabla_{xy}^2\phi(0,0)$ is invertible, it remains invertible near the origin. Hence we can choose a smooth unit vector $v(x,y)$ orthogonal to the columns of $\nabla_{xy}^2\phi(x,y)$ with $v(0,0)=e_\nu$. The matrix
\[
\sum_{j=1}^\nu v_j(x,y)\nabla_y^2\partial_{x_j}\phi(x,y)
\]
equals $I_{\nu-1}$ at the origin and therefore remains positive definite in a sufficiently small neighborhood. By the smooth dependence of the phase on all variables and the compactness of $[0,1]\times I$, both nondegeneracy conditions hold uniformly in $\epsilon$ and $s$ on a common neighborhood of the origin.

\stephead{Application of Stein's theorem} For $s\in I$ let
\[
T_s g(x)=\int_{\Sph^{\nu-1}}e^{\pm iN\epsilon\Phi_\epsilon(x,s,\xi)}\beta\big(\Phi_\epsilon(x,s,\xi)\big)g(\xi)\dd\sigma_{\nu-1}(\xi).
\]
Decreasing $c$ if necessary, we insert a fixed smooth cutoff in $x$ equal to one for $|x|\le c$ and supported in a sufficiently small neighborhood of the origin. Applying Stein's theorem \cite{Stein86} on each patch at frequency $N\epsilon$ and summing over the patches, we obtain for $(p,q)$ satisfying \eqref{e:CSrange}
\[
\|T_s g\|_{L^q(|x|\le c)}\lesssim (N\epsilon)^{-\nu/q}\|\beta\|_{C^{M_0}}\|g\|_{L^p(\Sph^{\nu-1})}.
\]
The phase bounds and the two conditions verified above are uniform in $s$ and $\epsilon$. By the chain rule, the $C^{M_0}$ norm of the localized amplitude is bounded by a constant times $\|\beta\|_{C^{M_0}}$, uniformly in $s$ and $\epsilon$. The asserted dependence on $\beta$ therefore follows from \cite[(2.8)]{KwonDiff}.

Using the two formulas for surface measure and Minkowski's inequality, we obtain
\begin{align*}
\|\cT_{N,\epsilon}f\|_{L^q(B(o,c\epsilon))}
&\lesssim \epsilon^{\nu+\nu/q}(N\epsilon)^{-\nu/q}\|\beta\|_{C^{M_0}}\int_I\|f(\eta_\epsilon(s,\cdot))\|_{L^p(\Sph^{\nu-1})}\dd s\\
&\lesssim \epsilon^{\nu(1+1/q-1/p)}(N\epsilon)^{-\nu/q}\|\beta\|_{C^{M_0}}\|f\|_{L^p(B(o,b\epsilon))},
\end{align*}
where the last inequality follows from H\"older's inequality in $s$ and the change of variables in $\eta$.

Finally, choose a maximal $c\epsilon$-separated set of centers $o_j$ and put $B_j=B(o_j,c\epsilon)$ and $B_j^*=B(o_j,b\epsilon)$. The caps $B_j$ cover $\Sph^\nu$, and the enlarged caps $B_j^*$ have bounded overlap since the caps $B(o_j,c\epsilon/2)$ are pairwise disjoint. Taking the $l^q$ norm of the preceding local estimate in $j$ and using
\[
\left(\sum_j\|f\|_{L^p(B_j^*)}^q\right)^{1/q}
\le \left(\sum_j\|f\|_{L^p(B_j^*)}^p\right)^{1/p}
\lesssim \|f\|_{L^p(\Sph^\nu)},
\]
with the usual modifications when an exponent is infinite, we obtain \eqref{e:osc}. Here the first inequality follows from $p\le q$ and the second from the bounded overlap of the enlarged caps. The lemma follows by taking $K=[1/2,2]$ and $\epsilon_0=1$.
\end{proof}

Let $K$ be a compact subinterval of $(0,\pi)$. At the fixed scale $\epsilon=1$, the number of caps is bounded in terms of $\nu$ and $K$. Since all $l^p$ norms on a fixed finite index set are equivalent, the summation argument above no longer requires $p\le q$. Thus, for every $1\le p,q\le\infty$ satisfying \eqref{e:CSrange}, we have
\begin{equation}\label{e:fixedosc}
\left\|\int_{\Sph^\nu}e^{\pm iN\theta(\omega,\eta)}b(\theta(\omega,\eta))f(\eta)\dd\sigma(\eta)\right\|_{L^q(\Sph^\nu)}
\lesssim N^{-\nu/q}\|b\|_{C^{M_1}}\|f\|_{L^p(\Sph^\nu)}
\end{equation}
for $N\ge1$ and $b\in C_0^\infty((0,\pi))$ supported in $K$ (see also \cite[Section~3.1]{KL18}). The integer $M_1\ge0$ and the implicit constant depend only on $\nu,p,q$ and $K$.

\subsection{Dyadic decomposition and summation}\label{sub:dyad}
We prove Proposition~\ref{p:projection} together with the restricted weak-type estimates \eqref{e:proj_rw} at $B$ and $B'$ in Theorem~\ref{t:angular}\,\textup{(ii)}. At $B$, the localized estimates are directly summable over dyadic scales for $r\le k-2$, whereas for $r=k-1$ we use Bourgain's summation lemma to avoid a logarithmic loss. Duality and interpolation then give the remaining estimates.

Since each $\dif^r\Pi_n^\nu$ has a smooth kernel, it is bounded from $L^p$ to $L^q$ for all $1\le p,q\le\infty$. Thus, we may assume that $n$ is sufficiently large in terms of $\nu,k$. Fix $\epsilon_0$ as in Lemma~\ref{l:osc}, decreasing it if necessary so that it is dyadic and $4\epsilon_0<\pi$. Choose a nonincreasing smooth function $\chi$ on $[0,\infty)$ with $0\le\chi\le1$ such that $\chi=1$ on $[0,1]$ and $\chi=0$ on $[2,\infty)$. Set $\psi(s)=\chi(s)-\chi(2s)$, so that $\supp\psi\subset[1/2,2]$. Define $\epsilon_j= 2^{-j}\epsilon_0$ and let $j_*=j_*(n)$ be the unique nonnegative integer such that $n^{-1}\le\epsilon_{j_*}<2n^{-1}$. The identity
\begin{equation}\label{e:partition}
 \chi(\theta/\epsilon_0)=\chi(2\theta/\epsilon_{j_*})+\sum_{j=0}^{j_*} \psi(\theta/\epsilon_j) 
 \end{equation}
decomposes the kernel localized by $\chi(\theta/\epsilon_0)$ into a part supported in $\theta\lesssim n^{-1}$ and dyadic annular parts. By \eqref{e:parity}, the part localized by $\chi((\pi-\theta)/\epsilon_0)$ can be treated in the same way. The remaining cutoff
\begin{equation}\label{e:partition1}
	1-\chi(\theta/\epsilon_0)-\chi((\pi-\theta)/\epsilon_0)
\end{equation}
is supported in $[\epsilon_0,\pi-\epsilon_0]$. In what follows, we use Lemma~\ref{l:kernel} with $c=\pi-\epsilon_0$.

For the estimates below set
\[ E_r(p,q)= \nu\left(\frac1p-\frac1q\right)-(r+1). \]

\stephead{Near-diagonal part} Let $T_{r,n}^{\mathrm{near}}$ denote the operator with kernel
\[ \chi(2\theta/\epsilon_{j_*})D_{r,n}^\nu(\theta), \qquad \theta=\theta(\omega,\eta). \]
By \eqref{e:smallkernel}, the absolute value of this kernel is bounded by $Cn^{\nu-1-r}\mathbf1_{\{\theta\le 2/n\}}$. The surface measure of such a cap is $O(n^{-\nu})$, uniformly in its center. Young's inequality for integral operators therefore gives 
\begin{equation}\label{e:nearop} \|T_{r,n}^{\mathrm{near}}\|_{p\to q} \lesssim n^{E_r(p,q)}, \qquad 1\le p\le q\le\infty. 
\end{equation}

\stephead{Dyadic annuli} For $0\le j\le j_*$, consider the localized kernel $\psi(\theta/\epsilon_j)D_{r,n}^\nu(\theta)$. On its support, $1/(2n)\le\theta\le2\epsilon_0$, so that Lemma~\ref{l:kernel}\,\textup{(ii)} applies with $c_0=1/2$. We first estimate the oscillatory terms in \eqref{e:largekernel}. For $\epsilon=\epsilon_j$ and either sign, set
\[ \beta_{r,n,\epsilon}^\pm(s)= \psi(s)s^{r-(\nu-1)/2}a_{r,n}^\pm(\epsilon s), \qquad 1/2\le s\le2, \]
and extend $\beta_{r,n,\epsilon}^\pm$ by zero outside $[1/2,2]$. By \eqref{e:amplitudesymbol},
\[ |\partial_s^m a_{r,n}^\pm(\epsilon s)|\lesssim_m\epsilon^m(\epsilon s)^{-m}=s^{-m}. \]
Consequently, for every integer $m\ge 0$, $\|\beta_{r,n,\epsilon}^\pm\|_{C^m}\lesssim_m 1$ uniformly in $n$ and $\epsilon$. Since $N\epsilon\ge n\epsilon\ge1$, Lemma~\ref{l:osc} applies to these amplitudes. Let $T_{r,n,\epsilon}$ denote the operator with kernel
\[ n^{(\nu-1)/2}\epsilon^{r-(\nu-1)/2} \sum_\pm e^{\pm iN\theta} \beta_{r,n,\epsilon}^\pm(\theta/\epsilon). \]
By Lemma~\ref{l:osc}, the operator $T_{r,n,\epsilon}$ has norm
\begin{align}
    \|T_{r,n,\epsilon}\|_{p\to q} &\lesssim n^{(\nu-1)/2}\epsilon^{r-(\nu-1)/2} \epsilon^{\nu(1+1/q-1/p)}(N\epsilon)^{-\nu/q}\notag\\
    &\lesssim n^{(\nu-1)/2-\nu/q}\epsilon^{r+(\nu+1)/2-\nu/p} \notag \\
    &=n^{E_r(p,q)}(n\epsilon)^{r+(\nu+1)/2-\nu/p},\label{e:dyadic}
\end{align}
provided that $1\le p\le q\le\infty$ and \eqref{e:CSrange} holds. The summation of \eqref{e:dyadic} over the dyadic scales will be carried out below at the relevant exponent pairs.

The sum of the kernels of the dyadic remainders is
\[ R_{r,n}(\theta) \sum_{j=0}^{j_*}\psi(\theta/\epsilon_j). \]
By the second estimate in \eqref{e:amplitudesymbol}, its absolute value is bounded by $C_A n^{-A}$. Since $\Sph^\nu$ has finite measure, the corresponding operator has $L^p\to L^q$ norm $O(n^{-A})$ for all $1\le p,q\le\infty$. Here $A>0$ may be chosen arbitrarily large.

\stephead{Away from the diagonal and antidiagonal} Let $T_{r,n}^{\mathrm{far}}$ denote the operator with kernel
\[ \bigl(1-\chi(\theta/\epsilon_0) -\chi((\pi-\theta)/\epsilon_0)\bigr) D_{r,n}^\nu(\theta). \]
Use the representation \eqref{e:largekernel} on a fixed interval $[\epsilon_0,\pi-\epsilon_0]$. After multiplication by the cutoff in this region, $\theta^{r-(\nu-1)/2}a_{r,n}^\pm(\theta)$ has uniformly bounded derivatives. The estimate \eqref{e:fixedosc} and the remainder bound yield
\begin{equation}\label{e:farop} \|T_{r,n}^{\mathrm{far}}\|_{p\to q}\lesssim n^{(\nu-1)/2-\nu/q}+n^{-A} \end{equation}
under \eqref{e:CSrange}. 

\stephead{Estimates at $B$ and its dual point} By \eqref{e:Bpoint}, the coordinates of $B$ satisfy
\begin{equation}\label{e:Bidentities} 
\frac1{p_k}=\frac{\nu+2k-1}{2\nu},\qquad \frac1{q_k}=\frac{\nu-1}{\nu+1}\left(1-\frac1{p_k}\right),\qquad \frac1{p_k}-\frac1{q_k}=\frac{2k}{\nu+1}. 
\end{equation}
Since $\nu+1>2k$, we have $1/2<1/p_k<1$ and $0<1/q_k<(\nu-1)/(2(\nu+1))$. Thus $B$ satisfies \eqref{e:CSrange}. At this point the exponent of $n\epsilon$ in \eqref{e:dyadic} is
\begin{equation}\label{e:exponentB}
r+\frac{\nu+1}{2}-\frac{\nu}{p_k}=r+1-k.
\end{equation}
If $0\le r\le k-2$, this number is negative. Since $n\epsilon_j\simeq 2^{j_*-j}$, summing \eqref{e:dyadic} gives
\[ \left\|\sum_{j=0}^{j_*} T_{r,n,\epsilon_j}\right\|_{p_k\to q_k} \lesssim n^{E_r(p_k,q_k)}\sum_{j=0}^{j_*} 2^{(j_*-j)(r+1-k)} \lesssim n^{E_r(p_k,q_k)}. \]
The near-diagonal bound \eqref{e:nearop} is of the same order, while \eqref{e:farop} gives a smaller bound since
\[
E_r(p_k,q_k)-\left(\frac{\nu-1}{2}-\frac{\nu}{q_k}\right)=k-1-r>0.
\]
This proves the strong-type estimate \eqref{e:proj_main} at $B$ when $r\le k-2$.

If $r=k-1$, the exponent in \eqref{e:exponentB} vanishes, so direct summation of \eqref{e:dyadic} would introduce a logarithmic loss. To avoid this loss, we perturb $B$ along the boundary line in \eqref{e:CSrange}. More precisely, for sufficiently small $h>0$ define $p_\pm$ and $q_\pm$ by
\[ \frac1{p_\pm}=\frac1{p_k}\pm h,\qquad \frac1{q_\pm}=\frac{\nu-1}{\nu+1}\left(1-\frac1{p_\pm}\right). \]
Since $q_k>2(\nu+1)/(\nu-1)$ and $1<p_k<q_k<\infty$, both points $(1/p_\pm,1/q_\pm)$ remain in Stein's range \eqref{e:CSrange} and satisfy $1<p_\pm<q_\pm<\infty$ for all such $h$. By \eqref{e:dyadic} and the fact that $n\epsilon_j\simeq 2^{j_*-j}$, we have
\[    \|T_{k-1,n,\epsilon_j}\|_{p_\pm\to q_\pm} \lesssim n^{E_{k-1}(p_\pm,q_\pm)}2^{\mp(j_*-j)\nu h}.	\]
Applying Bourgain's summation lemma (see \cite{Bourgain85} and \cite[Lemma~2.9]{KwonDiff}) with $j_*-j$ as the summation index, we obtain
\[ \left\|\sum_{j=0}^{j_*} T_{k-1,n,\epsilon_j}f \right\|_{L^{q_k,\infty}} \lesssim n^{E_{k-1}(p_k,q_k)}\|f\|_{L^{p_k,1}}. \]
Here we have used the fact that $E_{k-1}(p,q)$ is affine in $(1/p,1/q)$ and that $B$ is the midpoint of $(1/p_-,1/q_-)$ and $(1/p_+,1/q_+)$. The near and far parts satisfy strong-type bounds with the same power of $n$ at $B$ by \eqref{e:nearop} and \eqref{e:farop}. Combining these estimates with those for the remainders and the corresponding antipodal pieces proves \eqref{e:proj_rw} at $B$.

\stephead{Duality and interpolation} The operator $\dif^r\Pi_n^\nu$ is self-adjoint, since each $\Pi_m^\nu$ is self-adjoint and the coefficients are real. Moreover, $E_r(q',p')=E_r(p,q)$. Thus duality gives the corresponding estimates at $B'$. In the restricted weak-type case, we pair against $L^{q',1}$ and use $(L^{p,1})^*=L^{p',\infty}$ for $1<p<\infty$.

For $r\le k-2$, interpolation gives the strong-type estimate \eqref{e:proj_main} throughout $[B,B']$. For $r=k-1$, real interpolation between the two restricted weak-type estimates (see \cite[Theorem~5.3.2]{BL76}) gives $L^{p,p}\to L^{q,p}$ whenever $(1/p,1/q)$ lies in the open segment $(B,B')$. Since $L^{p,p}=L^p$ and $L^{q,p}\subset L^q$ for $p<q$, this gives the desired strong-type estimate there. In both cases, the interpolated power of $n$ is the required one, since $E_r(p,q)$ is constant along the segment, where $1/p-1/q=2k/(\nu+1)$. This completes the proof of Proposition~\ref{p:projection}.

\section{Proof of the Carleman inequalities}\label{sec:carleman}

The angular estimates in Proposition~\ref{p:projection} give a different power of the degree for each order of difference. We show that the corresponding coefficients in $S_{k,n}$ compensate for this variation. We then exploit the oscillation of the projection kernels as the degree varies to prove the interval estimate \eqref{e:interval}. Combined with fractional integration in the radial variable, this estimate yields the Carleman inequality throughout the range in Theorem~\ref{t:carleman}.

\subsection{Cancellation among the partial fraction coefficients}\label{sub:coeff}

In the expansion of $S_{k,n}$ in forward differences, the coefficient of $\dif^r\Pi_n^\nu$ is a constant multiple of a difference of order $k-1-r$ of a rational function. We compute these coefficients explicitly using Newton's forward formula and an elementary identity for reciprocal factorials.

\begin{lemma}\label{l:coeff}
Let $k$ and $\nu$ be positive integers such that $\nu+1>2k$. For $n\ge0$, we have
\begin{equation}\label{e:Newton} S_{k,n}=\sum_{r=0}^{k-1}c_{k,r}(n)\dif^r\Pi_n^\nu, \end{equation}
where
\begin{equation}\label{e:ckexact} c_{k,r}(n)=\frac{(-1)^r(2k-2-r)!}{2^r(k-1)!r!(k-1-r)!} \prod_{\ell=r}^{2k-2}\frac1{2n+\nu-1+2\ell}. \end{equation}
In particular,
\begin{equation}\label{e:ckbound} |c_{k,r}(n)|\simeq_{\nu,k}\ang^{-(2k-1-r)}. \end{equation}
\end{lemma}

\begin{proof}
Recall that $E_2$ denotes the shift operator with step two. The binomial expansion of $E_2^j=(I+\dif)^j$ gives Newton's forward formula (see, for instance, Jordan \cite[Chapter~I, \S6]{Jordan}). For the sequence of spherical harmonic projections, this gives
\begin{equation}\label{e:Newton_forward} \Pi_{n+2j}^\nu=\sum_{r=0}^j\binom jr\dif^r\Pi_n^\nu. \end{equation}
Inserting \eqref{e:Newton_forward} in \eqref{e:Sn} and interchanging the two finite sums gives \eqref{e:Newton} with
\[ c_{k,r}(n)\coloneqq \sum_{j=r}^{k-1}\binom jr\lambda_{k,n+2j,j}. \]
Each factor in the product in \eqref{e:shiftlambda} depends on $j$ through the same shift by $2j$. Put
\[	F_k(t)=\prod_{i=0}^{k-1}(t+2i)^{-1},\qquad t>0.	\]
Using $\binom{k-1}{j}\binom jr=\binom{k-1}{r}\binom{k-1-r}{j-r}$ and writing $\ell=j-r$ gives
\begin{align}
    c_{k,r}(n) &=\frac{(-1)^r}{2^{k-1}r!(k-1-r)!} \sum_{\ell=0}^{k-1-r}(-1)^\ell\binom{k-1-r}{\ell} F_k(2n+\nu-1+2r+2\ell)\notag\\
    &=\frac{(-1)^{k-1}}{2^{k-1}r!(k-1-r)!} (\dif^{k-1-r}F_k)(2n+\nu-1+2r).\label{e:ckdiff}
\end{align}
Since $F_k(t+2)=tF_{k+1}(t)$ and $F_k(t)=(t+2k)F_{k+1}(t)$, we have
\[	(\dif F_k)(t)=F_k(t+2)-F_k(t)=-2kF_{k+1}(t).	\]
Iterating this identity gives (cf.~\cite[\S16, (6)]{Jordan})
\[	(\dif^{k-1-r}F_k)(t)=(-2)^{k-1-r}\frac{(2k-2-r)!}{(k-1)!}F_{2k-1-r}(t).	\]
We evaluate this identity at $t=2n+\nu-1+2r$ and substitute the result into \eqref{e:ckdiff} to obtain \eqref{e:ckexact}. Since the product in \eqref{e:ckexact} has $2k-1-r$ factors, each comparable to $\ang^{-1}$, \eqref{e:ckbound} follows.
\end{proof}

\begin{remark}\label{r:examples}
The complementary roles of the two cancellations are already apparent for $k=2$. In fact,
\[
S_{2,n}= \frac{2\Pi_n^\nu}{(2n+\nu-1)(2n+\nu+1)(2n+\nu+3)} -\frac{\dif\Pi_n^\nu}{2(2n+\nu+1)(2n+\nu+3)}.
\]
The first coefficient gains one power of the degree. In the second term, the projection difference supplies the same gain by Proposition~\ref{p:projection} for $(1/p,1/q)\in(B,B')$.
\end{remark}

\subsection{The grouped spectral estimate}
We now estimate the grouped operator $S_{k,n}$ by combining the coefficient bounds in \eqref{e:ckbound} with the estimates for differences of spherical harmonic projections in Proposition~\ref{p:projection}.
\begin{proposition}\label{p:grouped}
Let $\nu+1>2k$ and $(1/p,1/q)\in(B,B')$. Then we have the estimate \eqref{e:groupbound}, namely,
\[
\|S_{k,n}\|_{p\to q}\lesssim \ang^{-2k/(\nu+1)}, \qquad n\ge0.
\]
Moreover, for $-2(k-1)\le n<0$, the bound $\|S_{k,n}\|_{p\to q}\lesssim1$ holds for all $1\le p,q\le\infty$.\end{proposition}
\begin{proof}
By Proposition~\ref{p:projection} and the scaling condition $1/p-1/q=2k/(\nu+1)$, we have for $0\le r\le k-1$
\[
\|\dif^r\Pi_n^\nu\|_{p\to q} \lesssim\ang^{\nu(1/p-1/q)-(r+1)} =\ang^{2k-1-r-2k/(\nu+1)}.
\]
Combining this with \eqref{e:Newton} and \eqref{e:ckbound} yields
\[	\|S_{k,n}\|_{p\to q} \lesssim\sum_{r=0}^{k-1}\ang^{-(2k-1-r)}\ang^{2k-1-r-2k/(\nu+1)} \lesssim\ang^{-2k/(\nu+1)}	\]
for $n\ge 0$. For $-2(k-1)\le n<0$, all degrees $n+2j$ occurring in \eqref{e:Sn} satisfy $0\le n+2j<2(k-1)$. Thus only finitely many projections occur, each with a smooth kernel. Since their coefficients are uniformly bounded by \eqref{e:lambdabound}, the second assertion follows.
\end{proof}

\subsection{An estimate for consecutive groups}\label{sub:interval}

For $(1/p,1/q)\in(B,B')$, the interval estimate \eqref{e:interval} follows by summing \eqref{e:groupbound}. To extend this estimate to the full range of exponents in Theorem~\ref{t:carleman}, we exploit cancellation among consecutive groups. On each dyadic angular annulus, we sum the kernels of $S_{k,n}$ over $n\in J$ before estimating the operator norm. For related uses of sums of spectral projections in Carleman estimates, see Jerison \cite[pp.~126--129]{Jerison86} and Sogge \cite[pp.~980--982]{Sogge90}. In their Carleman estimate for $\Delta+1$, Ionescu and Jerison \cite[\S\S5--6]{IJ03} exploit cancellation across degrees arising from the oscillatory Bessel factors in the radial coefficients.

\begin{proposition}\label{p:interval}
Let $k\ge1$, $\nu+1>2k$, and $1<p,q<\infty$. Assume \eqref{e:scaling} and \eqref{e:exp_range} with $d=\nu+1$. For every finite interval $J$ of nonnegative integers, we have the estimate \eqref{e:interval}, namely,
\[ \left\|\sum_{n\in J}S_{k,n}\right\|_{p\to q} \lesssim |J|^{1-2k/(\nu+1)}, \]
with a constant depending only on $\nu,k,p,q$.
\end{proposition}

\begin{proof}
We begin with the case $1/p<1/p_k$. We first establish a bound for $J\subset[L,2L)$ with $L$ dyadic and then deduce \eqref{e:interval} for arbitrary $J$. Duality and interpolation will yield the full range of exponents.

By \eqref{e:Bpoint}, the lower bound for $1/p$ in \eqref{e:exp_range} is
\[ \frac{(\nu+1+2k)(\nu-1)}{2\nu(\nu+1)} =\frac1{p_k}-\frac{2k}{\nu(\nu+1)}. \]
Hence
\begin{equation}\label{e:leftwing} \frac1p-\frac1q=\frac{2k}{\nu+1},\qquad 0<\nu\left(\frac1{p_k}-\frac1p\right)\le\frac{2k}{\nu+1}<1. \end{equation}
The conditions \eqref{e:CSrange} of Lemma~\ref{l:osc} also hold. Indeed, by \eqref{e:Bidentities},
\[ \frac1q<\frac1{q_k} =\frac{\nu-1}{\nu+1}\left(1-\frac1{p_k}\right) <\frac{\nu-1}{\nu+1}\left(1-\frac1p\right), \qquad q_k>\frac{2(\nu+1)}{\nu-1}. \]

\par\medskip\noindent
\textsc{Step~1.}\enspace\emph{A single dyadic interval.}\enspace
Suppose that $J$ is a nonempty interval of integers contained in $[L,2L)$, where $L\ge1$ is dyadic. We shall prove
\begin{equation}\label{e:block}
\left\|\sum_{n\in J}S_{k,n}\right\|_{p\to q}
\lesssim |J|L^{-2k/(\nu+1)}\left(\frac{L}{|J|}\right)^{\nu(1/p_k-1/p)}.
\end{equation}
For bounded $L$, only finitely many operators $S_{k,n}$ occur, all with smooth kernels. Hence the left-hand side of \eqref{e:block} is $O(|J|)$, while the right-hand side is bounded below by a positive constant times $|J|$. We may therefore assume that $L$ is sufficiently large. 

By \eqref{e:Newton} and \eqref{e:D}, the kernel of $S_{k,n}$ is
\[ G_{k,n}(\theta)\coloneqq \sum_{r=0}^{k-1}c_{k,r}(n)D_{r,n}^\nu(\theta).	\]
We decompose $G_{k,n}$ according to the angular distance $\theta$, as in Section~\ref{sub:dyad}. Since we will use summation by parts in $n$ on each dyadic annulus, we choose the same angular cutoffs for all $n\in J$.

Recall that $\epsilon_0$ is dyadic and that $\chi$ is a nonincreasing smooth function on $[0,\infty)$ such that $\chi=1$ on $[0,1]$ and $\chi=0$ on $[2,\infty)$. Also recall that $\psi(s)=\chi(s)-\chi(2s)$, so that $\supp\psi\subset[1/2,2]$. Since $L\le n<2L$ for every $n\in J$, we take $L^{-1}$ as the smallest dyadic scale. As in \eqref{e:partition}, telescoping gives
\[
\chi(\theta/\epsilon_0)=\chi(2L\theta)+\sum_{L^{-1}\le\epsilon\le\epsilon_0}\psi(\theta/\epsilon),
\]
where the sum runs over dyadic scales. We use the same decomposition with $\theta$ replaced by $\pi-\theta$ near the antidiagonal.

On the support of $\chi(2L\theta)$ we have $\theta\le L^{-1}<2/n$. By \eqref{e:smallkernel} and \eqref{e:ckbound},
\[ |G_{k,n}(\theta)| \lesssim\sum_{r=0}^{k-1}L^{-(2k-1-r)}L^{\nu-1-r} \lesssim L^{\nu-2k}, \qquad n\in J. \]
A cap of radius $L^{-1}$ has measure $O(L^{-\nu})$. As in \eqref{e:nearop}, Young's inequality therefore bounds the $L^p\to L^q$ norm of the operator with kernel $\chi(2L\theta)\sum_{n\in J}G_{k,n}(\theta)$ by
\[ C |J| L^{\nu-2k}L^{-\nu(1-2k/(\nu+1))}=C |J| L^{-2k/(\nu+1)}. \]
This suffices for \eqref{e:block}. By \eqref{e:parity}, the same bound holds for the cutoff $\chi(2L(\pi-\theta))$.

For the annular pieces, the key is to exploit cancellation in $n$ when $|J|\epsilon>1$ before summing over the angular scales.

\stephead{The kernel on one annulus} Fix a dyadic scale $L^{-1}\le\epsilon\le\epsilon_0$. On the support of $\psi(\theta/\epsilon)$ we have $\theta\ge\epsilon/2\ge1/(2n)$. We use \eqref{e:largekernel} with $c_0=1/2$ and $A=1$. By \eqref{e:amplitudesymbol} and \eqref{e:ckbound}, the remainder for each $n\in J$ is $O(L^{-1})$ even after summing over the annuli, since $0\le\sum_\epsilon\psi(\theta/\epsilon)\le1$. The sum of the remainder kernels is therefore $O(|J|L^{-1})$ uniformly on $\Sph^\nu\times\Sph^\nu$. This gives an $L^1\to L^\infty$ bound of the same order, and hence an $L^p\to L^q$ bound since $\Sph^\nu$ has finite measure. This suffices since $2k/(\nu+1)<1$.

For either sign in \eqref{e:largekernel}, the $r$th oscillatory term in the expansion of $G_{k,n}$ is bounded by a constant times
\[ L^{-(2k-1-r)} L^{(\nu-1)/2}\epsilon^{r-(\nu-1)/2} = L^{-1}\left(\frac L\epsilon\right)^{(\nu+1-2k)/2} (L\epsilon)^{r-k+1}. \]
The last factor is at most one, with equality for $r=k-1$. We denote by $T_{n,\epsilon}$ the integral operator on $\Sph^\nu$ corresponding to the oscillatory part of $\psi(\theta/\epsilon)G_{k,n}(\theta)$. Its kernel is given by
\begin{equation}\label{e:blockkernel}
L^{-1}\left(\frac L\epsilon\right)^{(\nu+1-2k)/2} \sum_\pm e^{\pm i(n+(\nu-1)/2)\theta}b_n^\pm(\theta/\epsilon),
\end{equation}
where
\[
b_n^\pm(s)=L\left(\frac\epsilon L\right)^{(\nu+1-2k)/2} \psi(s)\sum_{r=0}^{k-1} c_{k,r}(n)n^{(\nu-1)/2} (\epsilon s)^{r-(\nu-1)/2}a_{r,n}^\pm(\epsilon s).
\]

For every integer $m\ge0$, we have 
\begin{equation}\label{e:blockamp}
 \|b_n^\pm\|_{C^m}\lesssim_m1,\qquad \|\partial_n b_n^\pm\|_{C^m}\lesssim_m L^{-1} \qquad (L\le n\le2L), 
 \end{equation}
uniformly in $L$ and $\epsilon$. Indeed, we keep $L$ and $\epsilon$ fixed and regard $n$ as a real variable in $[L,2L]$. We extend $c_{k,r}(n)$ smoothly by \eqref{e:ckexact} and use the smooth extension of $a_{r,n}^\pm$ provided by Lemma~\ref{l:kernel}\,\textup{(ii)}. For $j=0,1$ we have
\[ \left|\partial_n^j\big[c_{k,r}(n)n^{(\nu-1)/2}\big]\right| \lesssim L^{-(2k-1-r)+(\nu-1)/2-j}. \]
Also, for $0\le\ell\le m$ and $1/2\le s\le2$, the product rule and \eqref{e:amplitudesymbol} give
\begin{align*}
    \left|\partial_s^\ell\partial_n^j\left[(\epsilon s)^{r-(\nu-1)/2}a_{r,n}^\pm(\epsilon s)\right]\right|
    &\lesssim_m \epsilon^\ell n^{-j}(\epsilon s)^{r-(\nu-1)/2-\ell}\\
    &\lesssim_m L^{-j}\epsilon^{r-(\nu-1)/2}.
\end{align*}
Combining these estimates by another application of the product rule and using the boundedness of the derivatives of $\psi$, we obtain
\[
\|\partial_n^j b_n^\pm\|_{C^m} \lesssim_m L^{-j}\sum_{r=0}^{k-1}(L\epsilon)^{r-k+1} \lesssim_m L^{-j},
\]
as claimed.

\stephead{Summation in $n$ at a fixed angular scale} We estimate $\sum_{n\in J}T_{n,\epsilon}$ in two ways. First, for each $n\in J$, Lemma~\ref{l:osc} and \eqref{e:blockamp} yield
\begin{align*}
\|T_{n,\epsilon}\|_{p\to q}
&\lesssim L^{-1}\left(\frac L\epsilon\right)^{(\nu+1-2k)/2}
\epsilon^{\nu(1+1/q-1/p)}(L\epsilon)^{-\nu/q} \\
&=L^{-2k/(\nu+1)}(L\epsilon)^{\nu(1/p_k-1/p)}. 
\end{align*}
Here we have used \eqref{e:scaling} and the identity $\nu(1-1/p_k)=(\nu+1-2k)/2$ obtained from \eqref{e:Bpoint}. Thus the triangle inequality gives
\begin{equation}\label{e:annmin1}
\left\|\sum_{n\in J}T_{n,\epsilon}\right\|_{p\to q}
\lesssim |J|L^{-2k/(\nu+1)}(L\epsilon)^{\nu(1/p_k-1/p)}.
\end{equation}

We next derive a second estimate in which the factor $|J|$ is replaced by $\epsilon^{-1}$.\footnote{Wolff \cite[Proposition~1.1(iii)]{Wolff90}
obtains a related amplitude estimate for the Taylor
remainder of the fundamental solution of the Laplacian.
At equal radii ($r=1$ in his notation), the factor
$(|\sin\theta|+|1-r|)^{-1}$ in that estimate is
comparable to $\epsilon^{-1}$ when $\theta\simeq\epsilon$.} This improves on the preceding estimate when $|J|>\epsilon^{-1}$. Write $J=\{u,\ldots,v\}$ and set $s=\theta/\epsilon$. The contribution of the positive sign in \eqref{e:blockkernel} to the kernel of $\sum_{n\in J}T_{n,\epsilon}$ is
\[
L^{-1}\left(\frac L\epsilon\right)^{(\nu+1-2k)/2}e^{i(\nu-1)\theta/2}
\sum_{n=u}^{v} e^{in\theta}b_n^+(s).
\]
The negative sign is treated in the same way. Multiplying the sum by $e^{i\theta}$ shifts each frequency up by one. When we subtract the shifted sum, consecutive amplitudes occur in pairs. This gives
\begin{align}
        &(1-e^{i\theta})\sum_{n=u}^{v}e^{in\theta}b_n^+(s) \notag \\
        &=e^{iu\theta}b_u^+(s)-e^{i(v+1)\theta}b_v^+(s) +\sum_{n=u+1}^{v}e^{in\theta} \big(b_n^+(s)-b_{n-1}^+(s)\big). \label{e:abelang}
\end{align}
In this identity the two boundary amplitudes have bounded $C^m$ norms. For each interior term, \eqref{e:blockamp} gives
\[ \|b_n^+-b_{n-1}^+\|_{C^m} \le\int_{n-1}^{n}\|\partial_t b_t^+\|_{C^m}\,\dd t \lesssim_m L^{-1}. \]
Thus the sum of the amplitude norms in \eqref{e:abelang} is $O_m(1+|J|/L)=O_m(1)$. 

Dividing by $1-e^{i\theta}$ costs at most a factor of $\epsilon^{-1}$ in the $C^m$ norms of the amplitudes, since
\[
\left\|\frac1{1-e^{i\epsilon s}}\right\|_{C^m([1/2,2])}\lesssim_m\epsilon^{-1}.
\]
After restoring the factor $e^{i(\nu-1)\theta/2}$, each frequency $N$ on the right-hand side of \eqref{e:abelang} satisfies $N\simeq L$ and $N\epsilon\ge1$, since $L\le u\le v<v+1\le2L$. Applying Lemma~\ref{l:osc} term by term therefore gives
\begin{equation}\label{e:annmin2}
\left\|\sum_{n\in J}T_{n,\epsilon}\right\|_{p\to q}
\lesssim \epsilon^{-1} L^{-2k/(\nu+1)}(L\epsilon)^{\nu(1/p_k-1/p)}.
\end{equation}
Combining the estimates \eqref{e:annmin1} and \eqref{e:annmin2}, we obtain
\begin{equation}\label{e:annmin}
\left\|\sum_{n\in J}T_{n,\epsilon}\right\|_{p\to q}
\lesssim L^{-2k/(\nu+1)}(L\epsilon)^{\nu(1/p_k-1/p)}
\min\{|J|,\epsilon^{-1}\}.
\end{equation}

Near the antidiagonal, we reflect the input and use $G_{k,n}(\pi-\theta)=(-1)^n G_{k,n}(\theta)$. The oscillatory factors are now $(-1)^n e^{\pm i(n+(\nu-1)/2)\theta}$, so the ratio of successive phase factors is $-e^{\pm i\theta}$. Hence the divisor $1+e^{\pm i\theta}$ is bounded away from zero. This gives \eqref{e:annmin} on the reflected annuli as well.

On the remaining region $\epsilon_0\le\theta\le\pi-\epsilon_0$, we use the fixed cutoff \eqref{e:partition1}. With $s=\theta$ and this cutoff in place of $\psi$, the proof of \eqref{e:blockamp} applies on $[\epsilon_0,\pi-\epsilon_0]$ with $\epsilon=1$. Since
\[
\left\|\frac1{1-e^{\pm i\theta}}\right\|_{C^m([\epsilon_0,\pi-\epsilon_0])}\lesssim_m1,
\]
the same summation by parts argument shows that the sum of the $C^m$ norms of the resulting amplitudes is $O_m(1)$. Applying \eqref{e:fixedosc} term by term, we obtain the bound
\[
L^{-1}L^{(\nu+1-2k)/2}L^{-\nu/q}
=L^{-2k/(\nu+1)}L^{\nu(1/p_k-1/p)}
\]
for the operator norm of the oscillatory part, which agrees with the right-hand side of \eqref{e:annmin} for $\epsilon=1$. The remainder is again $O(|J|L^{-1})$ in operator norm.

\stephead{Summation over the angular scales} The two bounds in \eqref{e:annmin} agree at $\epsilon=|J|^{-1}$. For $\epsilon\le |J|^{-1}$ the power of $\epsilon$ is $\nu(1/p_k-1/p)>0$. For $\epsilon>|J|^{-1}$ it is $\nu(1/p_k-1/p)-1<0$. Hence both dyadic sums are geometric, and after removing the common factor $L^{-2k/(\nu+1)}$ we obtain
\[
    \begin{aligned}
        \sum_{\epsilon\le |J|^{-1}} |J|(L\epsilon)^{\nu(1/p_k-1/p)} &\lesssim |J|\left(L/|J|\right)^{\nu(1/p_k-1/p)},\\
        \sum_{\epsilon>|J|^{-1}}\epsilon^{-1}(L\epsilon)^{\nu(1/p_k-1/p)} &\lesssim |J|\left(L/|J|\right)^{\nu(1/p_k-1/p)}.
    \end{aligned}
\]
Here we include the fixed region at scale $1$. Restoring $L^{-2k/(\nu+1)}$ and adding the bounds for the two caps and the remainders proves \eqref{e:block}.

To conclude Step~1, observe that $|J|\le L$ and \eqref{e:leftwing} give
\[
 |J|L^{-2k/(\nu+1)}\left(\frac L{|J|}\right)^{\nu(1/p_k-1/p)}
 = |J|^{1-2k/(\nu+1)}\left(\frac{|J|}{L}\right)^{2k/(\nu+1)-\nu(1/p_k-1/p)}
 \le |J|^{1-2k/(\nu+1)}.
\]
Thus \eqref{e:interval} holds whenever $J$ is contained in a single dyadic interval.

\par\medskip\noindent
\textsc{Step~2.}\enspace\emph{An arbitrary interval.}\enspace
Let $J$ be any nonempty finite interval of nonnegative integers. If $0\in J$, the smoothness of the kernel of $S_{k,0}$ gives $\|S_{k,0}\|_{p\to q}\lesssim 1\le |J|^{1-2k/(\nu+1)}$.

For each dyadic $L\ge1$, set $J_L=J\cap[L,2L)$. By Step~1, each nonempty $J_L$ contributes at most $C|J_L|^{1-2k/(\nu+1)}$. For $L\le |J|$ we have $|J_L|\le L$, so the total contribution of these intervals is at most
\[ C\sum_{L\le |J|}L^{1-2k/(\nu+1)}\lesssim |J|^{1-2k/(\nu+1)}. \]
Among the dyadic intervals with $L>|J|$, at most two can meet $J$, since otherwise $J$ would contain an entire such interval. Each contributes at most $C|J|^{1-2k/(\nu+1)}$ because $|J_L|\le |J|$. This proves \eqref{e:interval} under \eqref{e:leftwing}.

Since each interval sum is self-adjoint, the same estimate holds at $(q',p')$. On the scaling line, $1/q'=1+2k/(\nu+1)-1/p$, so duality reflects the range just proved across the midpoint of \eqref{e:exp_range}. Interpolating between each such pair and its dual by the Riesz--Thorin theorem gives \eqref{e:interval} throughout the stated range.
\end{proof}

\subsection{Fractional integration in the radial variable}\label{sub:radial}
Throughout this subsection, we take $\nu=d-1$ and assume that $1<p,q<\infty$ satisfy \eqref{e:scaling} and \eqref{e:exp_range}, and that $\tau$ satisfies \eqref{e:taucondition}.

We now use the interval estimate established in Proposition \ref{p:interval} to bound the operator-valued convolution kernel in \eqref{e:inverse_grouped}. By the second assertion of Proposition~\ref{p:grouped}, the finitely many operators $S_{k,n}$ with $-2(k-1)\le n<0$ are uniformly bounded from $L^p$ to $L^q$. Hence \eqref{e:interval} extends to every finite interval $J$ of integers $n\ge-2(k-1)$.

Let $(c_n)$ denote either of the two sequences of characteristic roots
\[
    c_n=\tilde\tau+n+\nu-1 \qquad\text{or}\qquad c_n=\tilde\tau-n-2(k-1).
\]
In either case, \eqref{e:taucondition} gives $|c_n|\ge\dist(\tilde\tau,\Z)\ge\delta_\circ$. We claim that
\begin{equation}\label{e:radialabel}
    \left\|\sum_{n\ge -2(k-1)}g_{c_n}(t)S_{k,n}\right\|_{p\to q}
    \lesssim_{\delta_\circ}|t|^{2k/d-1},\qquad t\ne0.
\end{equation}
For fixed $t\ne0$ and $\tilde\tau$, the series in \eqref{e:radialabel} converges absolutely in operator norm by \eqref{e:interval} applied to singletons and the exponential decay of $g_{c_n}(t)$ as $n\to\infty$. It therefore suffices to prove the estimate \eqref{e:radialabel} for finite truncations $-2(k-1)\le n\le N$, uniformly in $N$.

Fix $t\ne0$ and put $h=|t|$. By \eqref{e:gdef},
\[
    g_{c_n}(t)=\operatorname{sgn}(t)
    \mathbf1_{\{c_nt<0\}}e^{-h|c_n|}.
\]
Thus only the indices $n$ for which $c_nt<0$ contribute to the truncated sum. Since $(c_n)$ is monotone, these indices form an interval. If this interval is empty, the desired estimate is trivial. Otherwise, let $M$ be its cardinality and list its elements as $n_1,\ldots,n_M$ in order of increasing $|c_n|$. Since the corresponding roots have the same sign and are spaced one unit apart, the indices $n_1,\ldots,n_M$ are consecutive integers in either increasing or decreasing order, and
\[	|c_{n_j}|=|c_{n_1}|+j-1,\qquad 1\le j\le M.	\]

Set $P_0=0$ and define
\[
    P_j=\sum_{\ell=1}^{\min\{j,M\}}S_{k,n_\ell},
    \qquad j\ge1.
\]
By the extended interval estimate \eqref{e:interval}, we have 
\[	\|P_j\|_{p\to q}\lesssim \min\{j,M\}^{1-2k/d} \le j^{1-2k/d} .	\]
Since $P_j-P_{j-1}=0$ for $j>M$, summation by parts gives
\begin{align*}
\sum_{j=1}^{M} e^{-h|c_{n_j}|}S_{k,n_j}
&=e^{-h|c_{n_1}|} \sum_{j=1}^\infty e^{-h(j-1)} (P_j-P_{j-1}) \\
&=e^{-h|c_{n_1}|}(e^h-1)\sum_{j=1}^\infty e^{-hj}P_j,
\end{align*}
where the last series converges absolutely in operator norm
by the preceding bound on $\|P_j\|_{p\to q}$. Taking operator norms and using $|c_{n_1}|\ge\delta_\circ$, we obtain
\[	\left\|\sum_{n= -2(k-1)}^N g_{c_n}(t)S_{k,n}\right\|_{p\to q} \lesssim 
    e^{-\delta_\circ h}(e^{h}-1)\sum_{j=1}^\infty e^{-hj}j^{1-2k/d}.	\]
For $0<h\le1$, comparison with an integral gives
\[
    \sum_{j=1}^\infty e^{-hj}j^{1-2k/d}
    \lesssim \int_0^\infty e^{-hx}x^{1-2k/d}\dd x
    =h^{2k/d-2}\Gamma\left(2-\frac{2k}{d}\right).
\]
Since $e^h-1\lesssim h$, we obtain the desired bound
$O(h^{2k/d-1})$. For $h\ge1$, we have
\[
    \sum_{j=1}^\infty e^{-hj}j^{1-2k/d}
    \le e^{-h}\sum_{j=1}^\infty e^{-(j-1)}j^{1-2k/d}
    \lesssim e^{-h}.
\]
Hence the operator norm is
$O(e^{-\delta_\circ h})$.
Since $e^{-\delta_\circ h}\lesssim_{\delta_\circ}
h^{2k/d-1}$, this proves \eqref{e:radialabel}. 

Recall that $v=\cL_{k,\tilde\tau}w$. We apply Minkowski's integral inequality to a finite truncation of \eqref{e:inverse_grouped} and use the preceding estimates for both families of roots. By the absolute and uniform convergence established immediately after \eqref{e:inverse_ungrp}, the partial sums in \eqref{e:inverse_grouped} converge to $w(t,\cdot)$ in $L^q(\Sph^\nu)$ for every fixed $t$. Letting $N\to\infty$, we obtain
\[
    \|w(t,\cdot)\|_{L^q(\Sph^\nu)}
    \lesssim_{\delta_\circ}\int_\R |t-s|^{2k/d-1}
    \|v(s,\cdot)\|_{L^p(\Sph^\nu)}\dd s.
\]
Since $1<p<q<\infty$ and $1/p-1/q=2k/d$, the one-dimensional Hardy--Littlewood--Sobolev inequality \cite[Chapter~V]{Stein70} gives \eqref{e:cyl}. Together with \eqref{e:norm_left} and \eqref{e:norm_right}, this proves sufficiency in Theorem~\ref{t:carleman}. The same argument yields the $L^p\to L^q$ bound for the operator on the right-hand side of \eqref{e:inverse_grouped} for arbitrary $v\in C_0^\infty(\R\times\Sph^\nu)$.

\subsection{Real interpolation of the weighted inverse}\label{sub:lorentz}

To prove Corollary~\ref{c:lorentz}, we need bounds for a single operator at two nearby pairs of exponents. The difficulty is that, even with $\tau$ fixed, the parameter $\tilde\tau=\tau-d/q$ in the inverse on the cylinder varies with $q$. Following the interpolation argument of Stein \cite[p.~491, proof of Theorem~1]{Stein85}, we show that the resulting operator on $\R^d$ is unchanged under sufficiently small variations of $(1/p,1/q)$ along the scaling line \eqref{e:scaling}.

Fix $1<p,q<\infty$ satisfying \eqref{e:lorentz_range} and let $\tau$ satisfy \eqref{e:taucondition}. For $v\in C_0^\infty(\R\times\Sph^\nu)$, let $\mathcal G_{\tilde\tau}v$ be the series on the right of \eqref{e:inverse_grouped}. The convergence argument following \eqref{e:inverse_ungrp} and the estimates used to prove \eqref{e:cyl} in Section~\ref{sub:radial} apply to every such $v$. In particular,
\begin{equation}\label{e:cyl2}
    \|\mathcal G_{\tilde\tau}v\|_{L^q(\R\times\Sph^\nu)}
    \lesssim \|v\|_{L^p(\R\times\Sph^\nu)}
\end{equation}
uniformly in $\tau$.

For $f\in C_0^\infty(\R^d\setminus\{0\})$, set
\[
    F_p(t,\omega)= e^{-dt/p}f(e^{-t}\omega),
\]
and define
\[
    (T_{\tau,p,q}f)(e^{-t}\omega)
    = e^{dt/q}
    (\mathcal G_{\tilde\tau}F_p)(t,\omega).
\]
Using the change of variables $x=e^{-t}\omega$ and \eqref{e:cyl2}, we obtain
\[	\|T_{\tau,p,q}f\|_{L^q(\R^d)}
    =\|\mathcal G_{\tilde\tau}F_p\|_{L^q(\R\times\Sph^\nu)}
    \lesssim\|F_p\|_{L^p(\R\times\Sph^\nu)}
    =\|f\|_{L^p(\R^d)}.	\]

Now let $u\in C_0^\infty(\R^d\setminus\{0\})$ and take $f=|x|^{-\tau}\Lap^k u$. Recall from \eqref{e:wdef} that $w(t,\omega)=e^{\tilde\tau t}U(t,\omega)$, where $U(t,\omega)=u(e^{-t}\omega)$. Since $\tau-d/p+2k=\tau-d/q=\tilde\tau$, it follows from \eqref{e:power_polar} and \eqref{e:conjugated} that
\[
    F_p=e^{\tilde\tau t}\prod_{\ell=0}^{k-1}L(\partial_t+2\ell)U
    =\cL_{k,\tilde\tau}w.
\]
Thus \eqref{e:inverse_grouped} gives $\mathcal G_{\tilde\tau}F_p=w$. Since $e^{dt/q}w(t,\omega)=e^{\tau t}u(e^{-t}\omega)$, we obtain
\[
    T_{\tau,p,q}\big(|x|^{-\tau}\Lap^k u\big)=|x|^{-\tau}u.
\]

Since the inequalities in \eqref{e:lorentz_range} are strict, we may choose $h\in(0,\delta_\circ/2)$, independently of $\tau$, so small that the exponents defined by
\[	\frac1{p_\pm}=\frac1p\pm\frac hd,\qquad
    \frac1{q_\pm}=\frac1q\pm\frac hd	\]
satisfy $1<p_\pm<q_\pm<\infty$ and \eqref{e:lorentz_range}. Replacing $q$ by $q_\pm$ changes $\tilde\tau$ to $\tilde\tau \mp h$. Each characteristic root $c$ therefore changes to $c\mp h$ without changing sign, since $|c|\ge\delta_\circ$. Thus $g_c$ and $g_{c\mp h}$ are supported on the same half-line. By \eqref{e:gdef},
\[ g_{c\mp h}(t-s)=e^{\mp h(t-s)}g_c(t-s). \]
Since the angular operators $S_{k,n}$ are independent of $\tilde\tau$ and act only in the angular variables, the identity
\begin{align*}
    e^{dt/q_\pm}g_{c\mp h}(t-s)e^{-ds/p_\pm}
    &=e^{dt/q}e^{\pm ht}e^{\mp h(t-s)}g_c(t-s)e^{-ds/p}e^{\mp hs}\\
    &=e^{dt/q}g_c(t-s)e^{-ds/p}
\end{align*}
shows that both choices of exponents give
\[	T_{\tau,p_\pm,q_\pm}=T_{\tau,p,q}	\]
on $C_0^\infty(\R^d\setminus\{0\})$. We denote this common operator by $T_\tau$.

Since
\[
    \dist(\tilde\tau\mp h,\Z)
    \ge\dist(\tilde\tau,\Z)-h
    \ge\delta_\circ/2,
\]
the preceding bounds for $T_\tau$ from $L^{p_\pm}(\R^d)$ to $L^{q_\pm}(\R^d)$ are uniform in $\tau$. The two extensions agree on $L^{p_+}\cap L^{p_-}$, since every function in this intersection can be approximated simultaneously in both norms by a sequence in $C_0^\infty(\R^d\setminus\{0\})$. In view of the identities
\[	\frac1p=\frac12\left(\frac1{p_+}+\frac1{p_-}\right),
    \qquad
    \frac1q=\frac12\left(\frac1{q_+}+\frac1{q_-}\right),	\]
real interpolation at $\theta=1/2$ (see \cite[Theorem~5.3.2]{BL76}) gives
\[	\|T_\tau f\|_{L^{q,b}(\R^d)}
    \lesssim \|f\|_{L^{p,b}(\R^d)},
    \qquad 1\le b\le\infty.	\]
Taking $f=|x|^{-\tau}\Lap^k u$ proves Corollary~\ref{c:lorentz}.

\section{Strong unique continuation for polyharmonic operators}\label{sec:sucp}

We begin the proof of Corollary~\ref{c:sucp} by considering solutions in $W^{2k,p}_{\mathrm{loc}}(\Omega)$ that vanish to infinite order in $L^p$ at $x_0$, with $p$ as in Corollary~\ref{c:lorentz}. We show that $u$ vanishes on a ball about $x_0$ whose radius can be chosen independently of $u$. This allows us to propagate vanishing throughout $\Omega$. We then use a local regularity argument to treat the full range $1<s<\infty$.

\subsection{Vanishing to infinite order of lower-order derivatives}

To apply the Carleman inequality, we cut off $u$ near the point $x_0$ at which it vanishes to infinite order. Differentiating the cutoff introduces negative powers of the radius. The following lemma gives the decay of the lower-order derivatives of $u$ needed to compensate for these powers. For the case $m=2k$ and $p=p_c$, see \L aba \cite[p.~536]{Laba88}.

\begin{lemma}\label{l:flat}
Let $m\ge1$ be an integer, $1<p<\infty$, and $u\in W^{m,p}(B(0,R_0))$. If $u$ vanishes to infinite order in $L^p$ at the origin in the sense of \eqref{e:flat_intro}, then so does $\partial^\gamma u$ for every multi-index $\gamma$ with $|\gamma|<m$. More precisely, for every $M>0$,
\begin{equation}\label{e:flatder}
    \|\partial^\gamma u\|_{L^p(B(0,\rho))}=O(\rho^M)
    \qquad\text{as }\rho\downarrow0.
\end{equation}
\end{lemma}

\begin{proof}
For each nonnegative integer $j$, we write $D^j v=(\partial^\beta v)_{|\beta|=j}$ for the collection of all partial derivatives of $v$ of order $j$. Since the case $|\gamma|=0$ follows from the hypothesis, we fix a multi-index $\gamma$ with $1\le|\gamma|<m$ and set $j=|\gamma|$.

Choose $\eta\in C_0^\infty(B(0,2))$ equal to one on $B(0,1)$. For $0<\rho<\min\{1,R_0/2\}$, set $u_\rho(x)=\eta(x/\rho)u(x)$ and extend $u_\rho$ by zero to $\R^d$. By the product rule,
\[
    \|D^m u_\rho\|_{L^p(\R^d)}
    \lesssim \rho^{-m}\|u\|_{W^{m,p}(B(0,R_0))}.
\]
On the other hand, \eqref{e:flat_intro} gives $\|u_\rho\|_p=O(\rho^L)$ for every $L>0$. The Gagliardo--Nirenberg inequality \cite{Gag59,Nir59} therefore yields
\[
    \|D^j u_\rho\|_p
    \lesssim \|u_\rho\|_p^{1-j/m}\|D^m u_\rho\|_p^{j/m}
    =O\big(\rho^{L(1-j/m)-j}\big).
\]
Given $M>0$, we choose $L$ so large that $L(1-j/m)-j\ge M$. Since $u_\rho=u$ on $B(0,\rho)$, we obtain
\[
    \|\partial^\gamma u\|_{L^p(B(0,\rho))}
    \le \|D^j u_\rho\|_p
    =O(\rho^M),
\]
which proves \eqref{e:flatder}.
\end{proof}

\subsection{Absorption and propagation}\label{sub:absorption}

We apply the absorption argument leading to \eqref{e:perturbed_carleman} directly to the differential inequality \eqref{e:diffineq}. We first remove the inner cutoff with $\tau$ fixed and then let $\tau$ tend to infinity to eliminate the contribution of the outer cutoff.

\begin{proposition}\label{p:sucp_p}
Corollary~\ref{c:sucp} holds for every input exponent $p$ in Corollary~\ref{c:lorentz}.
\end{proposition}

\begin{proof}
Let $\Omega$, $V$, and $u$ satisfy the hypotheses of Corollary~\ref{c:sucp} with $\varepsilon$ to be specified below. Define $q$ by \eqref{e:scaling}. By \eqref{e:lorentz_range},
\[
    \frac1p>
    \max\left\{
        \frac{2k}{d},
        \frac{(d+2k)(d-2)}{2d(d-1)}
    \right\}
    \ge\frac12.
\]
Thus $p<2$. If $u$ vanishes to infinite order in $L^2$ at $x_0$, then it also vanishes to infinite order in $L^p$ there by H\"older's inequality. By translation we may assume that $x_0=0$.

Taking $b=p$ and $\delta_\circ=1/4$ in Corollary~\ref{c:lorentz}, we obtain
\begin{equation}\label{e:lorentz1}
    \big\||x|^{-\tau}f\big\|_{L^{q,p}(\R^d)}
    \le C_L\big\||x|^{-\tau}\Lap^k f\big\|_{L^p(\R^d)},
    \qquad f\in C_0^\infty(\R^d\setminus\{0\}),
\end{equation}
uniformly for $\tau\in \R$ satisfying $\dist(\tau-d/q,\Z)\ge1/4$. Since $1/p=2k/d+1/q$, H\"older's inequality in Lorentz spaces \cite[Theorem~4.5]{Hunt66} gives
\begin{equation}\label{e:weakproduct}
    \|Vg\|_{L^p(B)}
    \le C_H\|V\|_{L^{d/(2k),\infty}(B)}\|g\|_{L^{q,p}(B)}
\end{equation}
on every ball $B\Subset\Omega$, with $C_H$ independent of $B$.\footnote{In Section~\ref{sub:regularity} we use the fact that \eqref{e:weakproduct} holds for all $1<p,q<\infty$ satisfying \eqref{e:scaling}.} Set $\varepsilon=(2C_LC_H)^{-1}$, which depends only on $d,k,p$. By \eqref{e:localweak} we may choose $R>0$ such that
\begin{equation}\label{e:sucp_ball}
    B(0,2R)\Subset\Omega,\qquad
    \|V\|_{L^{d/(2k),\infty}(B(0,2R))}<\varepsilon.
\end{equation}
We claim that $u=0$ almost everywhere on $B(0,R/2)$ for every $R$ satisfying \eqref{e:sucp_ball}. The fact that $R$ can be chosen independently of $u$ will allow us to propagate vanishing throughout $\Omega$.

\stephead{Absorption of the potential} Choose $\eta\in C_0^\infty(B(0,2))$ with $0\le\eta\le1$ and $\eta=1$ on $B(0,1)$. For $0<\rho<R/4$, set
\[
    \eta_R(x)=\eta(x/R),\qquad
    \chi_\rho(x)=1-\eta(x/\rho),\qquad
    u_\rho=\eta_R\chi_\rho u.
\]
Fix $\tau>0$ satisfying \eqref{e:taucondition} with $\delta_\circ=1/4$. The zero extension of $u_\rho$ belongs to $W^{2k,p}(\R^d)$ and has compact support away from the origin. Thus \eqref{e:lorentz1} applies to $u_\rho$ by approximation. Indeed, mollification yields smooth functions $v_j$ that are supported in a fixed compact annulus and converge to $u_\rho$ in $W^{2k,p}(\R^d)$. Since the weight is bounded there, $|x|^{-\tau}\Lap^k v_j\to |x|^{-\tau}\Lap^k u_\rho$ in $L^p$. On the left we use the Fatou property of $L^{q,p}$ along a subsequence converging almost everywhere.

Since $2\rho<R$, we have $(1-\eta_R)(1-\chi_\rho)=0$ and hence $\eta_R\chi_\rho=\eta_R+\chi_\rho-1$. Writing $[\Lap^k,\phi]u=\Lap^k(\phi u)-\phi\Lap^k u$, we obtain
\begin{align*}
    \Lap^k u_\rho
    &=\eta_R\chi_\rho\Lap^k u+[\Lap^k,\eta_R\chi_\rho]u\\
    &=\eta_R\chi_\rho\Lap^k u+E_{\mathrm{in},\rho}+E_{\mathrm{out}},
\end{align*}
where
\[
    E_{\mathrm{in},\rho}\coloneqq[\Lap^k,\chi_\rho]u,\qquad
    E_{\mathrm{out}}\coloneqq[\Lap^k,\eta_R]u.
\]
By \eqref{e:diffineq}, $|\eta_R\chi_\rho\Lap^k u|\le |Vu_\rho|$, so
\[
    |\Lap^k u_\rho|
    \le |Vu_\rho|+|E_{\mathrm{in},\rho}|+|E_{\mathrm{out}}|.
\]
The outer error $E_{\mathrm{out}}$ belongs to $L^p$, is independent of $\rho$, and is supported where $R\le|x|\le2R$. Thus \eqref{e:lorentz1} and the triangle inequality give
\[
    \big\||x|^{-\tau}u_\rho\big\|_{L^{q,p}}
    \le C_L\left(
    \big\||x|^{-\tau}Vu_\rho\big\|_p
    +\big\||x|^{-\tau}E_{\mathrm{in},\rho}\big\|_p
    +R^{-\tau}\|E_{\mathrm{out}}\|_p\right).
\]
Applying \eqref{e:weakproduct} on $B(0,2R)$ with $g=|x|^{-\tau}u_\rho$ and using \eqref{e:sucp_ball}, we obtain
\[
    C_L\big\||x|^{-\tau}Vu_\rho\big\|_p
    \le C_L C_H\varepsilon\big\||x|^{-\tau}u_\rho\big\|_{L^{q,p}}
    =\tfrac12\big\||x|^{-\tau}u_\rho\big\|_{L^{q,p}}.
\]
Absorbing the potential term in the Carleman estimate yields
\begin{equation}\label{e:sucp_cutoffs}
    \big\||x|^{-\tau}u_\rho\big\|_{L^{q,p}}
    \le 2C_L\left(
    \big\||x|^{-\tau}E_{\mathrm{in},\rho}\big\|_p
    +R^{-\tau}\|E_{\mathrm{out}}\|_p\right).
\end{equation}

\stephead{Removal of the cutoffs} We first let $\rho\downarrow0$ with $\tau$ fixed. Each term in $E_{\mathrm{in},\rho}$ contains at least one derivative of $\chi_\rho$ and is supported where $\rho\le|x|\le2\rho$. The product rule gives
\[
    \big\||x|^{-\tau}E_{\mathrm{in},\rho}\big\|_p
    \lesssim \sum_{|\alpha|<2k}
    \rho^{-\tau-2k+|\alpha|}
    \|\partial^\alpha u\|_{L^p(B(0,2\rho))}.
\]
Taking $m=2k$ and $M>\tau+2k$ in Lemma~\ref{l:flat}, we see that the right-hand side tends to zero. Since $u_\rho\to\eta_Ru$ almost everywhere, the Fatou property and \eqref{e:sucp_cutoffs} yield
\[
    (R/2)^{-\tau}\|u\|_{L^{q,p}(B(0,R/2))}
    \le \big\||x|^{-\tau}\eta_Ru\big\|_{L^{q,p}}
    \le 2C_L R^{-\tau}\|E_{\mathrm{out}}\|_p.
\]
Thus
\[
    \|u\|_{L^{q,p}(B(0,R/2))}
    \le 2C_L\,2^{-\tau}\|E_{\mathrm{out}}\|_p.
\]
For every positive integer $j$, the choice $\tau=j+d/q+1/2$ gives $\dist(\tau-d/q,\Z)=1/2$. Since $C_L$ and $E_{\mathrm{out}}$ are independent of $\tau$, letting $j\to\infty$ proves the claim.

\stephead{Propagation} Let $\Omega_0$ be the set of all $x\in\Omega$ such that $u=0$ almost everywhere in some neighborhood of $x$. This set is open and contains the origin. To show that it is relatively closed in $\Omega$, fix $x_*\in\overline{\Omega_0}\cap\Omega$. By \eqref{e:localweak}, choose $R>0$ such that
\[
    B(x_*,4R)\Subset\Omega,\qquad
    \|V\|_{L^{d/(2k),\infty}(B(x_*,4R))}<\varepsilon.
\]
Choose $y\in\Omega_0\cap B(x_*,R/4)$. Since $B(y,2R)\subset B(x_*,4R)$, condition \eqref{e:sucp_ball} holds with center $y$ and the same radius parameter $R$. Moreover, $u$ vanishes to infinite order in $L^p$ at $y$. The local argument therefore gives $u=0$ almost everywhere on $B(y,R/2)$, which contains $B(x_*,R/4)$. Hence $x_*\in\Omega_0$, and connectedness gives $\Omega_0=\Omega$. Since $\Omega$ can be covered by countably many such neighborhoods, $u=0$ almost everywhere in $\Omega$.
\end{proof}

\subsection{The full range of solution exponents}\label{sub:regularity}

We now deduce Corollary~\ref{c:sucp} for all $1<p<\infty$ from Proposition~\ref{p:sucp_p} at $p_c$. Recall from \eqref{e:dualpair} that
\[
    p_c=\frac{2d}{d+2k},\qquad q_c=\frac{2d}{d-2k}.
\]
In particular, $1<p_c<\min\{2,d/(2k)\}$ and $(p_c,q_c)$ satisfies \eqref{e:lorentz_range}. Let $C_L$ and $C_H$ be the constants in \eqref{e:lorentz1} and \eqref{e:weakproduct}, respectively, for this pair.

Let $\Omega$, $V$, and $u$ be as in Corollary~\ref{c:sucp}, with $\varepsilon$ to be specified below. If $p\ge p_c$, take $\varepsilon=(2C_LC_H)^{-1}$ as in Section~\ref{sub:absorption}. Then $u\in W^{2k,p_c}_{\mathrm{loc}}(\Omega)$ by local inclusion, and infinite-order vanishing in $L^p$ implies the same in $L^{p_c}$ by H\"older's inequality. Proposition~\ref{p:sucp_p} at $p_c$ therefore applies under either vanishing hypothesis.

Suppose now that $1<p<p_c$. Proposition~\ref{p:sucp_p} already covers this entire range when $d=2k+1$ or $d=2k+2$. The following argument works in every dimension $d>2k$ and uses \eqref{e:lorentz1} only at the conjugate pair $(p_c,q_c)$. Under \eqref{e:localweak}, a local argument in the spirit of Br\'ezis and Kato \cite{BK79} allows us to raise the Sobolev exponent from $p$ to $p_c$.

\stephead{Choice of the smallness threshold} In addition to the smallness required for absorption at $p_c$, we need a contraction estimate on $L^r$ for every $p\le r\le p_c$. To write \eqref{e:diffineq} as an equation, set
\begin{equation}\label{e:sucp_W}
    W(x)=
    \begin{cases}
        (-\Lap)^k u(x)/u(x) & \text{if }u(x)\ne0,\\
        0 & \text{if }u(x)=0.
    \end{cases}
\end{equation}
By \eqref{e:diffineq}, $(-\Lap)^k u=0$ almost everywhere on the zero set of $u$. Hence $(-\Lap)^k u=Wu$ and $|W|\le |V|$ almost everywhere in $\Omega$.

Let $I_{2k}$ be the Riesz potential with Fourier multiplier $|\xi|^{-2k}$. For $1<r<d/(2k)$, define $r^*$ by $1/r^*=1/r-2k/d$. Real interpolation between the Hardy--Littlewood--Sobolev estimates at exponents $r_0$ and $r_1$ with $1<r_0<r<r_1<d/(2k)$ gives
\begin{equation}\label{e:riesz}
    \|I_{2k}h\|_{L^{r^*,r}(\R^d)}
    \lesssim_{d,k,r}\|h\|_{L^r(\R^d)}
\end{equation}
(see \cite[Chapter~V]{Stein70} and \cite[Theorem~5.3.2]{BL76}).

For a ball $B\Subset\Omega$, define $A_Bh=(\mathbf{1}_B W)I_{2k}h$. Combining \eqref{e:riesz} with \eqref{e:weakproduct} at $(r,r^*)$ and using $|W|\le |V|$, we obtain
\begin{equation}\label{e:sucp_contraction}
    \|A_Bh\|_{L^r(\R^d)}
    \le C(r)\|V\|_{L^{d/(2k),\infty}(B)}\|h\|_{L^r(\R^d)},
\end{equation}
where $C(r)$ depends only on $d,k,r$.

Choose
\[
    \varepsilon=\frac{1}{2\max\{C_LC_H,C(p),C(p_c)\}}.
\]
This threshold depends only on $d,k,p$. Whenever $\|V\|_{L^{d/(2k),\infty}(B)}<\varepsilon$, estimate \eqref{e:sucp_contraction} gives $\|A_B\|_{L^r\to L^r}\le 1/2$ for $r=p$ and $r=p_c$. By the Riesz--Thorin interpolation theorem, the same bound holds for every $p\le r\le p_c$.

\stephead{Improvement of the Sobolev exponent} The commutator of $(-\Lap)^k$ with a smooth cutoff has order at most $2k-1$. To exploit the resulting gain of one derivative, choose
\begin{equation}\label{e:sucp_exponents}
    p=b_0<b_1<\cdots<b_N=p_c,\qquad
    0<\frac1{b_i}-\frac1{b_{i+1}}<\frac1d
    \quad (0\le i<N).
\end{equation}
Such a choice is possible by subdividing $[1/p_c,1/p]$ into sufficiently short intervals.

Suppose that $u\in W^{2k,b_i}_{\mathrm{loc}}(\Omega)$ for some $0\le i<N$. Fix $x\in\Omega$. By \eqref{e:localweak}, we may choose a ball $B$ centered at $x$ such that $B\Subset\Omega$ and $\|V\|_{L^{d/(2k),\infty}(B)}<\varepsilon$. Choose $\eta\in C_0^\infty(B)$ equal to one on the concentric half-ball. Set
\[
    F=(-\Lap)^k(\eta u)=(\mathbf{1}_B W)\eta u+E,
    \qquad E=[(-\Lap)^k,\eta]u.
\]
The induction hypothesis gives $F\in L^{b_i}(\R^d)$ and $\partial^\alpha u\in W^{1,b_i}(B)$ for $|\alpha|\le 2k-1$. By \eqref{e:sucp_exponents}, $W^{1,b_i}(B)$ embeds into $L^{b_{i+1}}(B)$. Hence
\[
    E\in L^{b_i}(\R^d)\cap L^{b_{i+1}}(\R^d),
    \qquad \eta u\in L^{b_{i+1}}(\R^d).
\]

Let $K_{2k}$ denote the kernel of $I_{2k}$. Since $\eta u$ has compact support and $(-\Lap)^k K_{2k}=\delta_0$, we have
\[
    I_{2k}F
    =K_{2k}*\bigl((-\Lap)^k(\eta u)\bigr)
    =\bigl((-\Lap)^k K_{2k}\bigr)*(\eta u)
    =\eta u
\]
in the sense of distributions. By \eqref{e:riesz} with $r=b_i$, $I_{2k}F$ is locally integrable, so the identity holds almost everywhere. Thus $(I-A_B)F=E$. Since $A_B$ has norm at most $1/2$ on $L^{b_i}(\R^d)$, the Neumann series gives
\[
    F=\sum_{j=0}^\infty A_B^j E
    \qquad\text{in }L^{b_i}(\R^d).
\]
Since $E\in L^{b_{i+1}}(\R^d)$ and $A_B$ has norm at most $1/2$ on this space as well, the same series converges in $L^{b_{i+1}}(\R^d)$. The two limits agree as distributions, so $F\in L^{b_{i+1}}(\R^d)$.

To recover all derivatives of order at most $2k$, let $v_j$ be standard mollifications of $\eta u$. Then $v_j\to\eta u$ and $(-\Lap)^k v_j\to F$ in $L^{b_{i+1}}(\R^d)$. Applying \cite[p.~508, Lemma~B.24]{Lerner19} with $P(D)=(-\Lap)^k$ and $\mu=1$ to $v_j-v_\ell$, we obtain
\[
    \|v_j-v_\ell\|_{W^{2k,b_{i+1}}}
    \lesssim
    \|(-\Lap)^k(v_j-v_\ell)\|_{L^{b_{i+1}}}
    +\|v_j-v_\ell\|_{L^{b_{i+1}}}.
\]
Thus $(v_j)$ is Cauchy in $W^{2k,b_{i+1}}(\R^d)$ and converges there to $\eta u$. Since $\eta=1$ near $x$ and $x$ was arbitrary, we conclude that $u\in W^{2k,b_{i+1}}_{\mathrm{loc}}(\Omega)$. Iterating from $b_0=p$ to $b_N=p_c$ gives $u\in W^{2k,p_c}_{\mathrm{loc}}(\Omega)$.

\stephead{Vanishing to infinite order} If $u$ vanishes to infinite order in $L^2$ at $x_0$, Proposition~\ref{p:sucp_p} applies directly at $p_c$. Suppose instead that $u$ vanishes to infinite order in $L^p$ at $x_0$. The regularity just proved and Sobolev embedding give $u\in L^{q_c}_{\mathrm{loc}}(\Omega)$. Since $p<p_c<q_c$, choose $0<\vartheta<1$ so that
\[
    \frac1{p_c}=\frac{\vartheta}{p}+\frac{1-\vartheta}{q_c}.
\]
Fix $R>0$ with $B(x_0,R)\Subset\Omega$. For $0<\rho<R$, H\"older's inequality gives
\begin{equation}\label{e:sucp_flat_pc}
    \|u\|_{L^{p_c}(B(x_0,\rho))}
    \le \|u\|_{L^p(B(x_0,\rho))}^{\vartheta}
    \|u\|_{L^{q_c}(B(x_0,R))}^{1-\vartheta}.
\end{equation}
For every $M>0$, the right-hand side is $O(\rho^M)$ by \eqref{e:flat_intro} with $M$ replaced by $M/\vartheta$. Hence $u$ vanishes to infinite order in $L^{p_c}$ at $x_0$.

In either case, Proposition~\ref{p:sucp_p} at $p_c$ gives $u=0$ almost everywhere in $\Omega$, since $\varepsilon\le(2C_LC_H)^{-1}$. This completes the proof of Corollary~\ref{c:sucp}.

\begin{remark}
For $1<p<p_c$ and $V\in L^{d/(2k)}_{\mathrm{loc}}(\Omega)$, we give an alternative reduction to the known results at $p_c$. Let $W$ be as in \eqref{e:sucp_W}. To raise the Sobolev exponent to $p_c$, it suffices to show that $u\in L^{q_c}_{\mathrm{loc}}(\Omega)$. Indeed, H\"older's inequality then gives $Wu\in L^{p_c}_{\mathrm{loc}}(\Omega)$, and interior elliptic regularity yields $u\in W^{2k,p_c}_{\mathrm{loc}}(\Omega)$.

The required integrability follows from a result of Li \cite[Corollary~1.1]{Li04}. By Sobolev embedding, $u\in L^r_{\mathrm{loc}}(\Omega)$ with
\[
    r=\frac{dp}{d-2kp},\qquad \frac{d}{d-2k}<r<q_c.
\]
Fix a ball $B\Subset\Omega$. Since $Wu=(-\Lap)^k u\in L^p(B)$ by the original regularity assumption, we can set $v=I_{2k}(\mathbf{1}_B Wu)$. Then $(-\Lap)^k(u-v)=0$ in $B$, so $u-v$ is smooth in $B$ and bounded on the concentric half-ball. Using $|W|\le |V|$, we obtain
\[
    |u(x)|\le C_{d,k}\int_B
    \frac{|V(y)|\,|u(y)|}{|x-y|^{d-2k}}\dd y+C_B
\]
for almost every $x$ in the half-ball. Applying Li's theorem to $|u|$ with potential $C_{d,k}|V|$ and target exponent $q_c$ gives $u\in L^{q_c}$ near the center of $B$. Since the center was arbitrary, $u\in L^{q_c}_{\mathrm{loc}}(\Omega)$.

Alternatively, Siemianowski's higher-order Br\'ezis--Kato theorem \cite{Siem25} applied to $(-\Lap)^k u=Wu$ gives $u\in L^q_{\mathrm{loc}}(\Omega)$ for every $1\le q<\infty$.

Since $p<p_c<2<q_c$, the interpolation argument in \eqref{e:sucp_flat_pc} shows that infinite-order vanishing in $L^p$ implies the same in both $L^{p_c}$ and $L^2$. If $u$ vanishes to infinite order in $L^2$, it does so in $L^{p_c}$ by H\"older's inequality. For $k=1$ the $L^2$ condition allows us to apply the theorem of Jerison and Kenig \cite[Theorem~6.3]{JK85}. For $k\ge2$ the $L^{p_c}$ condition allows us to apply \L aba's theorem \cite[Theorem~3.1]{Laba88}.
\end{remark}

\section{Sharp angular estimates and Euclidean limits}\label{sec:remarks}

We begin with the proof of Theorem~\ref{t:angular}. Throughout Sections~\ref{sub:angular-growth} and~\ref{sub:angular-loss}, we write
\[
    T_n= \dif^{k-1}\Pi_n^\nu.
\]
For other fixed positive even steps, see Remark \ref{r:even-step}. For the upper bounds in parts \textup{(i)} and \textup{(ii)}, we use the dyadic estimates and the restricted weak-type bounds at $B$ and $B'$ from Section~\ref{sub:dyad}, together with the strong-type estimates on $(B,B')$ from Proposition~\ref{p:projection}.

Each of the four terms in \eqref{e:alpha} corresponds to a lower bound for $\|T_n\|_{p\to q}$. We obtain the first by testing the operator on a highest weight spherical harmonic concentrated near a great circle. The size of the kernel on a fixed annulus gives the second bound and, by duality, the third. The fourth follows from the value of the kernel on the diagonal. In Section~\ref{sub:angular-loss} we pass from a fixed annulus to a family of shrinking annuli to quantify the logarithmic losses in part \textup{(iii)}.

In Section~\ref{sub:br} we return to the decay estimate \eqref{e:groupbound} for a single group $S_{k,n}$. We ask whether further cancellation among the differences in \eqref{e:Newton} can enlarge the range of exponents in Proposition~\ref{p:grouped}. By examining the Euclidean limit of the grouped kernel, we show that this range is optimal on the scaling line $1/p-1/q=2k/(\nu+1)$.

\subsection{Growth exponents and Lorentz space bounds}\label{sub:angular-growth}

We first prove parts \textup{(i)} and \textup{(ii)} of Theorem~\ref{t:angular}. Recall the definitions of $A$ and $B$ in \eqref{e:Bpoint}. On $[A,B]$ the second and fourth terms in \eqref{e:alpha} coincide and attain the maximum. On $[A',B']$ the same holds for the third and fourth terms. At $B$ and $B'$ the first term also attains the maximum.

To describe the remaining cases, put $H=(1/2,1/2)$ and define the regions in the Riesz diagram by
\begin{align*}
    \cP_k^\nu&=\left\{(x,y)\in[0,1]^2\colon x-y\ge\frac{2k}{\nu+1},\ x>\frac1{p_k},\ y<1-\frac1{p_k}\right\},\\
    \cQ_k^\nu&=\{H\}\cup\left\{(x,y)\in[0,1]^2\colon \frac{\nu-1}{\nu+1}(1-x)\le y\le\frac{\nu+1}{\nu-1}(1-x),\ 0<x-y<\frac{2k}{\nu+1}\right\},\\
    \cR_k^\nu&=\left\{(x,y)\in[0,1]^2\colon y\le\frac{\nu-1}{\nu+1}(1-x),\ x<\frac1{p_k},\ y<\frac{\nu-1}{2\nu}\right\}.
\end{align*}
Let $(\cR_k^\nu)'$ denote the dual of $\cR_k^\nu$. Within the rectangle $[1/2,1]\times[0,1/2]$, these four regions cover precisely the complement of $[A,B]\cup[A',B']$ (see Figure~\ref{fig:diagram}). Comparing the terms in \eqref{e:alpha}, we see that the first attains the maximum on $\cQ_k^\nu$, the second on $\cR_k^\nu$, the third on $(\cR_k^\nu)'$, and the fourth on $\cP_k^\nu$.

It suffices to consider large $n$, since each operator has a smooth kernel and acts as $(-1)^{k-1}$ times the identity on spherical harmonics of degree $n$. For the upper bounds we assume $1\le p\le2\le q\le\infty$. Recall from Section~\ref{sub:dyad} that, for each dyadic scale $n^{-1}\le\epsilon\le\epsilon_0$, the kernel of $T_{k-1,n,\epsilon}$ is the oscillatory part of $\psi(\theta/\epsilon)D_{k-1,n}^\nu(\theta)$. The sum of the dyadic remainders has operator norm $O(n^{-M})$ for every $M>0$. By \eqref{e:parity} and the invariance of surface measure under the antipodal map, the estimates near the diagonal also hold near the antidiagonal.

\stephead{Summation in $\cR_k^\nu$} If $(1/p,1/q)\in\cR_k^\nu$, then
\[
    \frac1q\le\frac{\nu-1}{\nu+1}\left(1-\frac1p\right)\le\frac{\nu-1}{2(\nu+1)}.
\]
Thus \eqref{e:CSrange} holds, and \eqref{e:dyadic} with $r=k-1$ gives
\[
    \|T_{k-1,n,\epsilon}\|_{p\to q}
    \lesssim n^{(\nu-1)/2-\nu/q}\epsilon^{\nu(1/p_k-1/p)}.
\]
Since $p>p_k$, the sum over dyadic scales is dominated by the contribution from the largest scale. The far part satisfies the same bound $O(n^{(\nu-1)/2-\nu/q})$ by \eqref{e:farop}. The near-diagonal part satisfies a better bound by \eqref{e:nearop}, since
\[
    \nu\left(\frac1p-\frac1q\right)-k-\left(\frac{\nu-1}{2}-\frac{\nu}{q}\right)
    =\nu\left(\frac1p-\frac1{p_k}\right)<0.
\]
This proves the upper bound with exponent $(\nu-1)/2-\nu/q$ on the part of $\cR_k^\nu$ in the rectangle. By duality we obtain the exponent $\nu/p-(\nu+1)/2$ on the corresponding part of $(\cR_k^\nu)'$.

\stephead{Interpolation in $\cQ_k^\nu$} Put $S=\bigl(\frac12,\frac{\nu-1}{2(\nu+1)}\bigr)$. On $[S,B)$ we have $1/q=\frac{\nu-1}{\nu+1}(1-1/p)$, so the exponent just obtained satisfies
\[
    \frac{\nu-1}{2}-\frac{\nu}{q}
    =\frac{\nu-1}{2}\left(\frac1p-\frac1q\right).
\]
By duality, the first term in \eqref{e:alpha} also gives the upper bound on $[S',B')$. At $H$ the orthogonality of the projections gives $\|T_n\|_{2\to2}\lesssim_k1$. The part of $\cQ_k^\nu$ in the rectangle is the convex hull of $\{H\}\cup[S,B)\cup[S',B')$. Since the first term in \eqref{e:alpha} is affine in $(1/p,1/q)$, interpolation gives the desired bound throughout this region.

\stephead{Interpolation in $\cP_k^\nu$} On the bottom edge, where $q=\infty$, consider $1\le p<p_k$. The exponent $\nu(1/p_k-1/p)$ of $\epsilon$ in \eqref{e:dyadic} is now negative, so the largest contribution comes from $\epsilon\simeq n^{-1}$. Including the near and far parts, we obtain
\[
    \|T_n\|_{p\to\infty}
    \lesssim n^{(\nu-1)/2+\nu(1/p-1/p_k)}=n^{\nu/p-k}.
\]
By duality we obtain the exponent $\nu(1-1/q)-k$ on the right edge for $p=1$ and $p_k'<q\le\infty$. On $(B,B')$, Proposition~\ref{p:projection} gives the strong-type bound with exponent $\nu(1/p-1/q)-k$. This affine function of $(1/p,1/q)$ agrees with the exponents on both edge segments. Since the convex hull of the three segments is $\cP_k^\nu$, interpolation proves the upper bound there.

\stephead{The exceptional segments} At $p=p_k$ the exponent of $\epsilon$ in \eqref{e:dyadic} vanishes. To obtain the bound at $A$, we use the identity
\[
    \frac{\nu-1}{2}-(k-1)=\nu\left(1-\frac1{p_k}\right)=\frac{\nu}{p_k'}.
\]
By Lemma~\ref{l:kernel},
\[
    |D_{k-1,n}^\nu(\theta)|\lesssim n^{(\nu-1)/2}\theta^{-\nu/p_k'},
    \qquad 0<\theta\le\pi/2.
\]
Indeed, for $\theta\le n^{-1}$ the bound $n^{\nu-k}$ in \eqref{e:smallkernel} is at most the right-hand side. For $\theta\ge n^{-1}$ the estimate follows from \eqref{e:largekernel} and \eqref{e:amplitudesymbol}. By \eqref{e:parity} the same estimate holds on the other hemisphere with $\pi-\theta$ in place of $\theta$. Since a spherical cap of radius $\rho$ has measure $O(\rho^\nu)$, we obtain
\[
    \big\|D_{k-1,n}^\nu\big(\theta(\omega,\cdot)\big)\big\|_{L^{p_k',\infty}(\Sph^\nu)}
    \lesssim n^{(\nu-1)/2}
\]
uniformly in $\omega$. H\"older's inequality in Lorentz spaces now gives the bound at $A$,
\[
    \|T_n f\|_{L^\infty(\Sph^\nu)}
    \lesssim n^{(\nu-1)/2}\|f\|_{L^{p_k,1}(\Sph^\nu)}.
\]

For $q_k<q<\infty$, the layer cake representation gives
\[
    \|g\|_q^q\le q\|g\|_{L^{q_k,\infty}}^{q_k}\int_0^{\|g\|_\infty}t^{q-q_k-1}\dd t
    =\frac{q}{q-q_k}\|g\|_\infty^{q-q_k}\|g\|_{L^{q_k,\infty}}^{q_k}.
\]
Applying this to $g=\dif^{k-1}\Pi_n^\nu f$ and using the bound at $A$ together with \eqref{e:proj_rw} at $B$, we obtain
\[
    \|T_n f\|_{L^q(\Sph^\nu)}
    \lesssim n^{(\nu-1)/2-\nu/q}\|f\|_{L^{p_k,1}(\Sph^\nu)}.
\]
This proves the $L^{p_k,1}\to L^q$ bound on $[A,B)$. By duality we obtain the $L^p\to L^{p_k',\infty}$ bound on $[A',B')$. Together with the restricted weak-type estimates at $B$ and $B'$ from Section~\ref{sub:dyad}, this proves part \textup{(ii)}.

\stephead{Lower bound from a highest weight spherical harmonic} We now prove the four lower bounds corresponding to the terms in \eqref{e:alpha}. These bounds hold for all $1\le p,q\le\infty$. For the first, consider the highest weight spherical harmonic $Y_n(\omega)=(\omega_1+i\omega_2)^n$. Recall that
\[
    \|Y_n\|_{L^h(\Sph^\nu)}\simeq_{h,\nu} n^{-(\nu-1)/(2h)},
    \qquad 1\le h\le\infty,
\]
as shown in \cite[proof of (4.2)]{KL18} and \cite[Section~4.2]{KwonDiff}. Since $T_n Y_n=(-1)^{k-1}Y_n$ by orthogonality, we obtain
\[
    \|T_n\|_{p\to q}
    \ge\frac{\|Y_n\|_{L^q(\Sph^\nu)}}{\|Y_n\|_{L^p(\Sph^\nu)}}
    \simeq n^{\frac{\nu-1}{2}(1/p-1/q)}.
\]

\stephead{Reduction to kernel estimates} For the lower bounds from the diagonal and from a fixed annulus, one can adapt the test function arguments in \cite[proofs of (4.1) and (4.3)]{KL18} and \cite[Sections~4.1 and~4.3]{KwonDiff}. Here we use duality and the Nikolskii inequality to reduce both estimates to lower bounds for the $L^{p'}$ norm of the kernel with one variable fixed.

We recall the following special case of the Nikolskii inequality on the sphere (see \cite[(1.2)]{DGT20}). Every spherical polynomial $P$ of degree at most $N$ satisfies
\begin{equation}\label{e:poly-max}
    \|P\|_{L^\infty(\Sph^\nu)}\lesssim (1+N)^{\nu/h}\|P\|_{L^h(\Sph^\nu)},
    \qquad 1\le h\le\infty.
\end{equation}
Indeed, choose $\omega_0\in\Sph^\nu$ such that $|P(\omega_0)|=\|P\|_\infty$. The restriction of $P$ to any great circle is a trigonometric polynomial of degree at most $N$. Applying Bernstein's inequality along a shortest geodesic from $\omega_0$ to $\omega$, we obtain
\[
    |P(\omega)-P(\omega_0)|\le N\theta(\omega,\omega_0)\|P\|_{L^\infty(\Sph^\nu)}.
\]
Thus $|P|\ge\|P\|_\infty/2$ on the cap of radius $1/(2(1+N))$ centered at $\omega_0$. Since this cap has measure comparable to $(1+N)^{-\nu}$, \eqref{e:poly-max} follows.

By rotation invariance and duality,
\[
    \|T_n\|_{p\to\infty}
    =\big\|D_{k-1,n}^\nu\big(\theta(\omega,\cdot)\big)\big\|_{L^{p'}(\Sph^\nu)}
    \qquad\text{for every }\omega\in\Sph^\nu.
\]
Both the kernel with $\omega$ fixed and the output $T_n f$ are spherical polynomials of degree at most $n+2(k-1)$. Applying \eqref{e:poly-max} to the output with $h=q$ and taking the supremum over $\|f\|_p\le1$, we obtain
\begin{equation}\label{e:kernel-lower}
    \|T_n\|_{p\to q}
    \gtrsim n^{-\nu/q}\big\|D_{k-1,n}^\nu\big(\theta(\omega,\cdot)\big)\big\|_{L^{p'}(\Sph^\nu)}.
\end{equation}

\stephead{Lower bound from the diagonal} Let $\mathcal H_n^\nu$ be the space of spherical harmonics of degree $n$. By the addition formula,
\[
    D_{k-1,n}^\nu(0)=|\Sph^\nu|^{-1}\dif^{k-1}\dim\mathcal H_n^\nu.
\]
The dimension is a polynomial in $n$ of degree $\nu-1$ with positive leading coefficient. Taking $k-1$ differences gives a polynomial of degree $\nu-k$, so $|D_{k-1,n}^\nu(0)|\simeq n^{\nu-k}$. Combining \eqref{e:kernel-lower} with \eqref{e:poly-max} applied to the kernel with $h=p'$, we obtain
\[
    \|T_n\|_{p\to q}
    \gtrsim n^{-\nu/q-\nu/p'}|D_{k-1,n}^\nu(0)|
    \simeq n^{\nu(1/p-1/q)-k}.
\]
This gives the fourth term in \eqref{e:alpha}.

\stephead{Lower bounds from a fixed annulus and duality} We derive a lower bound away from the poles in a form that also applies to the shrinking annuli in Section~\ref{sub:angular-loss}. Fix $0<c_0<\pi/2$ and put
\[
    \Phi_m(\theta)=\left(m+\frac{\nu-1}{2}\right)\theta-\frac{(\nu-1)\pi}{4}.
\]
Applying the uniform Darboux formula \cite[Theorem~8.21.13, (8.21.18)]{Szego} with $\alpha=\beta=(\nu-2)/2$ and using \eqref{e:zonaljacobi} together with Stirling's formula, we obtain, uniformly for $m^{-1}\le\theta\le c_0$,
\[
    Z_m^\nu(\cos\theta)=c_\nu m^{(\nu-1)/2}(\sin\theta)^{-(\nu-1)/2}
    \left\{\cos\Phi_m(\theta)+O\big((m\sin\theta)^{-1}\big)\right\},
\]
where $c_\nu>0$. We apply this formula with $m=n+2j$ in \eqref{e:D} for $r=k-1$. For $0\le j\le k-1$ we have
\[
    \Phi_{n+2j}(\theta)=\Phi_n(\theta)+2j\theta,
    \qquad
    (n+2j)^{(\nu-1)/2}=n^{(\nu-1)/2}(1+O(n^{-1})).
\]
Thus we may replace $(n+2j)^{(\nu-1)/2}$ by $n^{(\nu-1)/2}$, absorbing the resulting error into the $O((n\sin\theta)^{-1})$ term inside the braces.

For the sum of the cosine terms, the binomial theorem gives
\[
    \begin{aligned}
        \sum_{j=0}^{k-1}(-1)^{k-1-j}\binom{k-1}{j}\cos\Phi_{n+2j}(\theta)
        &=\operatorname{Re}\big\{e^{i\Phi_n(\theta)}(e^{2i\theta}-1)^{k-1}\big\}\\
        &=2^{k-1}(\sin\theta)^{k-1}\cos\Psi_n(\theta),
    \end{aligned}
\]
where $\Psi_n(\theta)=\Phi_n(\theta)+(k-1)(\theta+\pi/2)$. Here we used $e^{2i\theta}-1=2ie^{i\theta}\sin\theta$.

After we factor out $(\sin\theta)^{k-1}$, the error inside the braces becomes $O(n^{-1}(\sin\theta)^{-k})$. Since $(\nu-1)/2-(k-1)=\nu/p_k'$, we conclude that, uniformly for $n^{-1}\le\theta\le c_0$,
\begin{equation}\label{e:angular-darboux}
    D_{k-1,n}^\nu(\theta)
    =c_{\nu,k}n^{(\nu-1)/2}(\sin\theta)^{-\nu/p_k'}
    \Big\{\cos\Psi_n(\theta)+O\big(n^{-1}(\sin\theta)^{-k}\big)\Big\},
\end{equation}
where $c_{\nu,k}=2^{k-1}c_\nu$. For the lower bounds we use this formula only where $n(\sin\theta)^k$ tends uniformly to infinity.

Since $|\cos t|\ge1/2$ on a set of length $2\pi/3$ in every interval of length $\pi$ and $\Psi_n'(\theta)=n+(\nu-1)/2+k-1$, we have
\begin{equation}\label{e:phase-measure}
    \big|\{\theta\in I\colon|\cos\Psi_n(\theta)|\ge1/2\}\big|
    =\frac23|I|+O(n^{-1})
\end{equation}
uniformly over all intervals $I\subset[n^{-1},c_0]$. The error comes from at most one incomplete period. Fix $0<c_1<c_0$ and let $E_n$ denote the set on the left for $I=[c_1,c_0]$. Then $|E_n|\gtrsim1$ for all sufficiently large $n$. In spherical coordinates,
\[
    \sigma\big(\{\eta\in\Sph^\nu\colon\theta(\omega,\eta)\in E_n\}\big)
    =|\Sph^{\nu-1}|\int_{E_n}(\sin\theta)^{\nu-1}\dd\theta
    \gtrsim1
\]
uniformly in $\omega$. On this fixed annulus the error in braces in \eqref{e:angular-darboux} is $O(n^{-1})$, so $|D_{k-1,n}^\nu(\theta)|\gtrsim n^{(\nu-1)/2}$ for $\theta\in E_n$. Hence \eqref{e:kernel-lower} gives
\[
    \|T_n\|_{p\to q}
    \gtrsim n^{-\nu/q}\big\|D_{k-1,n}^\nu\big(\theta(\omega,\cdot)\big)\big\|_{L^{p'}(\Sph^\nu)}
    \gtrsim n^{(\nu-1)/2-\nu/q}.
\]
This gives the second term in \eqref{e:alpha}. Applying the same bound to $(q',p')$ and using self-adjointness, we obtain
\[
    \|T_n\|_{p\to q}
    =\|T_n\|_{q'\to p'}
    \gtrsim n^{(\nu-1)/2-\nu/p'}
    =n^{\nu/p-(\nu+1)/2}.
\]
This proves the third lower bound and completes the proof of Theorem~\ref{t:angular}\,\textup{(i)}.

\subsection{Strong-type losses on the exceptional segments}\label{sub:angular-loss}

We now prove Theorem~\ref{t:angular}\,\textup{(iii)}. Since $T_n$ is self-adjoint, it suffices to consider $[A,B]$, where $p=p_k$ and $q_k\le q\le\infty$. For first differences, the failure of the strong-type estimate at the predicted power of $n$ was proved in \cite[Section~4.4]{KwonDiff} by rescaling to the Euclidean Bochner--Riesz operator of order $-2$. Here we quantify the loss directly on the sphere. The key observation is that at the exponent $p_k'$ the factor $(\sin\theta)^{-\nu/p_k'}$ in \eqref{e:angular-darboux} gives
\[
    \big((\sin\theta)^{-\nu/p_k'}\big)^{p_k'}(\sin\theta)^{\nu-1}\dd\theta
    =\frac{\dd\theta}{\sin\theta}.
\]
We will show that each of the dyadic annuli below contributes at least a constant times $n^{(\nu-1)p_k'/2}$ to the $p_k'$-th power of the kernel norm.

\stephead{Lower bound on $[A,B]$} Fix $0<\beta<1/k$ and take $c_0$ as in \eqref{e:angular-darboux}. For $n^{-\beta}\le\theta\le c_0$ the error inside the braces in that formula is $O(n^{k\beta-1})$. We take $n$ sufficiently large that its absolute value is at most $1/4$ throughout this range.

For each dyadic $\rho$ with $[\rho,2\rho]\subset[n^{-\beta},c_0]$, set
\[
    E_{n,\rho}=\{\theta\in[\rho,2\rho]\colon|\cos\Psi_n(\theta)|\ge1/2\}.
\]
By \eqref{e:phase-measure} and the inequality $n\rho\ge n^{1-\beta}$,
\[
    \frac{|E_{n,\rho}|}{\rho}=\frac23+O\big((n\rho)^{-1}\big)
    =\frac23+O(n^{\beta-1}).
\]
Since $\beta<1$, it follows that $|E_{n,\rho}|\gtrsim\rho$ uniformly in $\rho$ for all sufficiently large $n$. On $E_{n,\rho}$ the expression in braces in \eqref{e:angular-darboux} has absolute value at least $1/4$. Consequently,
\[
    \begin{aligned}
        \int_\rho^{2\rho}|D_{k-1,n}^\nu(\theta)|^{p_k'}(\sin\theta)^{\nu-1}\dd\theta
        &\gtrsim n^{(\nu-1)p_k'/2}\int_{E_{n,\rho}}\frac{\dd\theta}{\sin\theta}\\
        &\gtrsim n^{(\nu-1)p_k'/2}\frac{|E_{n,\rho}|}{\rho}
        \gtrsim n^{(\nu-1)p_k'/2}.
    \end{aligned}
\]
The intervals $[\rho,2\rho]$ under consideration have pairwise disjoint interiors, and there are $\beta\log_2 n+O(1)$ of them. Summing over these intervals in spherical coordinates and taking the $p_k'$-th root, we obtain
\[
    \big\|D_{k-1,n}^\nu\big(\theta(\omega,\cdot)\big)\big\|_{L^{p_k'}(\Sph^\nu)}
    \gtrsim n^{(\nu-1)/2}(\log n)^{1/p_k'}.
\]
Applying \eqref{e:kernel-lower} with $p=p_k$ now gives
\[
    \|T_n\|_{p_k\to q}\gtrsim n^{(\nu-1)/2-\nu/q}(\log n)^{1/p_k'},
    \qquad q_k\le q\le\infty.
\]
Since $T_n$ acts as $(-1)^{k-1}$ times the identity on $\mathcal H_n^\nu$, it is nonzero for every $n$. Adjusting the constant for the finitely many remaining degrees gives \eqref{e:angular-log} for all $n\ge2$.

\stephead{Strong and weak norms of spherical polynomials} For $1<h<\infty$ and every spherical polynomial $P$ of degree at most $N$, we claim that
\begin{equation}\label{e:poly-weak-strong}
    \|P\|_{L^h(\Sph^\nu)}
    \lesssim_{h,\nu} \big(\log(2+N)\big)^{1/h}\|P\|_{L^{h,\infty}(\Sph^\nu)}.
\end{equation}
Assume $P\ne0$ and normalize $P$ so that $\sup_{t>0}t\,\sigma\{|P|>t\}^{1/h}=1$. Put $M=\|P\|_{L^\infty(\Sph^\nu)}$. As in the proof of \eqref{e:poly-max}, we have $|P|\ge M/2$ on a cap of measure comparable to $(1+N)^{-\nu}$. Applying the weak norm bound at height $M/4$ gives
\[
    (1+N)^{-\nu}\lesssim \sigma\{|P|>M/4\}\le (4/M)^h,
\]
so $M\lesssim (1+N)^{\nu/h}$. At an arbitrary height $t>0$ we have $\sigma\{|P|>t\}\le\min\{|\Sph^\nu|,t^{-h}\}$. The layer cake representation therefore gives
\[
    \|P\|_{L^h(\Sph^\nu)}^h=h\int_0^M t^{h-1}\sigma\{|P|>t\}\dd t
    \le |\Sph^\nu|+h\int_1^{\max\{1,M\}}\frac{\dd t}{t}
    \lesssim_{h,\nu}\log(2+N),
\]
which proves \eqref{e:poly-weak-strong}.

\stephead{The logarithmic loss on the input side} We first account for the logarithmic factor common to the entire segment $[A,B]$. For $n\ge2$ and $q_k\le q\le\infty$, we have
\begin{equation}\label{e:angular-input-loss}
    \|T_n\|_{p_k\to q}
    \lesssim (\log n)^{1/p_k'}\|T_n\|_{L^{p_k,1}\to L^q}.
\end{equation}
Indeed, for $g\in L^{q'}(\Sph^\nu)$, Lorentz space duality and self-adjointness give
\[
    \begin{aligned}
        \|T_ng\|_{L^{p_k',\infty}(\Sph^\nu)}
        &\lesssim \sup_{\|f\|_{L^{p_k,1}}\le1}|\langle f,T_ng\rangle|\\
        &=\sup_{\|f\|_{L^{p_k,1}}\le1}|\langle T_nf,g\rangle|
        \le \|T_n\|_{L^{p_k,1}\to L^q}\|g\|_{L^{q'}(\Sph^\nu)}.
    \end{aligned}
\]
Since $T_ng$ is a spherical polynomial of degree at most $n+2(k-1)$, applying \eqref{e:poly-weak-strong} with $h=p_k'$ yields
\[
    \|T_ng\|_{L^{p_k'}(\Sph^\nu)}\lesssim(\log n)^{1/p_k'}\|T_n\|_{L^{p_k,1}\to L^q}\|g\|_{L^{q'}(\Sph^\nu)}.
\]
Taking the supremum over $\|g\|_{L^{q'}(\Sph^\nu)}\le1$ proves \eqref{e:angular-input-loss}, since $\|T_n\|_{q'\to p_k'}=\|T_n\|_{p_k\to q}$. This identity also holds for $q=\infty$, since the $L^\infty$ norm is obtained by pairing against the unit ball of $L^1$.

\stephead{Upper bounds on $[A,B)$ and at $B$} For $q_k<q\le\infty$, the $L^{p_k,1}\to L^q$ estimate on $[A,B)$ from Section~\ref{sub:angular-growth} gives
\[
    \|T_n\|_{L^{p_k,1}\to L^q}\lesssim n^{(\nu-1)/2-\nu/q}.
\]
Substituting this bound into \eqref{e:angular-input-loss} yields the reverse inequality in \eqref{e:angular-log} on $[A,B)$.

At $B$, the output space in \eqref{e:proj_rw} is $L^{q_k,\infty}$. Applying \eqref{e:poly-weak-strong} to $T_nf$ with $h=q_k$ introduces an additional logarithmic factor on the output side. More precisely,
\[
    \begin{aligned}
        \|T_nf\|_{q_k}
        &\lesssim(\log n)^{1/q_k}\|T_nf\|_{L^{q_k,\infty}}\\
        &\lesssim n^{(\nu-1)/2-\nu/q_k}(\log n)^{1/q_k}\|f\|_{L^{p_k,1}}.
    \end{aligned}
\]
Here we used $\nu(1/p_k-1/q_k)-k=(\nu-1)/2-\nu/q_k$. Combining this estimate with \eqref{e:angular-input-loss} at $q=q_k$ gives
\[
    \|T_n\|_{p_k\to q_k}
    \lesssim n^{(\nu-1)/2-\nu/q_k}(\log n)^{1/p_k'+1/q_k}.
\]
The bounds on $[A',B']$ follow by duality. This completes the proof of Theorem~\ref{t:angular}.

\begin{remark}\label{r:even-step}
Theorem~\ref{t:angular} and Proposition~\ref{p:projection} remain valid with $\Delta_\lambda$ in place of $\dif$ for every fixed positive even integer $\lambda=2m$. The implicit constants may depend on $\lambda$. Recall that $E_2$ denotes the shift by two. Since $E_{2m}=E_2^m$, we have
\[
    \Delta_\lambda=E_2^m-I
    =\left(\sum_{\ell=0}^{m-1}E_2^\ell\right)(E_2-I)
    =\left(\sum_{\ell=0}^{m-1}E_2^\ell\right)\dif.
\]
The two factors are polynomials in $E_2$ and hence commute. It follows that
\[
    \Delta_\lambda^r=\left(\sum_{\ell=0}^{m-1}E_2^\ell\right)^r\dif^r.
\]
Thus $\Delta_\lambda^r\Pi_n^\nu$ is a fixed finite linear combination of $\dif^r\Pi_{n+2j}^\nu$ with $0\le j\le r(m-1)$. Since $1+n+2j\simeq_{k,\lambda}1+n$ and, for $n\ge2$, $\log(n+2j)\simeq_{k,\lambda}\log n$, all upper bounds follow by the triangle inequality, using the quasi-triangle inequality for weak Lorentz spaces where needed.

For the lower bounds, the highest weight test is unchanged. To treat the diagonal, note that shifting a polynomial in $n$ preserves its leading coefficient. The sum of the coefficients in $(I+E_2+\cdots+E_2^{m-1})^{k-1}$ is $m^{k-1}$, so the leading coefficient of $\Delta_\lambda^{k-1}\dim\mathcal H_n^\nu$ is $m^{k-1}$ times that for step two. The proof of \eqref{e:kernel-lower} applies with the degree bound $n+\lambda(k-1)$ for both the kernel and the output.

For the annular lower bounds, the oscillatory factor in the derivation of \eqref{e:angular-darboux} becomes
\[
    (e^{i\lambda\theta}-1)^{k-1}
    =(2i)^{k-1}e^{im(k-1)\theta}(\sin m\theta)^{k-1}.
\]
Choose $0<c_0<\pi/\lambda$. Since $0<m\theta<\pi/2$ for $0<\theta\le c_0$, we have $\sin(m\theta)\simeq_\lambda\sin\theta$ there. Thus the amplitude in \eqref{e:angular-darboux} acquires the factor $(\sin(m\theta)/\sin\theta)^{k-1}\simeq_{k,\lambda}1$, and the error inside the braces remains $O_\lambda(n^{-1}(\sin\theta)^{-k})$. The new phase $\Phi_n(\theta)+(k-1)(m\theta+\pi/2)$ is affine with slope $n+(\nu-1)/2+m(k-1)$. Hence \eqref{e:phase-measure} still holds, and the arguments on fixed and shrinking annuli give the same powers of $n$ and $\log n$.
\end{remark}

\subsection{Bochner--Riesz operators of negative order}\label{sub:br}

The Bochner--Riesz operator of order $-k$ on $\R^\nu$ enters the proof of the exponential-weight estimate in \cite[Lemma~2.2]{JKL24}. Up to a constant, its kernel also arises as the Euclidean limit of the kernel of a single group $S_{k,n}$. To see how the coefficients in \eqref{e:Sn} select this particular order, we compare the limit for $S_{k,n}$ with that for $\dif^{k-1}\Pi_n^\nu$. This extends the rescaling argument for first differences in \cite[Lemma~4.1]{KwonDiff}. See also \cite[Lemma~4.2]{KL18} for single projections.

For the Fourier transform and its inverse, we use the convention
\[
    \widehat f(\xi)=\int_{\R^\nu}e^{-ix\cdot\xi}f(x)\dd x,
    \qquad
    \mathcal F^{-1}g(x)=\frac{1}{(2\pi)^\nu}
    \int_{\R^\nu}e^{ix\cdot\xi}g(\xi)\dd\xi.
\]
For a positive integer $j$, the Bochner--Riesz kernel $K_{-j}^\nu$ of order $-j$ is defined by
\[
    \widehat K_{-j}^\nu(\xi)=\delta^{(j-1)}(1-|\xi|^2),
\]
where the derivative is taken in the scalar argument. This multiplier is the value at $\alpha=-j$ of the analytic continuation of $(1-|\xi|^2)_+^\alpha/\Gamma(\alpha+1)$ (see \cite[Chapters~III and VI]{Horm90} and \cite[Section~2]{JKL24}). For $u>0$, polar coordinates give
\begin{equation}\label{e:br-radius}
    \mathcal K(u,x)\coloneqq\mathcal F^{-1}\!\left[\delta(u-|\xi|^2)\right](x)
    =\frac{u^{(\nu-2)/2}}{2(2\pi)^\nu}
    \int_{\Sph^{\nu-1}} e^{i\sqrt{u}\,x\cdot\omega}\dd\sigma(\omega).
\end{equation} 
Differentiating $j-1$ times with respect to $u$ and evaluating at $u=1$, we obtain
\begin{equation}\label{e:br-derivative}
    \partial_u^{j-1}\mathcal K(1,x)=K_{-j}^\nu(x).
\end{equation}
For $s>0$, the identity $\delta(s-|\xi|)=2s\,\delta(s^2-|\xi|^2)$ gives
\[
    \mathcal F^{-1}\!\left[\delta(s-|\xi|)\right](x)
    =2s\,\mathcal K(s^2,x).
\]

Recall the kernels $D_{k-1,n}^\nu$ and $G_{k,n}$ from \eqref{e:D} and Section~\ref{sub:interval}, respectively. The two representations \eqref{e:Sn} and \eqref{e:Newton} of $S_{k,n}$ give, for $n\ge0$,
\begin{equation}\label{e:group-kernels}
    G_{k,n}(\theta)
    =\sum_{j=0}^{k-1}\lambda_{k,n+2j,j}Z_{n+2j}^\nu(\cos\theta)
    =\sum_{r=0}^{k-1}c_{k,r}(n)D_{r,n}^\nu(\theta).
\end{equation}

\begin{proposition}\label{p:br-limits}
Let $k\ge2$ and $\nu\ge2k$ be integers. As $n\to\infty$, we have
\begin{align}
    n^{k-\nu}D_{k-1,n}^\nu(|x|/n)
    &\longrightarrow 2^{k-1}\left.\partial_s^{k-1}\big(2s\,\mathcal K(s^2,x)\big)\right|_{s=1},\label{e:br-diff}\\
    n^{2k-\nu}G_{k,n}(|x|/n)
    &\longrightarrow \frac{(-1)^{k-1}}{(k-1)!}K_{-k}^\nu(x),\label{e:br-group}
\end{align}
locally uniformly for $x\in\R^\nu$.
\end{proposition}

\begin{proof}
Both limits follow from the convergence of the rescaled projection kernels in $C^{k-1}$ with respect to the rescaled radius $s$. For \eqref{e:br-diff} we take finite differences at equally spaced values of $s$. For \eqref{e:br-group} the coefficients in \eqref{e:shiftlambda} turn the sum into a divided difference in the squared radius $u=s^2$.

\stephead{A differentiable family of projection kernels} We first extend the degree to a real parameter near $n$. For an integer $m\ge0$ we have
\begin{equation}\label{e:br-zonal}
    Z_m^\nu(\cos\theta)
    =a_\nu(m)\int_{\Sph^{\nu-1}}(\cos\theta+i\omega_1\sin\theta)^m\dd\bar\sigma(\omega),
\end{equation}
where $\bar\sigma$ is normalized surface measure on $\Sph^{\nu-1}$ and
\[
    a_\nu(m)=\frac{(2m+\nu-1)}{|\Sph^\nu|(\nu-1)!}\prod_{\ell=1}^{\nu-2}(m+\ell).
\]
To verify \eqref{e:br-zonal}, write $X=(X',X_{\nu+1})\in\R^{\nu+1}$. For each $\omega=(\omega_1,\ldots,\omega_\nu)\in\Sph^{\nu-1}$, the homogeneous polynomial $(X_{\nu+1}+iX'\cdot\omega)^m$ is harmonic since $1-|\omega|^2=0$. Its average over $\omega$ is therefore a homogeneous harmonic polynomial of degree $m$. By the rotation invariance of $\bar\sigma$, its restriction to $\Sph^\nu$ is invariant under all rotations fixing the north pole, where it takes the value $1$. By uniqueness of the normalized zonal harmonic of degree $m$, this restriction equals $Z_m^\nu(X_{\nu+1})/Z_m^\nu(1)$. Taking $X_{\nu+1}=\cos\theta$ and $X'=(\sin\theta,0,\ldots,0)$ gives \eqref{e:br-zonal}, since $Z_m^\nu(1)=a_\nu(m)$ by \eqref{e:zonaljacobi}.

We now use the polynomial $a_\nu(m)$ for real $m$. For $1/2\le s\le3/2$ and $x\in\R^\nu$, put
\[
    m=ns-\frac{\nu-1}{2},\qquad
    b_n=\cos(|x|/n)+i\omega_1\sin(|x|/n).
\]
For $x$ in a fixed compact set and $n$ sufficiently large, we have
\[
    \operatorname{Re} b_n=\cos(|x|/n)>0
\]
for all $\omega\in\Sph^{\nu-1}$. We may therefore define
\[
    F_n(s,x)
    = n^{1-\nu}a_\nu(m)
    \int_{\Sph^{\nu-1}}b_n^m\dd\bar\sigma(\omega),
    \qquad b_n^m=\exp(m\log b_n),
\]
where $\log$ denotes the principal logarithm. This defines a smooth function of $s$ and, by \eqref{e:br-zonal},
\[
    F_n(s,x)=n^{1-\nu}Z_m^\nu(\cos(|x|/n))
\]
whenever $m$ is a nonnegative integer.

Since
\[
    b_n=1+\frac{i|x|\omega_1}{n}+O(n^{-2}),
\qquad    n\log b_n=i|x|\omega_1+O(n^{-1}),
\]
it follows that
\[
    m\log b_n
    =\left(s-\frac{\nu-1}{2n}\right)n\log b_n
    =is|x|\omega_1+O(n^{-1}),
\]
and hence $b_n^m=e^{is|x|\omega_1}+O(n^{-1})$. Since $b_n$ is independent of $s$ and $\partial_s m=n$, we obtain, for $0\le\ell\le k-1$,
\[        \partial_s^\ell b_n^m
        =(n\log b_n)^\ell b_n^m
        =(i|x|\omega_1)^\ell e^{is|x|\omega_1}+O(n^{-1})
        =\partial_s^\ell e^{is|x|\omega_1}+O(n^{-1}).	\]
All error estimates are uniform for $\omega\in\Sph^{\nu-1}$, bounded $x$, and $1/2\le s\le3/2$.

The rescaled prefactor can be written as
\[
    n^{1-\nu}a_\nu(m)
    =\frac{2s}{(\nu-1)!\,|\Sph^\nu|}
    \prod_{\ell=1}^{\nu-2}
    \left(s+\frac{2\ell-\nu+1}{2n}\right).
\]
It is a polynomial in $s$ that converges to $2s^{\nu-1}/((\nu-1)!\,|\Sph^\nu|)$ in $C^{k-1}([1/2,3/2])$ as $n\to\infty$. Combining these two convergence statements, we obtain
\[
    F_n(s,x)\longrightarrow
    \frac{2s^{\nu-1}}{(\nu-1)!\,|\Sph^\nu|}
    \int_{\Sph^{\nu-1}}e^{is|x|\omega_1}
    \dd\bar\sigma(\omega)
\]
in $C^{k-1}([1/2,3/2])$ with respect to $s$ and locally uniformly in $x$. By rotational invariance of the surface measure,
\[
    \int_{\Sph^{\nu-1}}e^{is|x|\omega_1}\dd\bar\sigma(\omega)
    =\frac{1}{|\Sph^{\nu-1}|}
    \int_{\Sph^{\nu-1}}e^{isx\cdot\omega}\dd\sigma(\omega).
\]
Using the identity
\[
    \frac{2}{(\nu-1)!\,|\Sph^\nu|\,|\Sph^{\nu-1}|}
    =\frac{1}{(2\pi)^\nu},
\]
we conclude that
\begin{equation}\label{e:br-profile}
    F_n(s,x)\longrightarrow
    \frac{s^{\nu-1}}{(2\pi)^\nu}
    \int_{\Sph^{\nu-1}}e^{isx\cdot\omega}\dd\sigma(\omega)
    =2s\,\mathcal K(s^2,x),
\end{equation}
where the last equality follows from \eqref{e:br-radius}.

\stephead{Differences in the radius}
For $0\le j\le k-1$, set
\[
    s_j=1+\frac{\nu-1+4j}{2n}.
\]
For all sufficiently large $n$, the points $s_j$ lie in $[1/2,3/2]$. Since $ns_j-(\nu-1)/2=n+2j$ is a nonnegative integer, we have
\[
    Z_{n+2j}^\nu(\cos(|x|/n))
    =n^{\nu-1}F_n(s_j,x).
\]
The identity $s_j=s_0+2j/n$ allows us to apply \eqref{e:diff_integral} in the $s$ variable with step size $2/n$. Changing variables by $v_i=nt_i$ in the last step, we obtain
\[
    \begin{aligned}
        n^{k-\nu}D_{k-1,n}^\nu(|x|/n)
        &=n^{k-1}\Delta_{2/n}^{k-1}F_n(s_0,x)\\
        &=n^{k-1}\int_{[0,2/n]^{k-1}}
        \partial_s^{k-1}F_n
        \left(s_0+t_1+\cdots+t_{k-1},x\right)\dd t\\
        &=\int_{[0,2]^{k-1}}\partial_s^{k-1}F_n
        \left(s_0+\frac{v_1+\cdots+v_{k-1}}{n},x\right)\dd v.
    \end{aligned}
\]
The first argument $s_0+(v_1+\cdots+v_{k-1})/n$ tends to $1$ uniformly for $v\in[0,2]^{k-1}$. Since $|[0,2]^{k-1}|=2^{k-1}$, the $C^{k-1}$ convergence in \eqref{e:br-profile} implies that the last integral converges locally uniformly in $x$ to
\[
    2^{k-1}\left.\partial_s^{k-1}\big(2s\,\mathcal K(s^2,x)\big)\right|_{s=1}.
\]
This proves \eqref{e:br-diff}.

\stephead{Divided differences in the squared radius}
Set $u_j=s_j^2$ for $0\le j\le k-1$. We rewrite
\eqref{e:shiftlambda} in the form
\begin{equation}\label{e:br-weights}
    \lambda_{k,n+2j,j}
    =\frac{(-1)^{k-1}n^{1-2k}}{2s_j}
    \prod_{\substack{0\le i\le k-1\\i\ne j}}
    \frac1{u_j-u_i}.
\end{equation}
Indeed, the factor in the denominator of \eqref{e:shiftlambda} corresponding to $i=j$ is $2n+\nu-1+4j=2ns_j$. For the remaining factors we use
\[
    n^2(u_j-u_i)=2(j-i)(2n+\nu-1+2j+2i),
    \qquad
    \prod_{i\ne j}(j-i)=(-1)^{k-1-j}j!(k-1-j)!.
\]

For $u\in[1/2,3/2]$, define
\[
    \mathcal K_n(u,x)
    =\frac{F_n(\sqrt u,x)}{2\sqrt u}.
\]
Since $\partial_u=(2s)^{-1}\partial_s$ under the change of variables $u=s^2$, we have, for $0\le\ell\le k-1$,
\[
    (\partial_u^\ell\mathcal K_n)(s^2,x)
    =\left(\frac1{2s}\partial_s\right)^\ell
    \left(\frac{F_n(s,x)}{2s}\right).
\]
As $s$ is bounded away from zero, repeated application of the product rule and \eqref{e:br-profile} show that $\mathcal K_n$ converges to $\mathcal K$ in $C^{k-1}([1/2,3/2])$ with respect to $u$, locally uniformly in $x$. 

For all sufficiently large $n$, each $u_j$ lies in $[1/2,3/2]$ and
\[
    \frac{Z_{n+2j}^\nu(\cos(|x|/n))}{2s_j}
    =n^{\nu-1}\frac{F_n(s_j,x)}{2s_j}
    =n^{\nu-1}\mathcal K_n(u_j,x).
\] 
Substituting \eqref{e:br-weights} into \eqref{e:group-kernels} yields
\begin{equation}\label{e:br-divided}
    n^{2k-\nu}G_{k,n}(|x|/n)
    =(-1)^{k-1}\sum_{j=0}^{k-1} \left(\mathcal K_n(u_j,x)
   \middle/\prod_{\substack{0\le i\le k-1\\i\ne j}}(u_j-u_i) \right).
\end{equation}
The sum on the right-hand side of \eqref{e:br-divided} is the divided difference of order $k-1$ of $\mathcal K_n(\cdot,x)$ at the nodes $u_0,\ldots,u_{k-1}$ (see \cite[(3.3.35)]{DLMF}). To pass to the limit as these nodes approach $1$, we use an integral representation. Let
\[
    \Sigma_{k-1}
    =\left\{v\in[0,\infty)^{k-1}\colon
    \sum_{i=1}^{k-1}v_i\le1\right\},
    \qquad
    v_0=1-\sum_{i=1}^{k-1}v_i.
\]
The Genocchi--Hermite formula \cite[(52)]{deBoor} gives
\[
    n^{2k-\nu}G_{k,n}(|x|/n)
    =(-1)^{k-1}\int_{\Sigma_{k-1}}
    \partial_u^{k-1}\mathcal K_n
    \left(\sum_{i=0}^{k-1}v_i u_i,x\right)\dd v.
\]
Since
\[
    \left|\sum_{i=0}^{k-1}v_i u_i-1\right|
    \le\max_{0\le i\le k-1}|u_i-1|
    \longrightarrow0
\]
uniformly for $v\in\Sigma_{k-1}$, the $C^{k-1}$ convergence of $\mathcal K_n$ to $\mathcal K$ and the identity $|\Sigma_{k-1}|=1/(k-1)!$ give
\[
    n^{2k-\nu}G_{k,n}(|x|/n)
    \longrightarrow
    \frac{(-1)^{k-1}}{(k-1)!}
    \partial_u^{k-1}\mathcal K(1,x)
    =\frac{(-1)^{k-1}}{(k-1)!}K_{-k}^\nu(x)
\]
locally uniformly in $x$, where the last equality follows from \eqref{e:br-derivative}. This proves \eqref{e:br-group}.
\end{proof}

The argument leading to \eqref{e:br-profile} also applies when $k=1$ and $\nu\ge2$. Evaluating \eqref{e:br-profile} at $s=1+(\nu-1)/(2n)$ and using $G_{1,n}(\theta)=D_{0,n}^\nu(\theta)/(2n+\nu-1)$, we obtain
\[
    n^{1-\nu}D_{0,n}^\nu(|x|/n)\longrightarrow 2K_{-1}^\nu(x),\qquad
    n^{2-\nu}G_{1,n}(|x|/n)\longrightarrow K_{-1}^\nu(x)
\]
locally uniformly in $x$.

\stephead{Cancellation of the lower orders} Denote the limit in \eqref{e:br-diff} by $L_k^\nu$. Since $\partial_s=2s\partial_u$ under the change of variables $u=s^2$, the coefficient of $(\partial_u^{k-1}\mathcal K)(1,x)$ in $L_k^\nu(x)$ is
\[
    \left.2^{k-1}(2s)^k\right|_{s=1}=2^{2k-1}.
\]
All remaining terms involve at most $k-2$ derivatives of $\mathcal K$ with respect to $u$. Thus, by \eqref{e:br-derivative},
\begin{equation}\label{e:br-combination}
    L_k^\nu=2^{2k-1}K_{-k}^\nu
    +\sum_{j=1}^{k-1}b_{k,j}K_{-j}^\nu
\end{equation}
for some constants $b_{k,j}$. To compare this with \eqref{e:br-group}, observe that the term of order $r$ in the second sum in \eqref{e:group-kernels}, after rescaling, is
\[
    n^{2k-\nu}c_{k,r}(n)D_{r,n}^\nu(|x|/n)
    =\big(n^{2k-1-r}c_{k,r}(n)\big)
    \big(n^{r+1-\nu}D_{r,n}^\nu(|x|/n)\big).
\]
The first factor has a finite nonzero limit by \eqref{e:ckexact}. The second tends to $L_{r+1}^\nu$ by \eqref{e:br-diff} with $k=r+1$ for $r\ge1$, and by the $k=1$ limit above for $r=0$. Only $r=k-1$ contributes to $K_{-k}^\nu$, with coefficient
\[
    2^{2k-1}\lim_{n\to\infty}n^k c_{k,k-1}(n)=\frac{(-1)^{k-1}}{(k-1)!}.
\]
Comparison with \eqref{e:br-group} shows that the remaining terms cancel. For example, when $k=2$, the two terms in the formula for $S_{2,n}$ in Remark~\ref{r:examples} give the limiting kernel
\[
    \frac14 L_1^\nu-\frac18 L_2^\nu
    =\frac14(2K_{-1}^\nu)-\frac18(8K_{-2}^\nu+4K_{-1}^\nu)
    =-K_{-2}^\nu.
\]

Convolution with $L_k^\nu$ is bounded from $L^p$ to $L^q$ if and only if convolution with $K_{-k}^\nu$ is bounded between the same spaces. Indeed, by the identity $t\delta^{(\ell)}(t)=-\ell\delta^{(\ell-1)}(t)$ for $\ell\ge1$, we can express \eqref{e:br-combination} on the Fourier transform side as
\[
    \widehat{L_k^\nu}(\xi)=P(1-|\xi|^2)\delta^{(k-1)}(1-|\xi|^2)=P(1-|\xi|^2)\widehat{K_{-k}^\nu}(\xi),
\]
where $P$ is a polynomial with $P(0)=2^{2k-1}$. Choose $\chi\in C_0^\infty(\R^\nu)$ equal to $1$ near the unit sphere and supported where $P(1-|\xi|^2)\ne0$. Since both multipliers are supported on the sphere,
\[
    \widehat{L_k^\nu}(\xi)= \chi(\xi) P(1-|\xi|^2) \widehat{K_{-k}^\nu}(\xi),\qquad
    \widehat{K_{-k}^\nu}(\xi)=\frac{\chi(\xi)}{P(1-|\xi|^2)}\,\widehat{L_k^\nu}(\xi).
\]
Here the quotient is extended by zero off the support of $\chi$. Both smooth cutoff factors have integrable inverse Fourier transforms, so Young's inequality gives the two implications (cf.~\cite[Lemma~4.1]{KwonDiff}).

The Euclidean strong-type region for $K_{-k}^\nu$ is precisely $\cP_k^\nu$. The bounds on $[A,B)$, at $B$, and on the dual segments in Theorem~\ref{t:angular}\,\textup{(ii)} also have Euclidean counterparts. For necessity, see B\"orjeson \cite{Bor86}. References for the upper bounds include Guti\'errez \cite{Gut00}, Bak \cite{Bak97}, and Cho, Kim, Lee, and Shim \cite{CKLS05}. These bounds are summarized in \cite[Section~2, (2.3)--(2.5)]{JKL24}.

We now use the limit \eqref{e:br-group} to prove the converse to Proposition~\ref{p:grouped}.

\begin{corollary}\label{c:group-optimal}
Let $k\ge1$ and $\nu+1>2k$. Suppose that $1\le p,q\le\infty$ satisfy
\[
    1/p-1/q=2k/(\nu+1).
\]
Then
\[
    \|S_{k,n}\|_{p\to q}\lesssim\ang^{-2k/(\nu+1)}
\]
uniformly in $n\ge0$ if and only if $(1/p,1/q)\in(B,B')$.
\end{corollary}
\begin{proof}
Proposition~\ref{p:grouped} gives sufficiency. Conversely, suppose that \eqref{e:groupbound} holds. We show that convolution with $K_{-k}^\nu$ is bounded from $L^p(\R^\nu)$ to $L^q(\R^\nu)$.

For $x\in B(0,n)\subset\R^\nu$, set
\[
    h_n(x)=\sqrt{1- |x|^2/n^2},
    \qquad
    \omega_n(x)=(x/n,h_n(x)).
\]
Then $\omega_n$ parametrizes the upper hemisphere of $\Sph^\nu$, and the surface measure is given by
\[
    \dd\sigma(\omega_n(x))
    =n^{-\nu}h_n(x)^{-1} \dd x.
\]
Since $h_n(x)=1+O(n^{-2})$ locally uniformly in $x$, we have
\[
    n^2|\omega_n(x)-\omega_n(y)|^2
    =|x-y|^2+n^2|h_n(x)-h_n(y)|^2
    =|x-y|^2+O(n^{-2})
\]
uniformly for $x,y$ in compact sets. Using the identity
\[
    \theta(\omega,\eta)
    =2\arcsin (|\omega-\eta|/2)
    =|\omega-\eta|+O(|\omega-\eta|^3)
\]
as $|\omega-\eta|\to 0$, we obtain
\begin{equation}\label{e:normal-limit}
    n\theta(\omega_n(x),\omega_n(y))
    =n|\omega_n(x)-\omega_n(y)|+O(n^{-2})
    \longrightarrow |x-y|
\end{equation}
locally uniformly in $(x,y)$.

Let $f\in C_0^\infty(\R^\nu)$ and take $n$ sufficiently large so that $\supp f\subset B(0,n)$. Define $f_n$ on the upper hemisphere by
\[
    f_n(\omega_n(y))=h_n(y)f(y)
\]
and extend it by zero to the rest of $\Sph^\nu$. Since $1/p\ge 2k/(\nu+1)>0$ and $0<h_n\le1$, we have
\[        \|f_n\|_{L^p(\Sph^\nu)}^p
        =n^{-\nu}\int_{B(0,n)}|f(y)|^p h_n(y)^{p-1}\dd y
        \le n^{-\nu}\|f\|_{L^p(\R^\nu)}^p.\]
Changing variables in the integral defining $S_{k,n}f_n$, we obtain
\[
    n^{2k}(S_{k,n}f_n)(\omega_n(x))
    =\int_{\supp f}n^{2k-\nu}G_{k,n}
    \big(\theta(\omega_n(x),\omega_n(y))\big)f(y)\dd y.
\]
By \eqref{e:br-group} and \eqref{e:normal-limit}, together with the continuity and radiality of $K_{-k}^\nu$, we have
\[
    n^{2k-\nu}G_{k,n}
    \big(\theta(\omega_n(x),\omega_n(y))\big)
    \longrightarrow
    \frac{(-1)^{k-1}}{(k-1)!}K_{-k}^\nu(x-y)
\]
locally uniformly in $(x,y)$. For $k=1$, we use the corresponding limit following Proposition~\ref{p:br-limits}. Consequently,
\begin{equation}\label{e:br-transfer}
    n^{2k}(S_{k,n}f_n)(\omega_n(x))
    \longrightarrow
    \frac{(-1)^{k-1}}{(k-1)!}(K_{-k}^\nu*f)(x)
\end{equation}
locally uniformly in $x$. Fix $R>0$. For $n>R$, using $h_n\le1$ and the estimate for $\|f_n\|_{L^p(\Sph^\nu)}$ above, we obtain
\[
    \begin{aligned}
        \big\|n^{2k}(S_{k,n}f_n)\circ\omega_n\big\|_{L^q(B(0,R))}
        &\le n^{2k+\nu/q}\|S_{k,n}f_n\|_{L^q(\Sph^\nu)}
        \le n^{2k+\nu/q} \|S_{k,n}\|_{p\to q}\|f_n\|_{L^p(\Sph^\nu)} \\
        &\lesssim n^{2k+\nu/q-\nu/p-2k/(\nu+1)}\|f\|_{L^p(\R^\nu)}
        =\|f\|_{L^p(\R^\nu)}.
    \end{aligned}
\]
The last inequality follows from \eqref{e:groupbound} and the scaling relation $1/p-1/q=2k/(\nu+1)$.

Since the implied constant is independent of $R$ and $f$, letting $n\to\infty$ and using \eqref{e:br-transfer}, we obtain
\[
    \|K_{-k}^\nu*f\|_{L^q(B(0,R))}
    \lesssim\|f\|_{L^p(\R^\nu)}.
\]
Letting $R\to\infty$ and using density, we conclude that convolution with $K_{-k}^\nu$ is bounded from $L^p(\R^\nu)$ to $L^q(\R^\nu)$. The necessary conditions of B\"orjeson \cite{Bor86} now give
\[
    \frac1p>\frac{\nu-1+2k}{2\nu},\qquad
    \frac1q<\frac{\nu+1-2k}{2\nu}.
\]
On the scaling line, these inequalities are equivalent to $(1/p,1/q)\in(B,B')$, as required.
\end{proof}

\begin{remark}
For $k\ge2$, the lower-order differences in \eqref{e:Newton} are essential to the cancellation of the lower-order Bochner--Riesz kernels in the Euclidean limit \eqref{e:br-group}. At the endpoint $B$, however, their combined contribution to the $L^{p_k}\to L^{q_k}$ norm of $S_{k,n}$ is asymptotically negligible. Indeed, by \eqref{e:Newton}, \eqref{e:ckbound}, and Proposition~\ref{p:projection},
\[
        \big\|S_{k,n}-c_{k,k-1}(n)\dif^{k-1}\Pi_n^\nu\big\|_{p_k\to q_k}
        \le\sum_{r=0}^{k-2}|c_{k,r}(n)|\,\|\dif^r\Pi_n^\nu\|_{p_k\to q_k}
        \lesssim n^{-2k/(\nu+1)}.
\]
On the other hand, since $(\nu-1)/2-\nu/q_k=k-2k/(\nu+1)$, combining \eqref{e:ckbound} with \eqref{e:angular-log} gives
\[
    |c_{k,k-1}(n)|\,\|\dif^{k-1}\Pi_n^\nu\|_{p_k\to q_k}
    \gtrsim n^{-2k/(\nu+1)}(\log n)^{1/p_k'}.
\]
The reverse triangle inequality therefore yields
\[
    \frac{n^k\|S_{k,n}\|_{p_k\to q_k}}
    {\|\dif^{k-1}\Pi_n^\nu\|_{p_k\to q_k}}
    =n^k|c_{k,k-1}(n)|+O\big((\log n)^{-1/p_k'}\big).
\]
Consequently, by \eqref{e:ckexact},
\[
    \lim_{n\to\infty}
    \frac{n^k\|S_{k,n}\|_{p_k\to q_k}}
    {\|\dif^{k-1}\Pi_n^\nu\|_{p_k\to q_k}}
    =\frac{1}{2^{2k-1}(k-1)!}.
\]
The same conclusion holds at $B'$ by duality. Thus the highest-order difference accounts for the entire logarithmic loss of a single group at both endpoints. In particular, any improvement in the logarithmic bounds for either operator carries over to the other. The optimal logarithmic power at these two endpoints remains open.
\end{remark}

\section*{Acknowledgments} The author is grateful to Sanghyuk Lee and Eunhee Jeong for helpful discussions and for their collaboration on related problems.

The author used ChatGPT (OpenAI) to assist in identifying relevant literature, language editing, and improving the clarity and exposition of the manuscript. All mathematical arguments and results were independently verified by the author, who takes full responsibility for the content of this paper.

\raggedbottom


\begin{thebibliography}{99}

\bibitem{Bak97} J.-G. Bak, \emph{Sharp estimates for the Bochner--Riesz operator of negative order in $\R^2$}, Proc. Amer. Math. Soc. \textbf{125} (1997), no.~7, 1977--1986.

\bibitem{BL76} J. Bergh and J. L\"ofstr\"om, \emph{Interpolation Spaces. An Introduction}, Grundlehren der mathematischen Wissenschaften, vol.~223, Springer-Verlag, Berlin, 1976.

\bibitem{Bor86} L. B\"orjeson, \emph{Estimates for the Bochner--Riesz operator with negative index}, Indiana Univ. Math. J. \textbf{35} (1986), no.~2, 225--233.

\bibitem{Bourgain85} J. Bourgain, \emph{Estimations de certaines fonctions maximales}, C. R. Acad. Sci. Paris S\'er. I Math. \textbf{301} (1985), no.~10, 499--502.

\bibitem{BK79} H. Br\'ezis and T. Kato, \emph{Remarks on the Schr\"odinger operator with singular complex potentials}, J. Math. Pures Appl. (9) \textbf{58} (1979), no.~2, 137--151.

\bibitem{CKLS05} Y. Cho, Y. Kim, S. Lee, and Y. Shim, \emph{Sharp $L^p$--$L^q$ estimates for Bochner--Riesz operators of negative index in $\R^n$, $n\ge3$}, J. Funct. Anal. \textbf{218} (2005), no.~1, 150--167.

\bibitem{DFT16} F. Dai, H. Feng, and S. Tikhonov, \emph{Reverse H\"older's inequality for spherical harmonics}, Proc. Amer. Math. Soc. \textbf{144} (2016), no.~3, 1041--1051.

\bibitem{DGT20} F. Dai, D. Gorbachev, and S. Tikhonov, \emph{Nikolskii inequality for lacunary spherical polynomials}, Proc. Amer. Math. Soc. \textbf{148} (2020), no.~3, 1169--1174.

\bibitem{deBoor} C. de Boor, \emph{Divided differences}, Surv. Approx. Theory \textbf{1} (2005), 46--69.

\bibitem{FW85} C. L. Frenzen and R. Wong, \emph{A uniform asymptotic expansion of the Jacobi polynomials with error bounds}, Canad. J. Math. \textbf{37} (1985), no.~5, 979--1007.

\bibitem{Gag59} E. Gagliardo, \emph{Ulteriori propriet\`a di alcune classi di funzioni in pi\`u variabili}, Ricerche Mat. \textbf{8} (1959), 24--51.

\bibitem{Gut00} S. Guti\'errez, \emph{A note on restricted weak-type estimates for Bochner--Riesz operators with negative index in $\R^n$, $n\ge2$}, Proc. Amer. Math. Soc. \textbf{128} (2000), no.~2, 495--501.

\bibitem{Horm90} L. H\"ormander, \emph{The Analysis of Linear Partial Differential Operators I. Distribution Theory and Fourier Analysis}, 2nd ed., Springer Study Edition, Springer-Verlag, Berlin, 1990.

\bibitem{Hunt66} R. A. Hunt, \emph{On $L(p,q)$ spaces}, Enseign. Math. (2) \textbf{12} (1966), 249--276.

\bibitem{IJ03} A. D. Ionescu and D. Jerison, \emph{On the absence of positive eigenvalues of Schr\"odinger operators with rough potentials}, Geom. Funct. Anal. \textbf{13} (2003), no.~5, 1029--1081.

\bibitem{JKL22} E. Jeong, Y. Kwon, and S. Lee, \emph{Carleman estimates and boundedness of associated multiplier operators}, Comm. Partial Differential Equations \textbf{47} (2022), no.~4, 774--796.

\bibitem{JKL24} E. Jeong, Y. Kwon, and S. Lee, \emph{Carleman inequalities and unique continuation for the polyharmonic operators}, J. Differential Equations \textbf{385} (2024), 86--120.

\bibitem{JLR24} E. Jeong, S. Lee, and J. Ryu, \emph{Unique continuation for the heat operator with potentials in weak spaces}, Anal. PDE \textbf{17} (2024), no.~7, 2257--2274.

\bibitem{Jerison86} D. Jerison, \emph{Carleman inequalities for the Dirac and Laplace operators and unique continuation}, Adv. Math. \textbf{62} (1986), no.~2, 118--134.

\bibitem{JK85} D. Jerison and C. E. Kenig, \emph{Unique continuation and absence of positive eigenvalues for Schr\"odinger operators}, Ann. of Math. (2) \textbf{121} (1985), no.~3, 463--488.

\bibitem{Jordan} C. Jordan, \emph{Calculus of Finite Differences}, 2nd ed., Chelsea Publishing Company, New York, 1950.

\bibitem{KU16} K. Krupchyk and G. Uhlmann, \emph{Inverse boundary problems for polyharmonic operators with unbounded potentials}, J. Spectr. Theory \textbf{6} (2016), no.~1, 145--183.

\bibitem{KwonDiff} Y. Kwon, \emph{Estimates for differences of spherical harmonic projections}, \href{https://arxiv.org/abs/2612.01266}{arXiv:2612.01266}, 2026.

\bibitem{KL18} Y. Kwon and S. Lee, \emph{Sharp $L^p$--$L^q$ estimates for the spherical harmonic projection}, Harmonic analysis and nonlinear partial differential equations, RIMS K\^oky\^uroku Bessatsu, B70, Res. Inst. Math. Sci., Kyoto, 2018, pp. 33--58.

\bibitem{Laba88} I. \L aba, \emph{Unique continuation for Schr\"odinger operators and for higher powers of the Laplacian}, Math. Methods Appl. Sci. \textbf{10} (1988), 531--542.

\bibitem{Lerner19} N. Lerner, \emph{Carleman Inequalities. An Introduction and More}, Grundlehren der mathematischen Wissenschaften, vol.~353, Springer, Cham, 2019.

\bibitem{Li04} Y. Y. Li, \emph{Remark on some conformally invariant integral equations: the method of moving spheres}, J. Eur. Math. Soc. (JEMS) \textbf{6} (2004), no.~2, 153--180.

\bibitem{Nir59} L. Nirenberg, \emph{On elliptic partial differential equations}, Ann. Scuola Norm. Sup. Pisa Cl. Sci. (3) \textbf{13} (1959), 115--162.

\bibitem{DLMF} F.~W.~J. Olver, A.~B. Olde Daalhuis, D.~W. Lozier, B.~I. Schneider, R.~F. Boisvert, C.~W. Clark, B.~R. Miller, B.~V. Saunders, H.~S. Cohl, and M.~A. McClain (eds.), \emph{NIST Digital Library of Mathematical Functions}, \url{https://dlmf.nist.gov/}.

\bibitem{Seo15} I. Seo, \emph{Unique continuation for fractional Schr\"odinger operators in three and higher dimensions}, Proc. Amer. Math. Soc. \textbf{143} (2015), no.~4, 1661--1664.

\bibitem{Siem25} J. Siemianowski, \emph{Br\'ezis--Kato type regularity results for higher order elliptic operators}, Topol. Methods Nonlinear Anal. \textbf{65} (2025), no.~1, 203--217.

\bibitem{Sogge86} C. D. Sogge, \emph{Oscillatory integrals and spherical harmonics}, Duke Math. J. \textbf{53} (1986), no.~1, 43--65.

\bibitem{Sogge90} C. D. Sogge, \emph{Strong uniqueness theorems for second order elliptic differential equations}, Amer. J. Math. \textbf{112} (1990), no.~6, 943--984.

\bibitem{Stein70} E. M. Stein, \emph{Singular Integrals and Differentiability Properties of Functions}, Princeton Mathematical Series, vol.~30, Princeton University Press, Princeton, NJ, 1970.

\bibitem{Stein85} E. M. Stein, \emph{Appendix to ``Unique continuation''}, Ann. of Math. (2) \textbf{121} (1985), no.~3, 489--494.

\bibitem{Stein86} E.~M. Stein, \emph{Oscillatory integrals in {F}ourier analysis}, Beijing lectures in harmonic analysis ({B}eijing, 1984), Ann. of Math. Stud., vol. 112, Princeton Univ. Press, Princeton, NJ, 1986, pp.~307--355.

\bibitem{SW71} E. M. Stein and G. Weiss, \emph{Introduction to Fourier Analysis on Euclidean Spaces}, Princeton Mathematical Series, vol.~32, Princeton University Press, Princeton, NJ, 1971.

\bibitem{Szego} G. Szeg\H{o}, \emph{Orthogonal Polynomials}, 4th ed., American Mathematical Society Colloquium Publications, vol.~23, American Mathematical Society, Providence, RI, 1975.

\bibitem{Wolff90} T.~H. Wolff, \emph{Unique continuation for
$|\Delta u|\le V|\nabla u|$ and related problems},
Rev. Mat. Iberoam. \textbf{6} (1990), no.~4, 155--200.

\bibitem{Wolff93} T.~H. Wolff, \emph{Recent work on sharp estimates in second-order elliptic unique continuation problems}, J. Geom. Anal. \textbf{3} (1993), no.~6, 621--650.
\end{thebibliography}
\end{document}